\documentclass[bj,numbers,noshowframe]{imsart}
\usepackage{graphicx} % Required for inserting images
\usepackage[utf8]{inputenc}
\usepackage{amsthm}
\usepackage{amssymb}
\usepackage{units}
\usepackage{amsmath}
\usepackage{xcolor}
\usepackage{mathrsfs}
\usepackage{bbm}
\usepackage{float}
\usepackage{booktabs} 
\usepackage{subcaption}
\usepackage{graphicx}

\startlocaldefs
\def\journal@name{}   % removes "Submitted to Bernoulli"
\theoremstyle{plain}
\newtheorem{theorem}{Theorem}[section]
\newtheorem{lemma}[theorem]{Lemma}
\newtheorem{proposition}[theorem]{Proposition}
\newtheorem{corollary}[theorem]{Corollary}
\theoremstyle{definition}
\newtheorem{definition}{Definition}[section]
\newtheorem{remark}{Remark}
\usepackage[mathscr]{euscript}

\DeclareMathOperator*{\argmin}{argmin}

\usepackage{mathtools} % for proper spacing and flexibility

\begin{document}

\begin{frontmatter}
%%%%%%%%%%%%%%%%%%%%%%x%%%%%%%%%%%%%%%%%%%%%%%%
\title{Intrinsic Gaussian fields and exact nonparametric regression on metric graphs}
%\title{A sample article title with some additional note\thanksref{T1}}
\runtitle{Intrinsic Gaussian fields and exact nonparametric regression on metric graphs}
%\thankstext{T1}{A sample of additional note to the title.}

\begin{aug}
%%%%%%%%%%%%%%%%%%%%%%%%%%%%%%%%%%%%%%%%%%%%%%%
%% Additional information such as            %%
%% identifying the corresponding author must %%
%% be included in in the Acknowledgments     %%
%% section if necessary.                     %%
\author[A]{\fnms{David}~\snm{Bolin}\ead[label=e1]{david.bolin@kaust.edu.sa}}
\author[A]{\fnms{Joao}~\snm{Cordeiro}\ead[label=e2]{joao.cordeirodebrito@kaust.edu.sa}}
\author[A]{\fnms{Alexandre}~\snm{Simas}\ead[label=e3]{alexandre.simas@kaust.edu.sa}}
\author[B]{\fnms{Jonas}~\snm{Wallin}\ead[label=e4]{jonas.wallin@stat.lu.se}}

%%%%%%%%%%%%%%%%%%%%%%%%%%%%%%%%%%%%%%%%%%%%%%
%% Addresses                                %%
%%%%%%%%%%%%%%%%%%%%%%%%%%%%%%%%%%%%%%%%%%%%%%
\address[A]{Statistics program, King Abdullah University of Science and Technology, 23955 Thuwal, Saudi Arabia\printead[presep={,\ }]{e1,e2,e3}}

\address[B]{Lund University, Lund, Sweden\printead[presep={,\ }]{e4}}
\end{aug}

\begin{abstract}
We study intrinsic Gaussian fields on compact metric graphs, defined as solutions to $\mathcal L^{\nicefrac{\alpha}{2}}u=\mathcal{W}$, where $\mathcal L$ is the negative Kirchhoff-Laplacian and $\mathcal{W}$ is Gaussian white noise. Because $\mathcal  L$ has constants as its kernel, the equation is formulated on the Hilbert quotient $L^2(\Gamma)/\operatorname{span}\{\mathbf 1\}$, with Gaussian white noise projected onto the positive spectral subspace.  For every $\alpha>\nicefrac{1}{2}$ we establish existence and uniqueness modulo spatial constants, sample-path regularity, H\"older continuity, and spectral representations. When $\alpha=1$, pinning at a vertex yields the Dirichlet Gaussian free field.  The pinned field decomposes into independent edgewise Brownian bridges and a finite-dimensional piecewise-linear Gaussian field.  The latter carries all vertex values, and the precision of its unpinned vertex vector is the corresponding principal submatrix of the weighted metric graph Laplacian; the full singular weighted Laplacian is thereby identified as the intrinsic precision. Leveraging this and considering also the case $\alpha=2$, we derive exact nonparametric regression methods with first and second-order derivative penalties. These two cases of intrinsic field allow for an exact regression without resorting to approximations. In both cases, the estimator is computed from a sparse finite-dimensional system without spatial discretization error. Numerical experiments and a road-network application illustrate the resulting statistical and computational properties.

\end{abstract}

\end{frontmatter}

\section{Introduction}

Intrinsic random fields play an important role in spatial statistics, providing flexible models for structured dependence, for example as latent priors in Bayesian hierarchical models \cite{rueheld05,BanerjeeGelfandCarlin2025,rue2009inla}. There is a growing interest in network-structured data, observed along roads, rivers or other one-dimensional structures with branching and cycles, which motivates the extension of such objects to general network-type domains. However, this extension is nontrivial, as usual covariance-based methods relying on the geodesic metric along the network usually cannot provide a valid covariance function for general graph structures \cite{anderes}. In this work, we will build on the approach used to define the recently introduced Whittle-Mat\'ern fields \cite{bolin2023a} to construct a class of intrinsic Gaussian processes on general compact metric graphs. 

Whittle-Mat\'ern fields constitute a class of Gaussian random fields that are well defined for any compact metric graph $\Gamma$, as solutions to the stochastic differential equation $(\kappa^2 -\Delta_\Gamma)^{\alpha/2} (\tau u) = \mathcal{W}$, where $\alpha>1/2$ is a smoothness parameter, $\kappa,\tau>0$ are parameters determining the marginal variances and the practical correlation ranges, $\Delta_\Gamma$ is the Kirchhoff-Laplacian, and $\mathcal{W}$ denotes Gaussian white noise. 
The idea of building Gaussian random fields from a stochastic partial differential equation is explored in \cite{lindgren2011} by considering $(\kappa^2-\Delta)^{\alpha/2}(\tau u) =\mathcal{W}$ on a bounded domain $D\subset \mathbb{R}^2$ with either Dirichlet or Neumann boundary conditions. This approach yields computationally efficient methods, e.g., for conducting Bayesian inference in spatial statistics in a wide variety of applications \cite{spde10years}, and Whittle-Mat\'ern fields on metric graphs may be viewed as its extension to networks. Subsequently, Markov properties \cite{bolin2023b}, efficient methods for statistical inference \cite{bolin2023c} and the connection to finite-dimensional Gaussian graphical models \cite{bolin2026graphical} have been derived for these fields. However, as noted in \cite{bolin2023b}, the case $\kappa=0$ deserves special attention, since the operator in this case has a nontrivial kernel. 

We therefore define a class of intrinsic Gaussian fields on compact metric graphs as solutions to $\mathcal{L}^{\alpha/2} u = \mathcal{W}$ where $\mathcal{L} := \left( -\Delta_\Gamma \right)$.
On a connected graph, $\operatorname{ker} \mathcal L = \text{span}{\mathbf \{ 1 \} }$, and therefore the equation cannot determine the spatially constant mode. This is the situation in which an intrinsic formulation is natural. The use of stochastic models determined only after annihilating a null space goes back to the theory of intrinsic random functions \cite{matheron1973}. We therefore formulate the equation on the Hilbert quotient $L^2(\Gamma)/ \operatorname{ker} \mathcal L$, with white noise restricted to the orthogonal complement of constants. This setting bypasses the technical difficulties of the nontrivial kernel and yields existence and uniqueness for every $\alpha > 1/2$. 
Each solution is identified with its zero-average representative in $L^2_\perp(\Gamma)$, which provides a proper stochastic process. This formulation separates the intrinsic random element from any particular representative and makes precise which statements are invariant under addition of a spatially constant random term. 
In particular, the quotient formulation makes clear which sample-path properties are intrinsic: continuity, H\"older regularity, inclusion in Sobolev spaces, and the behavior of positive-order spatial derivatives. Because these properties are unchanged by the addition of a spatially constant term, they hold for every representative whenever they hold for the canonical one.

After introducing the general class, we focus on the case $\alpha=1$. We show that the solutions in this case have a Markov structure. However, because of the intrinsic structure, the Markov property depends on the representative, and the zero-average representative is not germ Markov, whereas the field pinned at a vertex is the Dirichlet Gaussian free field and is germ Markov. We show that the pinned field decomposes into independent Brownian bridges on the edges and a finite-dimensional piecewise-linear field carrying the vertex values. These vertex values have a sparse precision matrix, a principal submatrix of a weighted graph Laplacian $Q$,  and varying the pinning vertex identifies $Q$ itself as the precision of the vertex values of the intrinsic field, an intrinsic Gaussian Markov random field (IGMRF) of order one in the sense of \cite{rueheld05}.
The fields can thus be viewed as a continuous space analogue of the intrinsic conditional autoregressive (iCAR) models \cite{rueheld05}. Further, the process with $\alpha=1$ is an instance of a Gaussian free field on metric graphs, which is a central object in both probability theory and mathematical physics \cite{gff_lecturenotes}, where the metric-graph free field underlies couplings with loop soups \cite{lupu2016, lupuwerner2018}.

As an important application of the $\alpha=1$ construction, we show that it can be used for computationally efficient nonparametric regression on metric graphs. The regression framework is defined through a penalized least-squares problem in which the $L^2$ norm of the weak derivative controls the smoothness, as in classical spline smoothing \cite{wahba1990,greensilverman1994,coxosullivan1990}, and in penalized splines on networks \cite{schneblekauermann2022}. After the observation locations are inserted as degree-two vertices, which leaves the model unchanged, the minimizer over $H^1(\Gamma)$ is exactly piecewise linear on the refined graph and is computed from a sparse linear system. The finite-dimensional system is therefore not a discretization but an exact representation of the continuous problem. Using the field obtained for $\alpha=2$, the same approach extends to a second-derivative penalty, which is the problem studied in \cite{clemente26biometrika}. 
As an illustration, we apply both estimators to the London house-price data previously analyzed
in \cite{Lu2014}. There, the first-order estimator ($\alpha=1$)
has the lowest cross-validated RMSE (0.1978) and runs about three times
as fast as the network-distance version of geographically weighted
regression (GWR) proposed in \cite{Lu2014}, which has an RMSE of 0.2060.
The second-order estimator ($\alpha=2$) also has a lower RMSE than GWR
(0.2001). Our exact second-order method completes cross-validation
nearly nine times as fast as the mixed finite-element method of
\cite{clemente26biometrika}.

The remainder is organized as follows. Section~\ref{sec:prelim} introduces functions and operators on metric graphs and sets the notation. The model formulation is given in Section~\ref{sec:intrinsic_foundations}, and properties such as regularity are treated in Section~\ref{sec:properties}. Section~\ref{sec:markov} studies the pinned $\alpha=1$ field and its precision structure, and Section~\ref{sec:regression} develops the regression method. Section~\ref{sec:second_order_extension} concerns the case $\alpha=2$ and the corresponding regression method. Numerical experiments are given in Section~\ref{app: tadpole}, and the application is given in Section~\ref{sec:application}. The article ends with a discussion in Section~\ref{sec:discussion}. Further details and proofs are collected in the appendices.

\section{Preliminaries}\label{sec:prelim}

In this section we introduce the required notation and background on metric graphs, functions and operators. Further details on these basic definitions can be found, e.g., in \cite{berkolaiko} and \cite{bolin2023a}.

\subsection{Metric graphs and functions on metric graphs}
A compact metric graph $\Gamma=(\mathcal V,\mathcal E)$ is obtained from a finite undirected multigraph by assigning to every edge $e\in\mathcal E$ a length $\ell_e\in(0,\infty)$ and identifying $e$ with a copy of the closed interval $[0,\ell_e]$, whose endpoints are glued to the incident vertices.  Parallel edges and self-loops are allowed; for a self-loop the two endpoints of the interval are glued to the same vertex and are treated as two distinct edge ends when vertex conditions are imposed. Unless otherwise stated, we assume throughout that the graph is connected.  The metric $d_\Gamma$ is the shortest-path metric induced by edge lengths, and
 $|\Gamma|:=\sum_{e\in\mathcal E}\ell_e$
denotes the total length.  The choice of orientation of each interval is arbitrary and is used only to write derivatives. All vertex conditions below are expressed with outward derivatives and hence are orientation-independent.

Functions on $\Gamma$ are defined by assembling functions defined on the edges. Since each edge is isometric to a closed interval $[0,\ell_e]$, we may define a function $f_e:[0,\ell_e]\to \mathbb{R}$ in each edge. We then combine the functions from the edges into a function on the whole graph $f:\Gamma \to \mathbb{R}$ such that $f_e := f|_e $ is the restriction of $f$ on the edge $e$.
We write $L^2(e)$ shortly for $L^2([0,\ell_e])$ with respect to the Lebesgue measure on ${[0,\ell_e]}$, endowed with inner product $\langle f,g \rangle_{L^2(e)} = \int_0^{\ell_e}f(t)g(t)dt$ and define  $L^2(\Gamma) = \bigoplus_{e \in \mathcal{E}} L^2(e)$ with norm $ \left\| f \right\|^2_{L^2(\Gamma)} = \sum_{e \in \mathcal{E}} \left\| f_e \right\|^2_{L^2(e)} $ induced by the inner product $\langle f,g\rangle_{L^2(\Gamma)}:=\sum_{e\in \mathcal E} \langle f_e,g_e\rangle_{L^2(e)} $. When there is no risk of confusion, we write $\langle \cdot ,\cdot \rangle _{L^2(\Gamma)} $ and $ \| \cdot \|_{L^2(\Gamma)}$ as $\langle \cdot ,\cdot \rangle _{L^2} $ and $ \| \cdot \|_{L^2}$, respectively. 

For an edge end incident to a vertex $v$, let $f_e(v)$ denote the corresponding endpoint trace of $f_e$; for a self-loop there are two such traces, one at each end of the interval. We say that $f:\Gamma \to \mathbb{R}$ is continuous and write $f\in C(\Gamma)$ if every $f_e$ is continuous on $[0,\ell_e]$ and all endpoint traces incident to the same vertex agree (including the two endpoint traces of a self-loop). Analogous to $L^2(e)$, we will consider the Sobolev space $H^k(e)$, with inner product 
\[
\langle f,g \rangle_{H^k(e)} = \sum_{i=0}^k \langle f^{(i)},g^{(i)} \rangle_{L^2(e)},
\]
where $f^{(i)}$ is the $i$-th weak derivative of $f$, also denoted by $D^{i}f$. This leads us to the decoupled Sobolev space $\widetilde{H}^k(\Gamma):=  \bigoplus_{e\in \mathcal{E}} H^k(e)$ with norm $ \left\| f \right\|^2_{\widetilde H^k(\Gamma)} = \sum_{e \in \mathcal{E}} \left\| f_e \right\|^2_{H^k(e)}< \infty $. For $k=1$ we define $H^1(\Gamma):=\widetilde{H}^1(\Gamma)\cap C(\Gamma)$ by imposing the continuity requirement. 

For $f \in H^1(\Gamma)$, we define the weak derivative of $f$ denoted by  $f^{\prime} \in L^2(\Gamma)$ such that for every $e \in \mathcal{E},\left.f^{\prime}\right|_e(t)=\left(\left.f\right|_e\right)^{\prime}(t)$, a.e., where $\left(\left.f\right|_e\right)^{\prime}$ is the weak derivative of $\left.f\right|_e$, which is well-defined since $\left.f\right|_e \in H^1(e)$. It follows then that $f^{\prime}$ is the unique function in $L^2(\Gamma)$ satisfying
\[
\sum_{e \in \mathcal{E}} \int_0^{\ell_e} f_e(t) \phi_e^{\prime}(t) d t=-\sum_{e \in \mathcal{E}} \int_0^{\ell_e} f_e^{\prime}(t) \phi_e(t) d t,
\]
for all functions $ \phi \in \bigoplus_{e \in \mathcal{E}} C_c^{\infty}(e)$. Moreover, we define the fractional Sobolev space $H^\beta(\Gamma)$ with $0<\beta<1$ by real interpolation (the $K$-method with exponent $2$), writing $H^\beta(\Gamma):=\left( L^2(\Gamma), H^1(\Gamma)\right)_{\beta,2}$.

\subsection{The Kirchhoff-Laplacian and its fractional powers}\label{sec:laplacian}
In this subsection we introduce the nonnegative Kirchhoff-Laplacian and the positive spectral scale used throughout the paper.  Further details are provided in Appendix~\ref{app 1 auxiliary laplacian}.

Fix an orientation of each edge $e\cong[0,\ell_e]$.  If $v$ is the initial endpoint, define the outward derivative by
 $\partial_e u(v)=u'_e(0)$,
whereas if $v$ is the terminal endpoint, define
 $\partial_e u(v)=-u'_e(\ell_e)$.
A self-loop has two edge ends at the same vertex and both endpoint contributions are included. We say that $u\in\widetilde H^2(\Gamma)$ satisfies the Kirchhoff-Neumann (or standard) boundary conditions, and we write $u \in \mathcal{K}(\Gamma)$, if
 $\sum_{e\sim v}\partial_eu(v)=0$
 for every $v\in\mathcal V$,
where the sum is over edge ends incident to $v$. The Kirchhoff-Laplacian is then defined by
 $(\Delta_\Gamma) u=\bigoplus_{e\in\mathcal E}u_e''$,
with domain
 $\mathcal D(\Delta_\Gamma)=\widetilde H^2(\Gamma)\cap C(\Gamma)\cap \mathcal{K}(\Gamma)$ and we write $\mathcal L=-\Delta_\Gamma$.
This is a nonnegative self-adjoint operator on $L^2(\Gamma)$ with compact resolvent.  Since $\Gamma$ is connected,
 $\ker\mathcal L=\operatorname{span}\{\mathbf1\}$.
Let
\[
 \mathcal N:=\operatorname{span}\{\mathbf1\},
 \quad
 L^2_\perp(\Gamma):=\left\{f\in L^2(\Gamma):\int_\Gamma f(x)\,dx=0\right\}.
\]
Because $\mathcal N$ is a closed subspace of the Hilbert space $L^2(\Gamma)$, the quotient
 $\dot L^2(\Gamma):=L^2(\Gamma)/\mathcal N$
is itself a separable Hilbert space with quotient norm
\begin{equation}\label{dotL2_norm}
 \|[f]\|_{\dot L^2}
 :=\inf_{c\in\mathbb R}\|f+c\mathbf1\|_{L^2}
 =\|\Pi_\perp f\|_{L^2},
 \quad
 \Pi_\perp f:=f-\frac1{|\Gamma|}\left(\int_\Gamma f(x)dx\right)\mathbf1,
\end{equation}
and inner product
 $\langle[f],[g]\rangle_{\dot L^2}
 :=\langle\Pi_\perp f,\Pi_\perp g\rangle_{L^2}$.
Thus the map $s_\perp:\dot L^2(\Gamma)\to L^2_\perp(\Gamma)$, $s_\perp([f])=\Pi_\perp f$, is an isometric isomorphism. This Hilbert space realization of the quotient will be used throughout.

Let 
 $\varphi_0=|\Gamma|^{-1/2}\mathbf1$ and 
 $\mathcal L\varphi_j=\lambda_j\varphi_j$ for 
 $ j\ge1$,
where
$0=\lambda_0<\lambda_1\le\lambda_2\le\cdots$ and the eigenfunctions form an orthonormal basis of $L^2(\Gamma)$.  For $\beta>0$ and $f=\sum_{j\ge0}f_j\varphi_j$ we define
\begin{equation}\label{action_fraction}
 \mathcal L^{\beta/2}f
 =\sum_{j=1}^\infty\lambda_j^{\beta/2}f_j\varphi_j
\end{equation}
on its natural domain. For $s\ge0$ define the positive spectral Hilbert space
\begin{equation}\label{dotHs_definition}
 \dot H^s
 :=\left\{[f]\in\dot L^2(\Gamma):
 \sum_{j=1}^\infty\lambda_j^s
 \big|\langle s_\perp([f]),\varphi_j\rangle_{L^2}\big|^2<\infty\right\},
\end{equation}
with the norm given by the displayed series; for $s<0$, $\dot H^s$ denotes the completion of $\dot L^2(\Gamma)$ in the corresponding weighted spectral norm.  In particular, $\dot H^0=\dot L^2(\Gamma)$.  We use the same symbol $\mathcal L^{s/2}$ for the induced operator on equivalence classes, defined through the canonical representative $s_\perp([f])$.  Negative powers are therefore always taken only on the positive spectral subspace.

The projection $\Pi_\perp$ is bounded on both $L^2(\Gamma)$ and $H^1(\Gamma)$ and has kernel $\mathcal N$.  Interpolation of this common bounded projection therefore yields
\[
 H^\beta(\Gamma)
 =\Pi_\perp H^\beta(\Gamma)\oplus\mathcal N,
 \quad
 \Pi_\perp H^\beta(\Gamma)
 =\left\{f\in H^\beta(\Gamma):\int_\Gamma f(x)dx=0\right\}.
\]
Consequently, for $0\le \beta\le1$, the quotient $H^\beta(\Gamma)/\mathcal N$ is topologically isomorphic to its zero-spatial-average subspace. The positive spectral space $\dot H^\beta$ is topologically isomorphic to the same space, with equivalence between the spectral norm and the interpolation/Sobolev norm.

Finally, we have the following spectral growth result (see, e.g., \cite{bolin2023a}) required for the later existence and regularity results.
\begin{theorem}[Weyl's law]\label{weyl}
There are constants $0<c_1<c_2<\infty$ such that
 $c_1j^2\le\lambda_j\le c_2j^2$ for 
 $\quad j\ge1$.
In particular, $\lambda_j\asymp j^2$.
\end{theorem}

\subsection{Gaussian white noise}

Let $\mathcal W$ be an isonormal Gaussian process over $L^2(\Gamma)$.  The intrinsic equation only involves its restriction to the orthogonal complement of the nullspace; we denote this projected white noise by
\[
 \mathcal W_\perp(f):=\mathcal W(f),
 \quad f\in L^2_\perp(\Gamma).
\]
Thus $\mathcal W_\perp(f)$ is centered Gaussian and
$\mathbb E[\mathcal W_\perp(f)\mathcal W_\perp(g)]
 =\langle f,g\rangle_{L^2(\Gamma)}$.
With respect to the positive eigenbasis, $\mathcal W_\perp$ has the formal expansion
\begin{equation}\label{white_noise_series}
 \mathcal W_\perp=\sum_{j=1}^\infty\xi_j\varphi_j,
 \quad \xi_j\stackrel{\mathrm{iid}}\sim N(0,1).
\end{equation}
This series does not converge in $L^2(\Gamma)$, but as a random generalized element, it
belongs to $L^2(\Omega;\dot H^{-s})$ for every $s>1/2$, because Weyl's law yields
 $\mathbb E\|\mathcal W_\perp\|_{\dot H^{-s}}^2
 =\sum_{j\ge1}\lambda_j^{-s}<\infty$.
Equivalently, for every $\varepsilon>0$ the projected white noise belongs to $L^2(\Omega;\dot H^{-1/2-\varepsilon})$.

\begin{lemma}\label{gaussian_series_lemma}
Let $H$ be a separable Hilbert space and $\{h_j\}_{j \geq 1}$ a sequence in $H$.  The Gaussian series $\sum_{j \geq 1}\xi_jh_j$ converges in $L^2(\Omega;H)$ if and only if $\sum_{j \geq 1}\|h_j\|_H^2<\infty$.  In that case its limit is a centered Gaussian $H$-valued random element.
\end{lemma}

Accordingly, whenever the formal notation $\mathcal W$ is used in the introductory SPDE, its constant mode is understood to be projected out.

\section{Intrinsic Gaussian fields and representative conventions}\label{sec:intrinsic_foundations}

\subsection{Quotient-valued Gaussian fields and random lifts}\label{sec:random_representatives}
Let $q:L^2(\Gamma)\to\dot L^2(\Gamma)$ be the quotient map. Then, for $f,g\in L^2(\Gamma)$,
\begin{equation}\label{deterministic_equivalence}
 f\sim g
 \quad\Longleftrightarrow\quad
 f-g\in\mathcal N,
 \quad
 [f]=q(f)=\{f+c\mathbf1:c\in\mathbb R\}.
\end{equation}

The isometric isomorphism $s_\perp:\dot L^2(\Gamma)\to L^2_\perp(\Gamma)$ provides the canonical representative $s_\perp ([f]) = \Pi_\perp f$, with $\Pi_\perp$ as in \eqref{dotL2_norm}.
It is the unique representative of $[f]$ with zero spatial integral.  For $0\le s\le1$, the canonical representatives of the spectral spaces $\dot H^s$ coincide, up to equivalence of the natural norms, with the zero-spatial-average subspaces of the usual Sobolev spaces $H^s(\Gamma)$.  For higher orders the positive spectral domains also encode the Kirchhoff vertex conditions. See the appendices for details.

\begin{definition}[Intrinsic Gaussian field]\label{def:intrinsic_gaussian_field}
A centered intrinsic Gaussian field on $\Gamma$ is a Borel-measurable random element
 $[U]:\Omega\longrightarrow\dot L^2(\Gamma)$
such that, for every $h\in\dot L^2(\Gamma)$, the real random variable $\langle[U],h\rangle_{\dot L^2}$ is centered Gaussian.  When $[U]\in L^2(\Omega;\dot L^2(\Gamma))$, its covariance operator is the unique bounded positive trace-class operator $\mathcal C:\dot L^2(\Gamma)\to\dot L^2(\Gamma)$ characterized by
 $\langle\mathcal C h,k\rangle_{\dot L^2}
 =\mathbb E\!\left[
 \langle[U],h\rangle_{\dot L^2}
 \langle[U],k\rangle_{\dot L^2}
 \right]$, for $h,k\in\dot L^2(\Gamma)$.
\end{definition}

The canonical zero-spatial-average representative of $[U]$ is the $L^2_\perp(\Gamma)$-valued random element
 $\bar U:=s_\perp([U])$.
Since $s_\perp$ is continuous and linear, $\bar U$ is centered Gaussian whenever $[U]$ is.  Moreover, 
\[
 \int_\Gamma\bar U(\omega,x)\,dx=0
 \quad\text{for almost every }\omega.
\]

An $L^2(\Gamma)$-valued random element $\widetilde U$ is called a \emph{random lift} (or random representative) of $[U]$ if $q(\widetilde U)=[U]$ almost surely. This condition is equivalent to the existence of a real-valued measurable random variable $C$ such that
\begin{equation}\label{random_lift_form}
 \widetilde U(\omega,\cdot)
 =\bar U(\omega,\cdot)+C(\omega)\mathbf1
 \quad\text{in }L^2(\Gamma)
\end{equation}
for almost every $\omega$.  Indeed, the difference $\widetilde U-\bar U$ lies almost surely in the one-dimensional space $\mathcal N$, and its coefficient is uniquely defined by
\[
 C=\frac1{|\Gamma|}\int_\Gamma(\widetilde U-\bar U)(x)dx.
\]
Thus, ``constant'' refers only to the spatial variable: the coefficient of the constant function may be stochastic and may depend on $\bar U$.  If $\widetilde U\in L^2(\Omega;L^2(\Gamma))$, then $C\in L^2(\Omega)$ by Cauchy-Schwarz.

The quotient Gaussian law does not imply that every random lift is Gaussian.  A deterministic shift $\bar U+c\mathbf1$ is Gaussian and has the same covariance operator as $\bar U$, although its mean is shifted.  More generally, the lift in \eqref{random_lift_form} is Gaussian if $(\bar U,C)$ is jointly Gaussian; for an arbitrary random $C$ this need not hold.  Likewise, a stochastic constant generally changes the ordinary covariance kernel of a Gaussian lift.  Consequently, ordinary means, covariance kernels, point values, and pointwise Markov properties are always stated below for a specified lift.

Once a continuous modification is available, increments and positive-order spatial derivatives do not depend on the lift because the spatially constant term cancels.  Pinning provides another representative-invariant operation on continuous lifts.  For a fixed vertex $v_0$, define
 $P_{v_0}\widetilde U
 :=\widetilde U-\widetilde U(v_0)\mathbf1$.
If \eqref{random_lift_form} holds, then, pathwise,
 $P_{v_0}\widetilde U
 =\bar U-\bar U(v_0)\mathbf1$.
Thus pinning eliminates the entire constant mode, including a stochastic one, and does not depend on which continuous lift was chosen.

\subsection{The intrinsic SPDE and its solution}\label{sec:existence}

With the quotient space framework fixed, the stochastic equation can be formulated without imposing an additional normalization on the constant mode.  Throughout the theoretical development we set the scale parameter $\tau=1$; a general constant $\tau>0$ multiplies covariance operators by $\tau^{-2}$ and the vertex precision matrices derived below by $\tau^2$.

Because white noise is not an $L^2(\Gamma)$-valued random element, the formal equation
\begin{equation}\label{spde}
    \mathcal L^{\alpha/2}[u]=\mathcal W_\perp
\end{equation}
is interpreted weakly in the Hilbert quotient $\dot L^2(\Gamma)$.  Specifically, a random element
$[u]\in L^2(\Omega;\dot L^2(\Gamma))$ is a weak solution if, for every $[\phi]\in\dot H^\alpha$,
\begin{equation}\label{spde_weak}
 \big\langle [u],\mathcal L^{\alpha/2}[\phi]\big\rangle_{\dot L^2}
 =\mathcal W_\perp\!\left(s_\perp([\phi])\right)
 \quad\text{in }L^2(\Omega).
\end{equation}
The right-hand side is therefore independent of the representative of $[\phi]$.  All inverse powers of $\mathcal L$ below act only on the positive spectral subspace.

The quotient spectral calculus is summarized by the following proposition.

\begin{proposition}\label{image L alpha}
For every $\beta>0$, the map
 $\mathcal L^{\beta/2}:\dot H^\beta\longrightarrow \dot L^2(\Gamma)$
is an isometric isomorphism when $\dot H^\beta$ is endowed with its spectral norm, equivalently $\|[f]\|_{\dot H^\beta}=\|\mathcal L^{\beta/2}[f]\|_{\dot L^2}$.  Its inverse is the spectral operator $\mathcal L^{-\beta/2}$ on the positive spectral subspace.
\end{proposition}

The proof, together with the basic quotient space facts used here, is given in Appendix~\ref{app 1 auxiliary laplacian}.  The next theorem, proved in Appendix~\ref{appendix proofs},  is the existence result needed in the rest of the paper.

\begin{theorem}\label{solution quotient}
Let $\alpha>1/2$.  Then \eqref{spde} has a unique weak solution as a Gaussian random element of $\dot L^2(\Gamma)$.  If $\{(\lambda_j,\varphi_j)\}_{j\ge1}$ denotes the positive spectrum of $\mathcal L$, the solution is
\begin{equation}\label{spde_solution}
 [u]=\sum_{j=1}^\infty \lambda_j^{-\alpha/2}\xi_j[\varphi_j],
 \quad \xi_j\stackrel{\mathrm{iid}}\sim N(0,1),
\end{equation}
with convergence in $L^2(\Omega;\dot L^2(\Gamma))$.  Its covariance operator on the quotient is $\mathcal L^{-\alpha}$.
\end{theorem}

The quotient solution has the $L^2_\perp(\Gamma)$-valued Gaussian representative
\begin{equation}\label{canonical_rep}
 \bar u:=\sum_{j=1}^\infty \lambda_j^{-\alpha/2}\xi_j\varphi_j,
\end{equation}
satisfying 
 $\int_\Gamma \bar u(x)\,dx=0$ almost surely,
and will be used for the spectral and regularity statements below.

\section{Properties of intrinsic Gaussian fields on metric graphs}\label{sec:properties}

We now derive the main properties of general intrinsic Gaussian fields on metric graphs, namely regularity results, sample-path and spectral properties.
The regularity results are the $\kappa=0$ counterparts of those established for Whittle-Mat\'ern fields in \cite{bolin2023a}.  Their proofs are collected in Appendix~\ref{appendix proofs}; the additional point in the intrinsic setting is that the spectral construction is carried out on the positive spectral subspace.  The results are stated below so as to separate properties of the quotient-valued field from properties of its representatives.

Recall that every random lift of $[u]$ has the form
 $\widetilde u=\bar u+C\mathbf1$
 almost surely,
where $\bar u=s_\perp([u])$ is the canonical zero-spatial-average representative and $C$ is a real-valued random variable.  Since the added term is constant in space, it does not affect any regularity properties. Consequently, all pathwise regularity statements below that are formulated for a representative hold for every representative of the same intrinsic field. 

\begin{theorem}\label{regularity}
Let $\alpha>1/2$.  For every $\varepsilon>0$,
 $[u]\in L^2\!\left(\Omega;\dot H^{\alpha-1/2-\varepsilon}\right)$.
If $r:=\alpha-1/2-\varepsilon\ge0$, the canonical representative satisfies
 $\bar u=s_\perp([u])\in \mathcal D(\mathcal L^{r/2})\cap L^2_\perp(\Gamma)$
 almost surely.

\end{theorem}

The sample-path scale is therefore lower than the Cameron-Martin/operator scale by $1/2+\varepsilon$.  For $0\le s\le1$, the canonical section realizes $\dot H^s$ as the zero-spatial-average subspace of $H^s(\Gamma)$ with an equivalent norm; for higher orders the positive spectral domain also carries the corresponding vertex conditions.  Details are given in Appendix~\ref{app 1 auxiliary laplacian}.

\begin{theorem}\label{thm:weak derivatives}
Every representative of $ [u]$ belongs to $H^1(\Gamma)$ almost surely if and only if $\alpha>3/2$.
\end{theorem}

In particular, for $\alpha=1$, almost surely no representative of $[u]$ belongs to $H^1(\Gamma)$.

\begin{theorem}\label{derivatives}
Let $k\ge1$ be an integer and suppose that $k<\alpha-\frac12$. Then, for every representative $\widetilde u$ of $[u]$, the edgewise weak derivative $D^k\widetilde u$ exists and belongs to $L^2(\Gamma)$ almost surely. 
\end{theorem}

The vertex conditions inherited by sufficiently regular derivatives are likewise representative-invariant.  In particular, if $\alpha_*:=\left\lceil\alpha-\frac12\right\rceil-1$, then for $\alpha\ge2$, every odd integer $k$ with $1\le k\le \alpha_*-1$, and every representative $\widetilde u$,
\begin{equation}\label{odd_derivative_kirchhoff}
 \sum_{e\sim v}\partial_e^k\widetilde u(v)=0
 \quad\text{a.s. for every }v\in\mathcal V,
\end{equation}
where the sum is over edge ends incident to $v$ and $\partial_e^k \widetilde u = \partial_e D^{k-1}\widetilde u$.

\begin{theorem}[H\"older regularity]\label{thm:holder continuous}
Let $\alpha>1/2$ and set $\widetilde\alpha=\min\left\{\alpha-\frac12,\frac12\right\}$. Then every representative of $[u]$ admits a modification whose sample paths are $\gamma$-H\"older continuous for every $0<\gamma<\widetilde\alpha$. More precisely, if $\bar u^{\,c}$ denotes the continuous modification of the canonical representative and $\widetilde u=\bar u+C\mathbf1$, then $\widetilde u^{\,c}:=\bar u^{\,c}+C\mathbf1$ is a modification of $\widetilde u$ with the same H\"older seminorm as $\bar u^{\,c}$.
\end{theorem}

\begin{theorem}[H\"older regularity of derivatives]\label{generalized holder}
Let $m=\lfloor\alpha\rfloor$ and let $\widetilde u$ be any representative of $[u]$.
\begin{enumerate}
\item If $m$ is even and $\alpha-m>1/2$, then $D^m\widetilde u$ has a modification that is $\gamma$-H\"older continuous for every
 $0<\gamma<\alpha-m-\nicefrac12$.
\item If $\alpha\ge2$ and $m$ is odd, then $D^{m-1}\widetilde u$ has a modification that is $\gamma$-H\"older continuous for every
 $0<\gamma< \nicefrac12 $.
\item If $\alpha\ge3$, then for every integer
 $0\le j\le \left\lfloor\nicefrac{(\alpha-3)}{2}\right\rfloor$
and every $0<\gamma<1/2$, the even derivative $D^{2j}\widetilde u$ has a $\gamma$-H\"older continuous modification.
\end{enumerate}
\end{theorem}

The corresponding fractional-power exponents are recorded in Appendix~\ref{appendix proofs}.

\begin{corollary}\label{pointwise gaussian}
For every $x\in\Gamma$, the point evaluation $\bar u(x)$ of the continuous canonical modification is a centered Gaussian random variable, and finite collections of such point values are jointly Gaussian. 

\end{corollary}

We next record the spectral representation of the canonical representative.  

\begin{theorem}\label{spectral representation}
Let $\alpha>1/2$ and let $\bar u$ denote the canonical zero-spatial-average representative.  Then:
\begin{enumerate}
\item its covariance operator on $L^2_\perp(\Gamma)$ is $\mathcal C=\mathcal L^{-\alpha}$;
\item its covariance kernel is continuous and has the representation
\begin{equation}\label{covariance_spectral}
 \rho(s,t)=\sum_{j=1}^\infty \lambda_j^{-\alpha}\varphi_j(s)\varphi_j(t),
\end{equation}
with absolute and uniform convergence on $\Gamma\times\Gamma$;
\item the Karhunen-Lo\`eve expansion
\begin{equation}\label{KL_canonical}
 \bar u(s)=\sum_{j=1}^\infty \lambda_j^{-\alpha/2}\xi_j\varphi_j(s)
\end{equation}
converges uniformly in mean square, i.e.
$\lim_{N\to\infty}\sup_{s\in\Gamma}
 \mathbb E\left|\bar u(s)-\sum_{j=1}^N\lambda_j^{-\alpha/2}\xi_j\varphi_j(s)\right|^2=0$.
\end{enumerate}
\end{theorem}

For other representatives, the covariance must be transformed according to the chosen representative.  A deterministic translate has the same covariance kernel, while a random pinning generally changes it.  For example, if $v_0$ is fixed and
$u^{(v_0)}=\bar u-\bar u(v_0)\mathbf1$, then
\begin{equation}\label{pinned_covariance_formula}
 \rho_{v_0}(s,t)
 =\rho(s,t)-\rho(s,v_0)-\rho(v_0,t)+\rho(v_0,v_0).
\end{equation}
Increments, by contrast, do not depend on the representative. Finally, we have the important fact that the fields are invariant to subdivision of the graph.

\begin{corollary}[Subdivision invariance]\label{add vertices}
Suppose an interior point of an edge is declared to be a new vertex of degree two, or conversely a degree-two vertex with the standard Kirchhoff condition is removed and its two edge segments are merged.  Under the natural identification of the two descriptions with the same metric-measure space, the laws of the resulting $\dot L^2(\Gamma)$-valued intrinsic fields coincide.  Under the canonical zero-spatial-average section, the corresponding continuous representatives have the same covariance kernel and hence the same law.
\end{corollary}

In the proof, we in essence show that the degree-two invariance argument in \cite{bolin2023a} still holds in the quotient space setting: subdivision leaves the underlying $H^1$ form, and hence the positive spectral resolution, unchanged.  The conclusion is stated for the intrinsic law and, when ordinary covariance kernels are compared, for the same representative convention.

\section{The Markov case \texorpdfstring{$\alpha=1$}{alpha=1}}\label{sec:markov}

For a centered Gaussian random element with covariance operator $C$, its Cameron-Martin space is the range of $C^{1/2}$ with norm
$\|C^{-1/2}h\|$.  In the canonical $\alpha=1$ field, $C=\mathcal L^{-1}$ on $L^2_\perp$.  Hence, in the canonical realization of the quotient,
\begin{equation}\label{CM_canonical}
 \mathcal H_{\bar u}=H^1_\perp(\Gamma)
 :=\left\{f\in H^1(\Gamma):\int_\Gamma f(x)\,dx=0\right\},
\end{equation}
with Cameron-Martin inner product
 $\langle f,g\rangle_{\mathcal H_{\bar u}}
 =\int_\Gamma f'(x)g'(x)\,dx$.
This is a statement about the Cameron-Martin space; $\bar u$ itself is not $H^1$-valued almost surely by Theorem~\ref{thm:weak derivatives}.

Since the intrinsic field $[u]$ is defined only modulo constants, pointwise Markov properties require a specified representative.  The canonical representative $\bar u$ is natural for the spectral construction, but the global constraint $\int_\Gamma \bar u(x)\,dx=0$ is incompatible with the Markov property.  
To study the germ Markov property, we use the Cameron-Martin locality criterion from \cite{bolin2023b}.  In the present function-space setting, a Cameron-Martin space $\mathcal H$ is local when the following two conditions hold: (i) if $h_1,h_2\in\mathcal H$ have disjoint supports, then $\langle h_1,h_2\rangle_{\mathcal H}=0$; and (ii) whenever $h\in\mathcal H$ can be written as $h=h_1+h_2$ with $h_1,h_2\in H^1(\Gamma)$ having disjoint supports, then $h_1,h_2\in\mathcal H$.  For the continuous Gaussian fields considered here, the cited criterion states that this locality is equivalent to the germ Markov property.

\begin{theorem}\label{non markov}
The canonical representative $\bar u$ does not satisfy the germ Markov property.
\end{theorem}

The proof is given in Appendix~\ref{app pinned v0}.
The failure reflects the global representative convention rather than the absence of a local realization of the intrinsic field.  We therefore replace the global constraint by a local one. Specifically, we introduce a vertex-pinned representative and derive its finite-dimensional precision.  The family of pinned precision matrices then determines the full singular weighted stiffness matrix that represents the intrinsic precision.

\subsection{Pinning at a vertex}

Fix $v_0\in\mathcal V$ and define $H^1_{v_0}(\Gamma):=\{f\in H^1(\Gamma):f(v_0)=0\}$. On this space consider the closed form
\begin{equation}\label{pinned_form}
 \mathfrak a_{v_0}(f,g)=\int_\Gamma f'(x)g'(x)\,dx,
 \quad f,g\in H^1_{v_0}(\Gamma).
\end{equation}
The anchored Poincar\'e inequality (see \eqref{anchored_poincare} in Appendix~\ref{app 1 auxiliary laplacian}) makes this form coercive.  Let $\mathcal L_{v_0}$ be the positive self-adjoint operator associated with \eqref{pinned_form}.  Its form domain is
 $\mathcal D(\mathcal L_{v_0}^{1/2})=H^1_{v_0}(\Gamma)$,
and its resolvent is compact. 

Let $u^\circ$ denote the centered Gaussian field 
\begin{equation}\label{pinned_gff}
 u^\circ=\mathcal L_{v_0}^{-1/2}\mathcal W_{v_0},
\end{equation}
where $\mathcal W_{v_0}$ is white noise on $L^2(\Gamma)$.  The notation in \eqref{pinned_gff} is understood through the spectral construction in the next proposition. 

\begin{proposition}[Existence and continuity of the pinned field]\label{pinned_existence_continuity}
Let $(\mu_j,\psi_j)_{j\ge1}$ be the eigenpairs of $\mathcal L_{v_0}$, with the eigenfunctions orthonormal in $L^2(\Gamma)$.  Then $\mu_j>0$, $\mu_j\asymp j^2$, and
\begin{equation}\label{pinned_spectral_series}
 u^\circ=\sum_{j=1}^\infty \mu_j^{-1/2}\zeta_j\psi_j,
 \quad \zeta_j\stackrel{\mathrm{iid}}\sim N(0,1),
\end{equation}
converges in $L^2(\Omega;L^2(\Gamma))$.  It is the unique weak $L^2$ solution of
$\mathcal L_{v_0}^{1/2}u=\mathcal W_{v_0}$ and admits a modification whose sample paths are $\gamma$-H\"older continuous for every $0<\gamma<1/2$.  This modification satisfies $u^\circ(v_0)=0$ almost surely.  Its covariance operator is $\mathcal L_{v_0}^{-1}$ and its Cameron-Martin space is $H^1_{v_0}(\Gamma)$ endowed with the energy inner product \eqref{pinned_form}.
\end{proposition}

The construction is essentially the same as for the intrinsic field, now with the strictly positive operator $\mathcal L_{v_0}$.  Continuity follows from the anchored $1/2$-increment bound and Gaussian Kolmogorov-Chentsov; full details are in Appendix~\ref{app pinned v0}.

\begin{theorem}\label{v0 as a pinning representative}
Choose a continuous modification of the canonical field and define
 $u^{(v_0)}:=\bar u-\bar u(v_0)\mathbf1$.
Then $u^{(v_0)}$ does not depend on the continuous lift used to represent the intrinsic field and
 $u^{(v_0)}\overset d=u^\circ$
as centered Gaussian processes.  The Cameron-Martin space of both sides is $H^1_{v_0}(\Gamma)$ with the Dirichlet energy inner product.
\end{theorem}

Pinning cancels the additive ambiguity, and $f\mapsto f-f(v_0)$ is an energy isometry from $H^1_\perp(\Gamma)$ onto $H^1_{v_0}(\Gamma)$.  Equality in law then follows from the common embedded Cameron-Martin space.
%
%\begin{remark}
The theorem does \emph{not} assert sample-path membership in $H^1_{v_0}(\Gamma)$.  For $\alpha=1$ the pinned field has $\gamma$-H\"older continuous sample paths for every $\gamma<1/2$ but is almost surely not $H^1$-valued; $H^1_{v_0}(\Gamma)$ is its Cameron-Martin space.  Its covariance is \eqref{pinned_covariance_formula}, which generally differs from that of the canonical representative.
%\end{remark}

\begin{theorem}[Pinned Markov property]\label{pinned_markov}
The pinned field $u^\circ$ satisfies the germ Markov property.
\end{theorem}

The proof is located in Appendix~\ref{app pinned v0}. For the pinned field the same calculation as in the unpinned case  yields Cameron-Martin space
$\mathcal H_{u^\circ}=H^1_{v_0}$ with the local Dirichlet energy inner product for $\mathcal L_{v_0}$. This space satisfies the Cameron-Martin locality criterion for the germ Markov property. Thus the pinned representative is the realization in which the local and finite-dimensional Markov structures are explicit. 

\subsection{Bridge decomposition}

Let
 $H^1_0(\Gamma):=\{f\in H^1(\Gamma):f(v)=0\text{ for every }v\in\mathcal V\}$, and let $V_\ell(\Gamma)$ be the space of continuous functions that are affine on each edge.  Let
$V_{\ell,v_0}=V_\ell\cap H^1_{v_0}$.

For every vertex $v_i$, let $\varphi_i\in V_\ell(\Gamma)$ be the global nodal function satisfying $\varphi_i(v_j)=\delta_{ij}$, where $\delta_{ij}$ is the Kronecker delta.  Its restriction to each edge is obtained by affine interpolation of its endpoint values.  On a self-loop the endpoint values coincide, so each nodal function is constant along that loop.

For an explicit edgewise expression, let $\mathcal E_i$ be the set of edges connecting the vertex $v_i$ to some $v_j\neq v_i$, and for $e\in\mathcal E_i$ let $d_e(x,v_i)$ denote the distance from $v_i$ to $x$ measured along $e$.  Then
\begin{equation*}
 \left.\varphi_i\right|_e(x)=
 \begin{cases}
  1-d_e(x,v_i)/\ell_e, & e\in\mathcal E_i,\\
  1, & e\text{ is a self-loop based at }v_i,\\
  0, & \text{otherwise},
 \end{cases}
 \qquad x\in e.
\end{equation*}

\begin{proposition}\label{orthogonal_decomp_H1}
There is an energy-orthogonal decomposition
 $H^1_{v_0}(\Gamma)=H^1_0(\Gamma)\oplus_{\mathfrak a_{v_0}}V_{\ell,v_0}(\Gamma)$,
where $\bigoplus_{\mathfrak a_{v_0}}$ is the orthogonal direct sum with respect to $\mathfrak a_{v_0}$. For $f\in H^1_{v_0}$ the $V_{\ell,v_0}$ component is exactly the continuous piecewise-linear interpolant of the vertex values of $f$.
\end{proposition}

The full projection argument is in Appendix~\ref{app pinned v0}.

\begin{theorem}[Bridge representation]\label{bridge_theorem}
There exists a realization of the pinned field together with independent centered Gaussian processes $B$ and $U_\ell$ such that
 $u^\circ=B+U_\ell$.
The Cameron-Martin spaces of $B$ and $U_\ell$ are $H^1_0(\Gamma)$ and $V_{\ell,v_0}(\Gamma)$, respectively.  The restrictions $B|_e$ are independent standard Brownian bridges on the edge intervals $[0,\ell_e]$, and $B(v)=0$ at every vertex.  Moreover,
\begin{equation}\label{vertex_interpolant_process}
 U_\ell(x)=\sum_{i\ne0}a_i\varphi_i(x),
 \quad a_i=u^\circ(v_i).
\end{equation}
Thus the entire law of the vertex values is carried by the finite-dimensional piecewise-linear component, whereas the bridge component describes the independent within-edge fluctuations conditional on the vertex values.
\end{theorem}

At the Cameron-Martin level, the orthogonal sum above yields independent Gaussian components: the $H^1_0$ part splits into edgewise Brownian bridges and the finite-dimensional part is the nodal interpolant of the vertex values. The complete calculation via the reproducing-kernel Hilbert space is in Appendix~\ref{app pinned v0}.

\subsection{Pinned precision and the intrinsic precision}\label{precision}

We now compute the precision matrix \emph{from the pinned field}. Enumerate the vertices as
$\mathcal V=\{v_0,v_1,\ldots,v_{m-1}\}$, and let
 $a^{(0)}=\left(u^\circ(v_1),\ldots,u^\circ(v_{m-1})\right)^\top$ and 
define the $(m-1)\times(m-1)$ pinned stiffness matrix with elements
\begin{equation}\label{M0_def}
 (M_0)_{ij}:=\int_\Gamma \varphi_i'(x)\varphi_j'(x)\,dx,
 \quad i,j\in \{1,\ldots, m-1\}.
\end{equation}

\begin{theorem}\label{pinned_precision}
For a connected metric graph,
 $a^{(0)}\sim N(0,M_0^{-1})$,
and $M_0$ is symmetric positive definite.
\end{theorem}

In the nodal basis, the Cameron-Martin Gram matrix of the finite-dimensional component is $M_0$, hence $M_0$ is its precision; pinning removes the constant null direction.  Details are in Appendix~\ref{app pinned v0}.

For distinct vertices, an edge of length $\ell_e$ connecting $v_i$ and $v_j$ contributes ${(x_i-x_j)^2}/{\ell_e}$ to the energy of a piecewise-linear function. Consequently (cf. proof of Proposition~\ref{full_intrinsic_precision}), for $i,j\ne0$, we have
\begin{equation*}
 (M_0)_{ii}
 =\sum_{\substack{e\in\mathcal{E}_i}}\frac1{\ell_e},\qquad
 (M_0)_{ij}
 =-\sum_{\substack{e \in \mathcal{E}_i \cap \mathcal{E}_j}}\frac1{\ell_e} \,\ ; \,\ i\ne j.
\end{equation*}
Edges connecting $v_i$ to the pinned vertex $v_0$ therefore contribute to the diagonal of $M_0$.  A self-loop contributes no vertex-energy term, because a continuous piecewise-linear function has equal values at the two ends of the loop and is therefore constant along that edge; its within-edge randomness remains in the Brownian bridge component.

To identify the singular intrinsic precision without referring to an improper unpinned Gaussian vector, define the full $m\times m$ stiffness matrix
\begin{equation}\label{Q_def}
 Q_{ij}:=\int_\Gamma \varphi_i'(x)\varphi_j'(x)\,dx,
 \quad 0\le i,j\le m-1.
\end{equation}
Then, by construction, $M_0=Q_{-0,-0}$, where $Q_{-k,-k}$ denotes $Q$ after the deletion of the row and the column associated with vertex $v_k$. More generally, pinning at $v_k$ gives the proper vertex precision $Q_{-k,-k}$.

\begin{proposition}\label{full_intrinsic_precision}
The matrix $Q$ is symmetric positive semidefinite,
 $Q\mathbf1=0$,
 $\ker Q=\operatorname{span}\{\mathbf1\}$, and 
 $\operatorname{rank}(Q)=m-1$.
Moreover,
\begin{equation}\label{Q_entries}
  Q_{ii}=\sum_{\substack{e \in \mathcal{E}_i}}\frac1{\ell_e}, \quad Q_{ij}=-\sum_{\substack{e\in \mathcal{E}_i \cap \mathcal{E}_j}}\frac1{\ell_e} \,\ ; \,\  i\neq j.
\end{equation}

Thus $Q_{ij}=0$ whenever distinct vertices $v_i$ and $v_j$ are not adjacent.  Parallel edges contribute additively and self-loops contribute zero to $Q$.  Equivalently, if $f_x=\sum_i x_i\varphi_i$, then
\begin{equation}\label{energy_Q_identity}
 x^\top Qx=\int_\Gamma |f'(t)|^2\,dt
 =\sum_{0\leq i<j\leq m-1}
   \sum_{\,\ e\in\mathcal{E}_i\cap\mathcal{E}_j}
   \frac{(x_i-x_j)^2}{\ell_e}.
\end{equation}
\end{proposition}

This is the edgewise Dirichlet energy identity.  It implies positive semidefiniteness and identifies the constant nullspace; the entrywise formula gives the graph sparsity pattern.  Details are in Appendix~\ref{app pinned v0}.

The construction above is the precise continuous-to-discrete connection.  Every pinning produces a proper Gaussian vector whose precision is the corresponding principal submatrix of one and the same singular sparse matrix $Q$.  In the standard terminology of intrinsic Gaussian Markov random fields, the full matrix $Q$ is therefore the order-one intrinsic precision associated with this compatible family of pinned vertex distributions.  The familiar expression \cite{rueheld05}
 $\pi(x)\propto\exp\!\left(-\tfrac12x^\top Qx\right)$
is only a formal intrinsic density on $\mathbb R^m$, because $Q$ is singular; it is not an ordinary Gaussian density and does not define an ordinary covariance matrix on the unconstrained space. If $\tau\ne1$ in the SPDE, the corresponding precision is $\tau^2Q$.

Finally, a discrete constraint such as $\mathbf1^\top x=0$ may be used computationally to select one representative of the singular model, but it must not be confused with the continuous constraint $\int_\Gamma \bar u(x)dx=0$.  In general these constraints are different: edge lengths enter the integral of the piecewise-linear component, and the Brownian bridge component has a random sample integral.

\section{Exact nonparametric regression with intrinsic priors}\label{sec:regression}

We now use the structure of the intrinsic field with $\alpha=1$ to propose an exact nonparametric regression method on metric graphs. The estimator minimizes a least-squares criterion penalized by the Dirichlet energy, and has an exact solution given a set of vertices. Theorem~\ref{thm:exact_representer} shows that, once the data points are added as vertices, the minimizer is piecewise linear and is computed exactly from one sparse linear system. Section~\ref{sec: bayesian} gives its Bayesian interpretation, where using the intrinsic field is interpreted as setting a prior, even though the target is a pointwise estimation. Building on this, Section~\ref{sec:covariates} incorporates covariates into the regression. A second-order extension is proposed in Section~\ref{sec:second_order_extension}. An illustrative numerical experiment of the method may be found in Section~\ref{app: tadpole}.

Let $(s_i,y_i)$, $i=1,\ldots,n$, with $n\geq1$, be observations on $\Gamma=(\mathcal V,\mathcal E)$. For each edge
$e\cong[0,\ell_e]$, list its distinct interior observation
locations as $0<t_{e,1}<\cdots<t_{e,k_e}<\ell_e$, and set
$t_{e,0}=0$ and $t_{e,k_e+1}=\ell_e$. Define
$\Gamma_{\mathrm{obs}}
=(\mathcal V_{\mathrm{obs}},\mathcal E_{\mathrm{obs}})$ by
$
 \mathcal V_{\mathrm{obs}}
 =\mathcal V\cup\{s_1,\ldots,s_n\},
$
where $\mathcal E_{\mathrm{obs}}$ consists of the segments
$[t_{e,j},t_{e,j+1}]$, $j=0,\ldots,k_e$, of each original edge
$e$, with their inherited lengths. Thus every observation location
is a vertex of $\Gamma_{\mathrm{obs}}$. By
Corollary~\ref{add vertices}, the subdivision preserves the
positive spectral resolution of the Kirchhoff-Laplacian, the
intrinsic law, and the Dirichlet energy.

\begin{samepage}
For $\lambda>0$, define
\begin{align}\label{eq:J}
 J_\lambda(f):=
 \frac1n\sum_{i=1}^n\bigl(y_i-f(s_i)\bigr)^2
 +\lambda\int_{\Gamma_{\mathrm{obs}}} |f'(x)|^2\,dx,
 \quad f\in H^1(\Gamma_{\mathrm{obs}}),  
\end{align}
and consider the variational problem
\begin{equation}\label{first order problem}
 \widehat f=\argmin_{f\in H^1(\Gamma_{\mathrm{obs}})}J_\lambda(f).
\end{equation}
\end{samepage}

To analyze \eqref{first order problem}, we compare each admissible function with the piecewise-affine interpolant of its values at the vertices of $\Gamma_{\mathrm{obs}}$.

Let $V_\ell(\Gamma_{\mathrm{obs}})$ be the space of continuous functions that are affine on every edge of the refined graph. Define $I_\ell:H^1(\Gamma_{\mathrm{obs}})\to V_\ell(\Gamma_{\mathrm{obs}})$ by $I_\ell f(v)=f(v)$ for every $v\in\mathcal V_{\mathrm{obs}}$, including vertices without observations. On an oriented edge $e\in\mathcal E_{\mathrm{obs}}$ identified with $[0,\ell_e]$, with initial vertex $v_e^-$ and terminal vertex $v_e^+$, the interpolant has the explicit form
\begin{equation*}
 (I_\ell f)_e(t)
 =\left(1-\frac{t}{\ell_e}\right)f(v_e^-)
  +\frac{t}{\ell_e}f(v_e^+),
 \qquad 0\leq t\leq\ell_e.
\end{equation*}
This formula also covers self-loops: the two endpoint values agree, so $I_\ell f$ is constant there.  On every edge, $(I_\ell f)'_e=\bigl(f(v_e^+)-f(v_e^-)\bigr)/\ell_e$ and $f-I_\ell f$ vanishes at both endpoints; hence their derivatives are orthogonal in $L^2(e)$.
Enumerate $\mathcal V_{\mathrm{obs}}=\{v_1,\ldots,v_m\}$, and let $\{\varphi_j\}_{j=1}^{m}$ be the corresponding nodal basis of $V_\ell(\Gamma_{\mathrm{obs}})$.  Set $y=(y_1,\ldots,y_n)^\top$ and define $A\in\mathbb R^{n\times m}$ and $Q\in\mathbb R^{m\times m}$ by
\[
 A_{ij}=\varphi_j(s_i),\qquad
 Q_{jk}=\int_{\Gamma_{\mathrm{obs}}}\varphi_j'(t)\varphi_k'(t)\,dt.
\]
Thus $Q$ is the Gram matrix constructed in \eqref{Q_def}, now applied to the refined graph.  Each row of $A$ has one nonzero entry, equal to one; repeated observations at the same location give repeated rows.

The following theorem gives an exact finite-dimensional representation of the minimizer.
\begin{theorem}[Exact regression representer theorem]
\label{thm:exact_representer}
For every $f\in H^1(\Gamma_{\mathrm{obs}})$,
\begin{equation}\label{exact_energy_split}
 J_\lambda(f)
 =J_\lambda(I_\ell f)
  +\lambda\|(f-I_\ell f)'\|_{L^2(\Gamma_{\mathrm{obs}})}^2.
\end{equation}
The problem \eqref{first order problem} has a unique minimizer $\widehat f\in V_\ell(\Gamma_{\mathrm{obs}})$, given by
$
 \widehat f=\sum_{j=1}^{m}\widehat x_j\varphi_j,
$
where $\widehat x$ is the unique solution of the finite-dimensional problem
\begin{equation}\label{finite_variational_problem}
 \widehat x=\argmin_{x\in\mathbb R^m}
 \left\{\frac1n\|y-Ax\|^2+\lambda x^\top Qx\right\}.
\end{equation}
The unique coefficient vector is given explicitly by
$
\widehat x=(A^\top A+n\lambda Q)^{-1}A^\top y.
$
\end{theorem}
The proof is in Appendix~\ref{app exact regression}.
Although $\widehat f=\sum_{j=1}^{m}\widehat x_j\varphi_j$ has the familiar
form of a piecewise-linear finite-element solution, it is the exact
minimizer over $H^1(\Gamma)$. Edge subdivision identifies $H^1(\Gamma)$ with $H^1(\Gamma_\text{obs})$ and leaves the intrinsic law and the Dirichlet energy unchanged (see Corollary~\ref{add vertices}). Inserting the observation locations as vertices is therefore a subdivision of the graph, not a mesh refinement, and no discretization parameter or approximation error enters.

\subsection{Bayesian interpretation and MAP estimate} \label{sec: bayesian}

The loss \eqref{eq:J} also has a Bayesian
interpretation under a partially improper Gaussian prior on $f$
\cite{wahba1978}. Suppose $y_i=f(s_i)+\varepsilon_i$, where the
measurement errors are independent $N(0,\sigma^2)$ variables,
independent of $f$. Since all observation locations are vertices of
$\Gamma_{\mathrm{obs}}$, the vertex vector
$x=(f(v_1),\ldots,f(v_m))^\top$ satisfies
$
  \bigl(f(s_1),\ldots,f(s_n)\bigr)^\top=Ax.
$
The likelihood is therefore \[ \pi(y\mid x)\propto
  \exp\left\{-\frac{1}{2\sigma^2}\|y-Ax\|^2\right\}.\]

For the prior, we combine the intrinsic Gaussian field constructed
above with a flat prior on the overall level of $f$, so the prior is
proper modulo constants (polynomials of degree zero).
Let $\sigma_u^2>0$ denote the variance scale of the intrinsic field.
This function-space construction induces the formal prior factor
\[
  \pi(x)\propto
  \exp\left\{-\frac{1}{2\sigma_u^2}x^\top Qx\right\}.
\]
Writing $x=\mu\mathbf 1_m+u$, with $\mathbf 1_m^\top u=0$, gives
$x^\top Qx=u^\top Qu$ because $Q\mathbf 1_m=0$. The prior is therefore
Gaussian and proper for $u$, while its factor is constant in $\mu$.
Since $A\mathbf 1_m=\mathbf 1_n$, $\mu$ acts as an intercept in the
observation model.
The same constant null direction occurs in the intrinsic RW1 prior
used in INLA \cite{rueheld05, rue2009inla, SorbyeRue2014}.

By Theorem~\ref{bridge_theorem}, applied to $\Gamma_{\mathrm{obs}}$,
the remaining variation in $f$ is described by $ f=\sum_{j=1}^m x_j\varphi_j+\sigma_u B $, where $B$ consists of independent standard Brownian bridges on the
refined edges and is independent of the vertex component. Since
$B(s_i)=0$ at every observation location, the likelihood does not
involve $B$. For fixed $\sigma_u^2$, the posterior law of the bridge
component $\sigma_u B$ is therefore identical to its prior law.

At least one observation identifies the constant direction, making
the posterior proper. Comparing the negative log posterior with
\eqref{finite_variational_problem} shows directly that $\widehat x$, in \eqref{finite_variational_problem},
is the MAP estimate when $\lambda=\sigma^2/(n\sigma_u^2)$.
Thus, apart from the normalization by $n$, $\lambda$ is the ratio of
the measurement-error variance to the intrinsic-field variance scale.

\begin{remark}

In the machine learning literature, fitting and smoothing data over graphs is frequently achieved via regularization utilizing the discrete graph Laplacian $L_g$ (see, e.g., \cite{graph_learning}), as in
$\hat f = \argmin_{f \in \mathbb{R}^m}\left\{ \sum_{i=1}^n (f(s_i) - y_i)^2 + \lambda f^\top L_g f \right\}$.
The graph Laplacian term can be expanded as $f^\top L_g f = \frac{1}{2}\sum_{i \sim j} w_{ij}(f_i - f_j)^2$, where $w_{ij}$ represents edge weights, and for $w_{ij}=\sum_{e \in \mathcal E_i \cap\mathcal E_j} 1/ \ell_e$ it matches exactly the quadratic form $f^\top Q f$, with $Q$ as in Section~\ref{precision}. While existing graph Laplacian regularization methods are typically motivated through discretizations or asymptotic connections to continuous geometric domains (see~\cite{convergence_laplacian_icml10}), this work provides a continuous probabilistic origin for Laplacian-type quadratic forms on metric graphs via intrinsic fields, which may further justify the use of graph Laplacian regularization methods.

\end{remark}

\subsection{Extension to covariates}\label{sec:covariates}

Incorporating covariates follows analogously. Consider the model
$y_i =  X_i^\top \beta + f(s_i) + \varepsilon_i$, $\varepsilon_i \sim {N}(0,\sigma^2)$, given data $\{ (s_i,y_i) \}_{i=1}^n$ on $\Gamma_\text{obs}$, where $X_i \in \mathbb{R}^p$ represents the covariates at observation $i$ and $\beta \in \mathbb{R}^p$ the vector of associated coefficients. The design matrix $X = (X_1 , \dots , X_n )^\top$ has no intercept column, since the constant direction of the intrinsic field plays that role. The estimator minimizes 
\[
\frac{1}{n} \sum_{i=1}^n\left(y_i-X_i^{\top} \beta-f\left(s_i\right)\right)^2+\lambda \int_{\Gamma_{\mathrm{obs}}}\left|f^{\prime}(x)\right|^2 d x
\] over $f \in H^1(\Gamma_\text{obs})$ and $\beta \in \mathbb{R}^p$. Analogously to the case without covariates, the minimization problem reduces to 
\[ 
( \hat x, \hat \beta) = \argmin_{x\in \mathbb{R}^m, \beta \in \mathbb{R}^p } \left\{ \frac{1}{n}
\|y - X \beta - Ax \|^2
+ \lambda x^\top Q x \right\},
\]
which differentiating with respect to $\beta$ and $x$ yields the normal equations
\begin{equation}\label{covariate_block_system}
    \begin{cases}
   X^\top(X \beta+A x-y)=0 \\
    A^{\top}(X \beta+A x-y)+n \lambda Q x=0 .
\end{cases}
\end{equation}

Assuming that $[\mathbf 1_n,X]$ has full column rank, for $(b,v)\in\mathbb R^p\times\mathbb R^m$, the quadratic form of the matrix in \eqref{covariate_block_system} is $\|Xb+Av\|^2+n\lambda\,v^\top Qv$. Since $\ker Q=\operatorname{span}\{\mathbf 1_m\}$ and $A\mathbf 1_m=\mathbf 1_n$, it vanishes only if $v=t\mathbf 1_m$ and $Xb+t\mathbf 1_n=0$, which forces $t=0$ and $b=0$. Hence the block system is positive definite and the solution is unique. Conversely, if $\mathbf 1_n=Xb$ for some $b$, then $(-b,\mathbf 1_m)$ lies in the kernel of the block matrix, so the intercept and the constant direction of the field cannot be separated. Since $X^\top X$ is invertible, eliminating $\beta$ gives $\hat x=\bigl(A^\top(I-P_X)A+n\lambda Q\bigr)^{-1}A^\top(I-P_X)y$, and $\widehat\beta=(X^\top X)^{-1}X^\top(y-A\widehat x)$, where $P_X=X(X^\top X)^{-1}X^\top$.

As in Section~\ref{sec: bayesian}, the problem admits a Bayesian interpretation. With a flat prior on $\beta$ and the intrinsic prior for $x$, we have that $(\hat x , \hat \beta)$ is the MAP estimate when $\lambda=\sigma^2/(n\sigma_u^2)$.

\section{An exact second-order extension}\label{sec:second_order_extension}

We may also conduct exact nonparametric regression on metric graphs by considering a second-order penalty on a suitable space. This section constructs the intrinsic field for $\alpha=2$ and the resulting exact estimator. The field plays the role of a second-order random walk (RW2) on the graph, with the difference that the Kirchhoff condition forces $ f'= 0$ at vertices of degree one. Thus, only the constants are unpenalized, while the classic RW2 on an interval also leaves linear trends unpenalized.

Theorem~\ref{thm:exact_representer} is exact because continuous piecewise-linear functions belong to $H^1(\Gamma_{\mathrm{obs}})$, the space over which the first-order problem is posed. For a second-derivative penalty these functions are no longer admissible. Regression with this penalty over $\mathcal D (\mathcal L)$ is the same problem studied in \cite{clemente26biometrika} with Kirchhoff but without Dirichlet boundary data \cite[Remark~3]{clemente26biometrika}, and their space $H^2_\text{NK}(\Gamma)$ coincides with $\mathcal D (\mathcal L)$. They note that, unlike the classical smoothing spline, its minimizer has no closed form, and resort to a computation by approximation using linear elements in a mixed finite-elements discretization. Theorem~\ref{thm:second_order_exact_representer} shows that the minimizer is a function that is cubic on each edge of $\Gamma_{\mathrm{obs}}$ and satisfies the Kirchhoff conditions, that is, an element of the finite-dimensional space $V_2(\Gamma_{\mathrm{obs}})$ defined below, so it is computed exactly by one sparse solve. 

 In Section~\ref{sec:second_order_mixed_fem} we compare our exact second-order method with the mixed finite-element solution of \cite{clemente26biometrika}. Proofs are given in Appendix~\ref{app second order}. An illustrative numerical experiment of this second-order extension may be found in Section~\ref{app: tadpole}, as well as a comparison with the first-order version of Section~\ref{sec:regression}.

\subsection{The intrinsic field for $\alpha=2$}

For $\alpha=2$, the unit-scale intrinsic equation is
$\mathcal L u=\mathcal W_\perp$, interpreted on the quotient by constants. Additional properties for this field, such as pinning and the bridge representation are relegated to Appendix~\ref{app second order}. Its precision operator is $\mathcal L^2$, with quadratic form $\int_\Gamma |f''(t)|^2\,dt =\|\mathcal Lf\|_{L^2(\Gamma)}^2.$

The form domain is $\mathcal D(\mathcal L)$, and by Proposition~\ref{kernel_laplacian} in Appendix~\ref{app 1 auxiliary laplacian}, the form vanishes only on constants. This provides an intrinsic counterpart of the derivative-augmented representations in \cite{bolin2023c}. Compared with the first-order case, two additional features must be accounted for. First, retaining a sparse precision matrix requires both vertex values and first derivatives at incident edge ends. Second, at a branching vertex these derivatives need not coincide: the Kirchhoff condition constrains their sum but does not determine them individually. We therefore introduce local derivative coordinates that enforce the
Kirchhoff condition.

Let $\mathcal{P}_3(e)$ denote the polynomials of degree at most $3$ on the edge $e$, and define \[V_2(\Gamma):= \{ f \in \mathcal{D}(\mathcal{L}) : f_e \in \mathcal{P}_3(e)\text{ for every }e\in\mathcal{E} \}.\]

A function in $V_2( \Gamma )$ is determined by its values and its outward derivative at the vertices. Let $a=(f(v_1), \dots, f(v_m) )^\top$ collect the vertex values of $f$. At a vertex $v$ of degree $d_v$ with self-loops counted separately, the Kirchhoff condition constrains the outward derivatives only through their sum. We parametrize the derivatives by $d_v - 1$ free coordinates $\eta_v$, yielding the global coordinate vector $x=( a^\top , \eta_{v_1}^\top, \dots, \eta_{v_m}^\top)^\top \in \mathbb{R}^{2r}$, where $r = |\mathcal{E}|$, since $ m + \sum_{v \in \mathcal{V}} (d_v-1) = 2r$. Let $\varphi^{(2)}_j\in V_2(\Gamma)$ be the function with global coordinate vector $e_j$. 
These functions form a basis of $V_2(\Gamma)$ and satisfy $\varphi^{(2)}_j(v_k)=\delta_{jk}$ for $k\le m$. The energy Gram matrix (see Appendix~\ref{app second order}) of this basis is
\begin{equation}\label{eq:Q2}
  (Q_2)_{ij}:=\int_\Gamma(\varphi^{(2)}_i)''(t)\,(\varphi^{(2)}_j)''(t)\,dt,\qquad
  Q_2=\sum_{e\in\mathcal E}R_e^\top K_eR_e .
\end{equation}

Here $R_{e} \in \mathbb{R}^{4 \times 2 r}$ maps $x$ to the values and outward derivatives at the two ends of $e$, and $K_{e}$ is the $4 \times 4$ stiffness matrix given in Lemma~\ref{lem:second_order_edge_energy}. Each $R_{e}$ has at most six nonzero columns, so $Q_{2}$ is sparse with the pattern of the graph. The following result is the second-order counterpart of Proposition~\ref{full_intrinsic_precision}.

\begin{proposition}
\label{second_order_full_intrinsic_precision}
The matrix $Q_2\in\mathbb R^{2r\times2r}$ is symmetric positive
semidefinite and, for $f=\sum_{j=1}^{2r}x_j\varphi_j^{(2)}$,
\begin{equation}\label{second_order_energy_Q_identity}
 x^\top Q_2x=\int_\Gamma |f''(t)|^2\,dt
 =\sum_{e\in\mathcal E}(R_ex)^\top K_e(R_ex).
\end{equation}
Its kernel and rank are
\begin{equation}\label{second_order_rank}
 \ker Q_2=\operatorname{span}\{c\},\qquad
 c=(\mathbf1_m^\top,\mathbf0_{2r-m}^\top)^\top,\qquad
 \operatorname{rank}(Q_2)=2r-1.
\end{equation}
\end{proposition}

\subsection{Exact second-order regression}

Let $\Gamma_{\text {obs }}$ be the refined graph of Section~\ref{sec:regression}. Recall that inserting an observation location as a degree-two vertex does not change $\mathcal{D}(\mathcal{L})$, i.e. continuity and the Kirchhoff condition state that $f$ and $f^{\prime}$ are continuous at such a vertex (Corollary~\ref{add vertices}). Moreover, in this subsection $m$, $r$, $V_2$ and the coordinates refer to $\Gamma_{\mathrm{obs}}$, so $V_2=V_2(\Gamma_{\mathrm{obs}})$. Each $s_i$ is a vertex of $\Gamma_{\mathrm{obs}}$, and the observation values are vertex values.

For $f\in\mathcal D(\mathcal L)$, let $I_2f\in V_2$ be the function that is cubic on each edge of $\Gamma_{\mathrm{obs}}$ and has the same vertex values and outward derivatives as $f$ (the explicit form is given in Appendix~\ref{app second order}). Since each $s_i$ is a vertex, $(I_2f)(s_i)=f(s_i)$. Define the $n\times 2r$ matrix $(A_2)_{ij}=\varphi_j^{(2)}(s_i)$ for $ i=1,\dots,n,\; j=1,\dots,2r$. Observe that, since the basis functions of the derivative coordinates vanish at all vertices, we have that $A_2 = \left( A \,\ 0_{n \times (2r-m)} \right) $ , where $A$ is the matrix of Section~\ref{sec:regression}.

 Consider the variational problem \begin{equation} \label{problem second order}
\hat{f}=\underset{f \in \mathcal{D}(\mathcal{L})}{\operatorname{argmin}} J_{\lambda, 2}(f), \quad J_{\lambda, 2}(f):=\frac{1}{n} \sum_{i=1}^{n}\left(y_{i}-f\left(s_{i}\right)\right)^{2}+\lambda \int_{\Gamma_{\text {obs }}}\left|f^{\prime \prime}(t)\right|^{2} d t .
\end{equation}

The following result is the $\alpha=2$ analogue of Theorem~\ref{thm:exact_representer} and establishes the second-order regression:

\begin{theorem}
\label{thm:second_order_exact_representer}
For $n\geq1$ and $\lambda>0$, every $f\in\mathcal D(\mathcal L)$ satisfies
\begin{equation}\label{second_order_criterion_split}
 J_{\lambda,2}(f)=J_{\lambda,2}(I_2f)
 +\lambda\int_{\Gamma_{\mathrm{obs}}}|(f-I_2f)''(t)|^2\,dt.
\end{equation}
The problem \eqref{problem second order} has a unique minimizer
$\widehat f=\sum_{j=1}^{2r}\widehat x_j\varphi_j^{(2)}
\in V_2(\Gamma_{\mathrm{obs}})$, whose coefficient vector uniquely solves
\begin{equation}\label{second_order_finite_variational_problem}
 \widehat x=\argmin_{x\in\mathbb R^{2r}}
 \left\{\frac1n\|y-A_2x\|^2+\lambda x^\top Q_2x\right\}.
\end{equation}
Equivalently, $\widehat x$ is the unique solution of
\begin{equation}\label{second_order_normal_equations}
 (A_2^\top A_2+n\lambda Q_2)\widehat x=A_2^\top y.
\end{equation}
\end{theorem}

The extension to covariates of Section~\ref{sec:covariates} carries over to the second-order method by replacing $Q,A$ by $Q_2,A_2$ respectively. Observe that, by \eqref{second_order_rank}, $\ker Q_2=\operatorname{span}\{c\}$, and $A_2c=A\mathbf 1_m=\mathbf 1_n$. The positive-definiteness argument of Section~\ref{sec:covariates} therefore holds with $\mathbf 1_m$ replaced by $c$, under the same condition that $[\mathbf 1_n,X]$ has full column rank.

\subsection{Comparison of the exact and mixed finite-element solutions}
\label{sec:second_order_mixed_fem}

With Kirchhoff conditions and no prescribed Dirichlet values, the
regression problem in \cite[Section~3.1, Remark~3]{clemente26biometrika}
coincides with \eqref{problem second order}.  Using the nodal basis
$\{\varphi_j\}_{j=1}^m$ from Section~\ref{sec:regression}, we can write
their estimator \cite[Section~5]{clemente26biometrika} as
\[
  \widehat f_{\mathrm{FEM}}(s)
  = \sum_{j=1}^m \widehat a^{\mathrm{FEM}}_j\,\varphi_j(s),
  \qquad s\in\Gamma_{\mathrm{obs}}.
\]
This estimator is continuous and affine on each mesh edge, and hence
belongs to $H^1(\Gamma_{\mathrm{obs}})$. Since
$\varphi_j(v_k)=\delta_{jk}$, the coefficient
$\widehat a^{\mathrm{FEM}}_j$ is the fitted value at $v_j$. We show
that, for the same smoothing parameter $\lambda>0$, these coefficients
satisfy $\widehat a^{\mathrm{FEM}}_j=\widehat f(v_j)$ for
$j=1,\ldots,m$, where $\widehat f$ is the exact second-order estimator.
Thus $\widehat f_{\mathrm{FEM}}$ is the piecewise-linear interpolant
of $\widehat f$ on $\Gamma_{\mathrm{obs}}$.
 
 Assuming every observation is a vertex, evaluation in the nodal basis
$\{\varphi_j\}_{j=1}^m$ is given by the matrix $A_{ij}=\mathbf1_{\{s_i=v_j\}}$ of Section~\ref{sec:regression}.  Let $Q$ be the stiffness matrix
\eqref{Q_def} on this mesh and define the full mass matrix by
\begin{equation}\label{second_order_fem_mass_matrix}
 (R_0)_{ij}:=\int_{\Gamma_{\mathrm{obs}}}\varphi_i(t)\varphi_j(t)\,dt,
 \qquad 1\leq i,j\leq m,
\end{equation}
which is positive definite. The matrices
denoted by $\Psi$ and $R_1$ in \cite[Section~5]{clemente26biometrika}
are $A$ and $Q$, respectively.  For the linear FEM fit
$\widehat f_{\mathrm{FEM}}=\sum_{j=1}^m
(\widehat a_{\mathrm{FEM}})_j\varphi_j$, their coefficient formula reads
\begin{equation}\label{second_order_fem_value_equations}
 (A^\top A+n\lambda QR_0^{-1}Q)\widehat a_{\mathrm{FEM}}=A^\top y,
\end{equation}
where the penalty coefficient is written as $n\lambda$ to match the
loss normalization by $1/n$.  Introducing the auxiliary vector
$\widehat b=R_0^{-1}Q\widehat a_{\mathrm{FEM}}$ gives the equivalent
sparse symmetric block system
\begin{equation}\label{second_order_mixed_system}
 \begin{pmatrix}
 A^\top A&n\lambda Q\\
 n\lambda Q&-n\lambda R_0
 \end{pmatrix}
 \begin{pmatrix}\widehat a_{\mathrm{FEM}}\\\widehat b\end{pmatrix}
 =\begin{pmatrix}A^\top y\\0\end{pmatrix},
\end{equation}
which avoids forming $R_0^{-1}$. To compare this construction with the exact cubic estimator, write $x=(a^\top,\eta^\top)^\top$ with
$\eta=(\eta_{v_1}^\top,\ldots,\eta_{v_m}^\top)^\top$, and partition $Q_2=\bigl(\begin{smallmatrix}Q_{aa}&Q_{a\eta}\\ Q_{\eta a}&Q_{\eta\eta}\end{smallmatrix}\bigr)$.
The following proposition identifies the FEM penalty as the exact
penalty obtained by eliminating the cubic derivative coordinates.

\begin{proposition}
\label{prop:second_order_value_precision}
The matrix $Q_{\eta\eta}$ is positive definite, and
\begin{equation}\label{eq:second_order_value_precision}
 Q_{aa}-Q_{a\eta}Q_{\eta\eta}^{-1}Q_{\eta a}
 =QR_0^{-1}Q.
\end{equation}
The system
\eqref{second_order_mixed_system} has a unique solution, and $\widehat a_{\mathrm{FEM}}$ equals the vertex-value
vector $\widehat a$ of the exact estimator $\widehat f$ in
Theorem~\ref{thm:second_order_exact_representer}.
\end{proposition} 

Therefore we have $\widehat f_{\mathrm{FEM}}=I_\ell\widehat f$ and the mixed FEM fit agrees with
the exact cubic at the mesh vertices but generally differs between them, agreeing at prediction locations only if these are also added to the mesh. The mixed finite-element fit is exact at mesh vertices, so exact
predictions at additional locations can be obtained by including them
as vertices before fitting. The exact cubic estimator avoids this
larger solve: once $\widehat x$ is computed, each prediction requires
only the four-term evaluation
$\widehat f_e(t)=\boldsymbol\varphi_e^{(2)}(t)^\top R_e\widehat x$.

\section{Illustrative example on tadpole graph}\label{app: tadpole}

We illustrate the proposed methodology of Section~\ref{sec:regression} with a controlled  simulation on a tadpole graph, 
consisting of a unit circle joined to a tail of length $1$. 
The graph is constructed using the \texttt{MetricGraph} R package.
For observations $\{(s_i,y_i)\}_{i=1}^n$ at vertices of the metric graph
$\Gamma$, we fit the model by minimizing $J_\lambda$ in \eqref{eq:J}, where
$\lambda>0$ determines the relative influence of the Gaussian field and measurement error on the fit.
The true signal is a Gaussian ``bump'' in $d_\Gamma$ distance along the graph with a vertex $v_0$ as reference, given by $f(v) = \exp \{ -d_{\Gamma}(v, v_0)^2 / (2\sigma_f^2)  \}$ with $\sigma_f = 0.4$ and $v_0$ taken on the cycle diametrically opposite the 
tail attachment. We define $m$ equally spaced vertices over the graph, with $m$ ranging over
$\{100, 200, 500, 1000, 2000, 5000, 10000\}$, and $n=0.1m$ observations are sampled uniformly from the vertex set. The true signal at sample points $\{s_i\}_{i=1}^n$ is perturbed by measurement noise,
$\varepsilon_i \sim \mathcal{N}(0, 0.1^2)$, yielding $y_i = f(s_i) + \varepsilon_i$.

\begin{figure}[t]
\centering
\IfFileExists{tadpole_simulation.pdf}{%
\includegraphics[width=.9\linewidth]{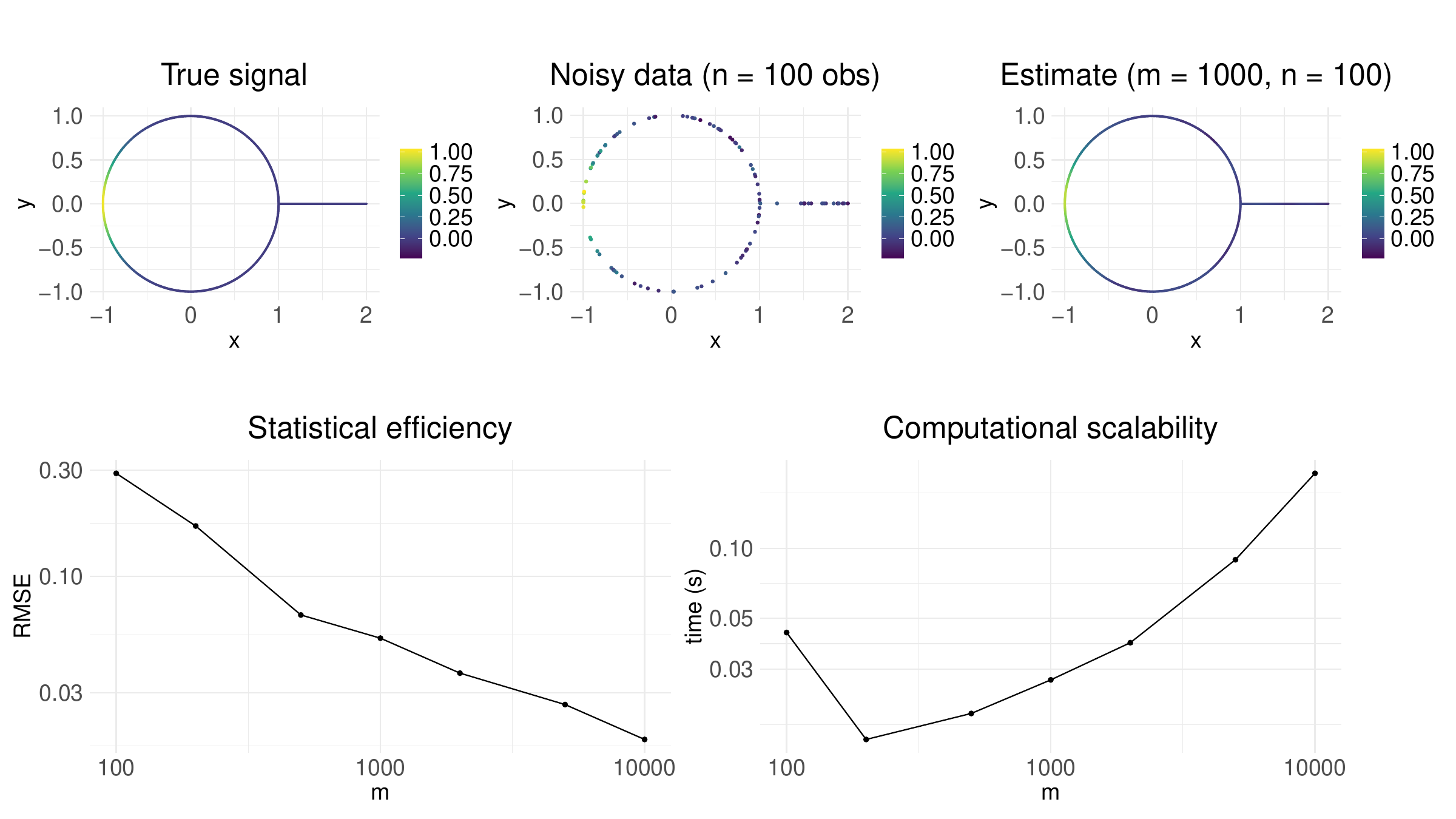}%
}{%
\fbox{\parbox[c][4.3cm][c]{.86\linewidth}{\centering\textit{Tadpole simulation figure not included in the uploaded source files.}}}%
}
\caption{Simulation on the tadpole graph. 
Top: true signal (left), noisy data (middle), and estimate at $m = 1000$ vertices with $n=100$ observations (right).
Bottom: root mean squared error (left) and wall-clock time including GCV selection (right), as $m$ and $n=0.1m$ increase, both on a log-log scale.}
\label{fig:tadpole}
\end{figure}

At the observation locations, the fitted values are $\widehat y_\lambda=S_\lambda y$, where the $n\times n$ fitted-value matrix is
\begin{equation*}
 S_\lambda=A(A^\top A+n\lambda Q)^{-1}A^\top.
\end{equation*}
For each $m$, we select $\lambda$ from a logarithmically spaced grid by minimizing the generalized cross-validation criterion \cite{golubheathwahba1979}
\begin{equation*}
 \operatorname{GCV}(\lambda)
 =\frac{n^{-1}\|y-S_\lambda y\|^2}
 {\bigl(1-n^{-1}\operatorname{tr}(S_\lambda)\bigr)^2}.
\end{equation*}
For efficiency, instead of computing $\operatorname{tr}(S_\lambda)$ exactly, we estimate the trace with Hutchinson's estimator \cite{hutchinson1989} based on $30$ Rademacher probes:
$
 \widehat{\operatorname{tr}(S_\lambda)}=\frac1{30}\sum_{r=1}^{30}z_r^\top S_\lambda z_r,
$
where the vectors $z_r\in\{-1,1\}^n$ are independent, and their entries are independent with $\Pr(z_{r,i}=1)=\Pr(z_{r,i}=-1)=1/2$. 
Figure~\ref{fig:tadpole} shows that, at $m=1000$, the fitted signal captures the bump on the cycle without leakage onto the tail (top row). Across the tested graph sizes, the bottom row reports root mean squared error against the true signal over all vertices and total wall-clock time, including the GCV sweep over candidate values of $\lambda$.

\subsection{Comparison of first- and second-order fits on the tadpole graph}
\label{sec:tadpole_comparison}

\begin{figure}[t]
\centering
\includegraphics[width=.4\linewidth]{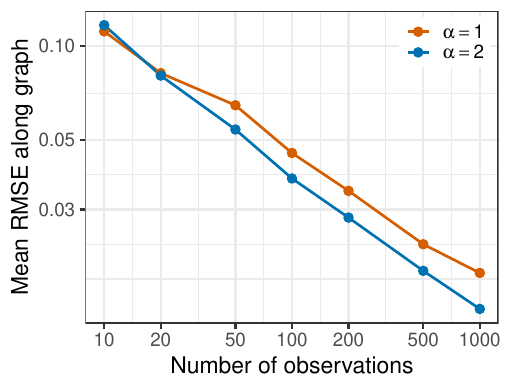}
\includegraphics[width=.4\linewidth]{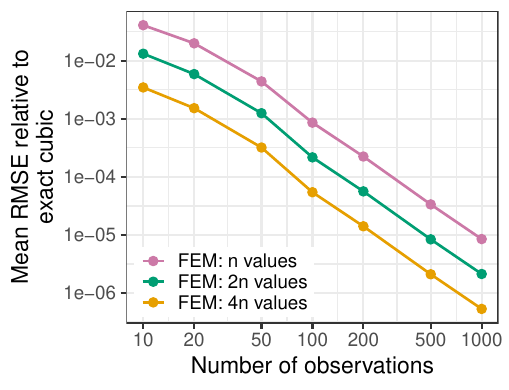}
\par\medskip
\includegraphics[width=0.8\linewidth]{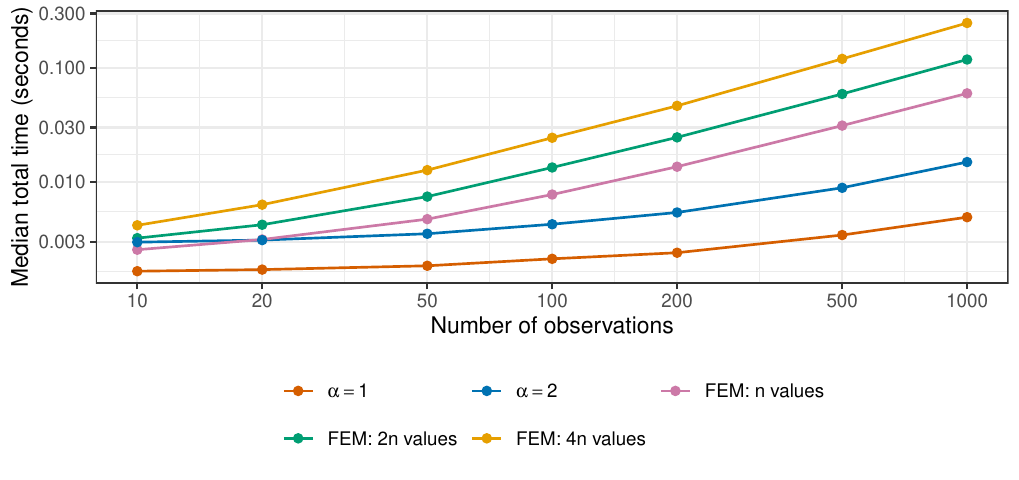}
\caption{Tadpole comparison over 100 repetitions.
Top left: mean RMSE for $\alpha=1$ and $\alpha=2$; top right: mean FEM error relative
to the exact cubic at common $\lambda$.
Bottom: median runtime, including setup, GCV and prediction.}
\label{fig:tadpole_comparison}
\end{figure}

We compare exact fits for $\alpha=1$ and $\alpha=2$
(Section~\ref{sec:second_order_extension}) with mixed linear FEM in
\texttt{fdaPDE} on a metric graph $\Gamma$ consisting of a cycle of length
$2\pi$ joined to a unit tail.
For cycle arclength $s\in[0,2\pi]$ from the junction, the $C^1$ signal is
$f(s)=(1-(s-\pi)^2)^2$ when $|s-\pi|<1$, and zero elsewhere, satisfying
the graph conditions.
For each $n\in\{10,20,50,100,200,500,1000\}$, we choose observation locations
$\{s_i\}_{i=1}^n$ equally spaced on each branch of $\Gamma$, with counts
approximately proportional to length. We generate observations
$\{(s_i,y_i)\}_{i=1}^n$ by $y_i=f(s_i)+\varepsilon_i$, where
$\varepsilon_i\sim\mathcal N(0,0.1^2)$ independently.
All methods use the same 100 independent datasets at each $n$.
Nested FEM meshes contain all observations and have
$n$, $2n$, or $4n$ value coefficients.

Writing $A$ and $Q$ for the observation matrix and precision ($A_2$ and $Q_2$ for $\alpha=2 $), the fitted values are $\widehat y_\lambda=S_\lambda y$, where
$y=(y_1,\ldots,y_n)^\top$ and
$
 S_\lambda=A(A^\top A+n\lambda Q)^{-1}A^\top.
$
Again we minimize the generalized cross-validation criterion \cite{golubheathwahba1979} $\operatorname{GCV}(\lambda)$,
which adjusts residual error for effective degrees of freedom
$\operatorname{tr}(S_\lambda)$. To avoid computing the trace exactly, we use
Hutchinson's estimator \cite{hutchinson1989},
$
 \widehat{\operatorname{tr}(S_\lambda)}
 =\frac1{100}\sum_{r=1}^{100}z_r^\top S_\lambda z_r,
$
with independent Rademacher vectors $z_r\in\{-1,1\}^n$, whose entries
independently equal $\pm1$ with probability $1/2$.
Probes remain fixed across 25 logarithmically spaced candidates.
The $\alpha=2$ methods share the grid; \texttt{fdaPDE} receives $n\lambda$
to match the normalized loss.
Both exact methods use SuiteSparse's \texttt{CXSparse} Cholesky solver
\cite{davis2006direct} with approximate minimum-degree ordering.

RMSE averages squared error over graph length before taking its square root,
using 50,000 quadrature points. Figure~\ref{fig:tadpole_comparison} shows
lower error for $\alpha=2$ at moderate and larger $n$; both exact implementations
are faster than FEM for $n\geq50$. At the $\lambda$ selected by the exact $\alpha=2$ fit,
observation-node fits agree numerically, while linear FEM interpolation
approaches the exact cubic as the mesh is refined.

\section{Application to the London house-price data}\label{sec:application}

We apply the proposed methodology with covariates to the London house-price dataset from \cite{Lu2014} previously analyzed by \cite{clemente26biometrika}, consisting of $n = 1{,}593$ residential property sales after removal of duplicated records. The response is the logarithm of the sale price; covariates are the floor area in square meters (\texttt{FLOORSZ}), an indicator for the presence of two or more bathrooms (\texttt{BATH2}), and the percentage of professional or managerial residents in the surrounding census ward (\texttt{PROF}). We also run the methods GWR \cite{Lu2014} and SR-PDE \cite{azzimonti2014,sangalli2013} for metric graphs \cite{clemente26biometrika} on the dataset and compare the results. Performance is measured by the root mean squared error, as well as by the time elapsed. The competing methods are run using the authors’ public implementations, including their data preprocessing, with timing instrumentation added; for GWR we report a version with an index-ordering correction, described in the notes to Table~\ref{tab:london-combined}.

The road network is extracted from the same source as in \cite{clemente26biometrika}. After removing multi-edges and self-loops and retaining the largest connected component, it comprises $96{,}673$ edges and $75{,}231$ vertices. Edge lengths are given in kilometers. Converting the network to a metric graph, we reconstruct the vertex set geometrically, merging endpoints within 1 meter, yielding a connected graph with $63{,}941$ vertices and $91{,}410$ edges. The $1{,}593$ observation locations are then inserted as vertices, again merging locations within 1 meter so that coincident sales share a vertex and produce repeated rows of $A$. This results in $1{,}527$ insertions, of which $49$ coincide with existing vertices. Finally, the resulting graph $\Gamma_{\text{obs}}$ has $65{,}419$ vertices and $92{,}888$ edges.

We fit two models, namely the nonparametric regressions of first and second-order, with $\alpha=1$ (precision $Q$), and $\alpha=2$ (precision $Q_2$) respectively, as described in Sections~\ref{sec:regression} and \ref{sec:second_order_extension}. The matrices $Q$, $Q_2$, $A$, and $A_2$ are constructed based on $\Gamma_{\text{obs}}$. No additional spatial mesh is introduced for estimation. Following Section~\ref{sec:covariates}, both models use the full intrinsic field and no intercept: $X$ contains only the three covariates, and the constant direction of the intrinsic field plays the role of the intercept. Since $[\mathbf 1_n,X]$ has full column rank, as discussed in Section~\ref{sec:covariates},  the system \eqref{covariate_block_system} is positive definite for every $\lambda>0$. The spatial unknowns are the $65{,}419$ vertex values for $\alpha=1$, and the vertex values together with the free derivative coordinates, $2r=185{,}776$, for $\alpha=2$.

The block system is assembled sparsely and factorized by sparse Cholesky. Each row of $A$ and of $A_2$ has one nonzero entry, in a vertex-value column, so $A^{\top} A$ and $A_2^{\top} A_2$ are diagonal and the spatial blocks $A^{\top} A+n \lambda Q$ and $A_2^{\top} A_2+n \lambda Q_2$ have the sparsity pattern of the network. The responses $y$ do not enter the factorized matrix. 

\begin{figure}[t]
\centering
\IfFileExists{london_residuals_map.pdf}{%
\includegraphics[width=0.8\linewidth]{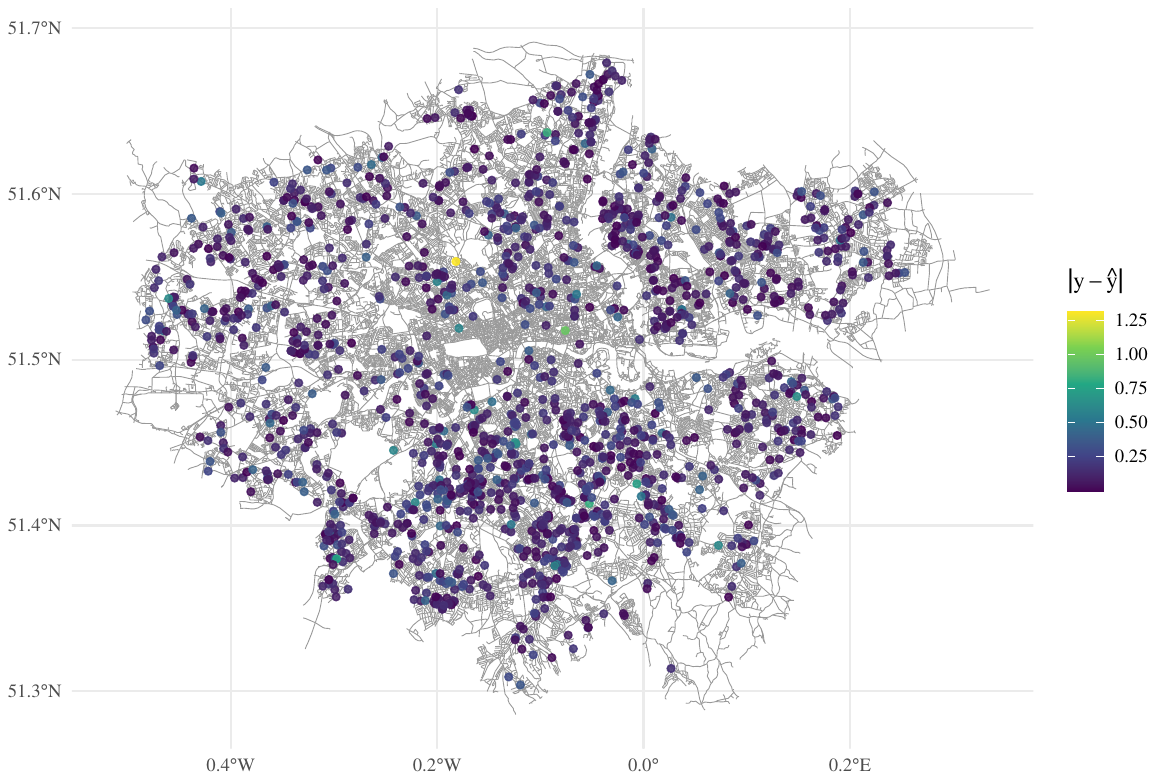}%
}{%
\fbox{\parbox[c][4.3cm][c]{.94\linewidth}{\centering\textit{London residual-map figure not included in the uploaded source files.}}}%
}
\caption{Absolute 10-fold cross-validation errors
$|y_k-\hat y_k|$ of the first-order model ($\alpha=1$) at the observation locations on the London road
network, on the log-price scale.}
\label{fig:london-residuals}
\end{figure}

For both proposed models, $\lambda$ is selected by generalized cross-validation within each training fold, over twenty logarithmically spaced values, from $10^{-6}$ to $10^{2}$ for $\alpha=1$ and from $1.4\times10^{-7}$ to $13.8$ for $\alpha=2$. The competing methods' smoothing parameter grid, $10^{[-3,\,-1.5]}$, is left as published.
The fitted covariate coefficients are reported in Table~\ref{tab:london-beta}. Predictive performance is measured by the RMSE averaged over the held-out folds of a ten-fold cross-validation. The folds, the machine and the session are the same for all methods. Figure~\ref{fig:london-residuals} shows the absolute held-out errors of the first-order model at the sale locations.

\begin{table}[t]
\centering
\begin{subtable}[t]{0.475\textwidth}
\centering
\caption{Covariate coefficients.}
\label{tab:london-beta}
\setlength{\tabcolsep}{4pt}
\begin{tabular}{@{}lrr@{}}
\toprule
Coefficient & $\alpha=1$ & $\alpha=2$ \\
\midrule
$\texttt{FLOORSZ}$ (per m$^2$)         & $0.0093$ & $0.0093$ \\
$\texttt{BATH2}$ (two or more)         & $0.0496$ & $0.0429$ \\
$\texttt{PROF}$ (per p.p.)             & $0.0098$ & $0.0093$ \\
\bottomrule
\end{tabular}
\end{subtable}
\hfill
\begin{subtable}[t]{0.51\textwidth}
\centering
\caption{Ten-fold CV RMSE and runtime.}
\label{tab:london-rmse}
\setlength{\tabcolsep}{4pt}
\begin{tabular}{@{}lrr@{}}
\toprule
Method & RMSE & Time (s) \\
\midrule
GWR$^{*}$ \cite{Lu2014}                    & $0.2060^{\dagger}$   & $48.3$ \\
SR-PDE \cite{clemente26biometrika}    & $0.2065^{\dagger}$   & $558.0$ \\
\textbf{Proposed}, $\alpha=1$          & $\mathbf{0.1978}$    & $\mathbf{15.0}$ \\
\textbf{Proposed}, $\alpha=2$          & $\mathbf{0.2001}$             & $\mathbf{63.2}$ \\
\bottomrule
\end{tabular}
\end{subtable}
\caption{London house-price application. Left: covariate coefficient
estimates from the two proposed models fitted on the full data; there is no
intercept, since the level is carried by the intrinsic field
(Section~\ref{sec:covariates}). Right:
ten-fold cross-validated RMSE on the log-price scale, averaged over folds, and total cross-validation runtime. All methods use the same folds and the same nested protocol, on the same machine.
\\[2pt]
\footnotesize $\dagger$\,GWR and SR-PDE were re-run using the accompanying public implementations. To ensure a common error convention, all RMSE values in the table were recomputed from the held-out predictions produced by these reruns, as fold-averaged RMSE. \\
$*$\,In the published GWR code, the columns of the cross-distance matrix passed to the prediction step are ordered by observation index, whereas the prediction points follow the shuffled fold order.  The corrected row aligns the two, with no other change.}
\label{tab:london-combined}
\end{table}
The first-order model attains a mean RMSE of $0.1978$ and the second-order model $0.2001$ (Table~\ref{tab:london-rmse}), against $0.2065$ for SR-PDE and $0.2060$ for GWR. The proposed estimator therefore improves upon the best alternative in this matched experiment while retaining the exact solutions as formulated above. For both proposed models, the selected $\lambda$ lies in the interior of the grid in every fold, whereas the GCV optimum of SR-PDE lies on the boundary of its published grid in nine of the ten folds.

Runtimes are reported in Table~\ref{tab:london-rmse}, and cover the cost per fold of parameter selection, fitting and prediction summed over folds. The cost of each fit at fixed $\lambda$ is dominated by the sparse factorization and solves for the block system \eqref{covariate_block_system}. The nested cross-validation takes $15.0$s for $\alpha=1$ and $63.2$s for $\alpha=2$, compared with $558.0$s for SR-PDE and $48.3$s for GWR. The first-order model is thus about $37$ times faster than SR-PDE, and the exact second-order model is about $9$ times faster. 

The preprocessing steps, such as construction of the metric graph, insertion of observations and construction of the matrices $Q$, $Q_2$, $A$ and $A_2$, are excluded from the table for every method, as each is performed once outside the cross-validation loop and is not part of the competing methods. For completeness, we report the preprocessing runtimes: building the metric graph takes $13.1$s; attaching the $1{,}527$ locations takes $9.7$s; building matrices $Q$, $Q_2$, $A$ and $A_2$ takes $1.3$s. In total, the preprocessing time is $\approx 24.1$s.

\section{Discussion}\label{sec:discussion}
We have developed an intrinsic version of the metric graph SPDE construction for the singular case $\kappa=0$.  The constant functions form the kernel of the Kirchhoff-Laplacian, so the natural state space is a Hilbert quotient rather than $L^2(\Gamma)$ itself.  This formulation yields existence and uniqueness for $\alpha>1/2$ and allows sample regularity and spectral properties to be stated without conflating the intrinsic random element with a particular representative. By considering the special case $\alpha=1$, we establish the field's Markov structure, thus retrieving the IGMRF as in \cite{rueheld05}.

The energy-based approach yields exact nonparametric regression estimators for both first- and second-order penalties. In both cases, inserting observation locations as degree-two vertices leaves the underlying continuous model unchanged. For the first-order penalty, the minimizer over $H^1(\Gamma)$ is continuous and affine on each edge of the refined graph, so the continuous variational problem admits an exact representation through a sparse system. For the second-order penalty, the minimizer belongs exactly to the space of edgewise cubic functions satisfying the Kirchhoff conditions on the refined graph. This gives an exact finite-dimensional representation of the continuous variational problem, without resorting to approximations and thus without spatial discretization error. We also establish a connection with the mixed linear finite-element formulation of \cite{clemente26biometrika}: when every observation location is a mesh node, the mixed finite-element fit coincides with our exact estimator at every mesh node, even though their estimator, being piecewise linear, differs from the cubic minimizer. In our numerical experiments, the cubic formulation was computationally faster than the mixed formulation under the tested settings. 

The results of the paper thus connect three structures that are usually treated separately: the quotient space formulation of intrinsic Gaussian fields, the local Gaussian free field obtained by pinning, and the derivative-based variational smoothing on a metric graph. The common object is the Dirichlet energy: on the probabilistic side it determines the Cameron-Martin space and the intrinsic precision; on the statistical side it yields the exact finite-dimensional representer theorem. 

Several extensions are natural. The quotient space construction applies more generally whenever the underlying self-adjoint operator has a finite-dimensional kernel, although the representative structure and the corresponding intrinsic precision must then be adapted to that null space. On the statistical side, generalized responses, non-Gaussian likelihoods, and additional structured covariates can be combined with the same first-order penalty, provided identifiability with the intrinsic null direction is handled explicitly. These directions retain the separation between the intrinsic probabilistic model and the finite-dimensional representation induced by the variational problem.

\appendix

\section{Operator facts}\label{app 1 auxiliary laplacian}

This appendix records the operator facts needed to interpret the intrinsic SPDE.  They also make explicit where the constant mode is removed.  Let
\[
 \mathfrak a(f,g)=\sum_{e\in\mathcal E}\int_e f'_e(x) g'_e(x)dx,
 \quad f,g\in H^1(\Gamma).
\]
Integration by parts on every edge, with the outward-derivative convention of Section~\ref{sec:prelim}, gives
\begin{equation}\label{green_identity_appendix}
 \langle\mathcal Lf,g\rangle_{L^2(\Gamma)}=\mathfrak a(f,g),
 \quad f\in\mathcal D(\mathcal L),\quad g\in H^1(\Gamma).
\end{equation}
The vertex terms cancel because $f$ satisfies the Kirchhoff condition.

\begin{proposition}\label{kernel_laplacian}
If $\Gamma$ is connected, then
 $\ker\mathcal L=\operatorname{span}\{\mathbf1\}$.
\end{proposition}

\begin{proof}
If $\mathcal Lf=0$, then \eqref{green_identity_appendix} with $g=f$ yields
$\int_\Gamma|f'(x)|^2dx=0$.  Thus $f$ is constant on each edge.  Continuity and connectedness make the constants agree across the graph.  The reverse inclusion is immediate.
\end{proof}

The nonnegative self-adjoint Kirchhoff-Laplacian has compact resolvent.  Hence it admits an orthonormal eigenbasis
 $\varphi_0=|\Gamma|^{-1/2}\mathbf1$,
 $\mathcal L\varphi_j=\lambda_j\varphi_j$,
with
 $0=\lambda_0<\lambda_1\le\lambda_2\le\cdots$, and $\lambda_j\to\infty$.
The positive eigenvalues obey the two-sided Weyl estimate of Theorem~\ref{weyl}.  For $s\in\mathbb R$ we use the positive spectral scale introduced in \eqref{dotHs_definition}; equivalently, $\|[f]\|_{\dot H^s}^2
 =\sum_{j=1}^\infty \lambda_j^s |f_j|^2,
 \quad f_j=\langle s_\perp([f]),\varphi_j\rangle_{L^2}$,
with completion from $\dot L^2$ when $s<0$.  For $s\ge0$, the canonical representatives are exactly the elements of $\mathcal D(\mathcal L^{s/2})\cap L^2_\perp(\Gamma)$.

\begin{proof}[Proof of Proposition~\ref{image L alpha}]
If $[f]\in\dot H^\beta$, then
 $\mathcal L^{\beta/2}[f]
 =\sum_{j\ge1}\lambda_j^{\beta/2}f_j[\varphi_j]$
and Parseval gives
\[
 \|\mathcal L^{\beta/2}[f]\|_{\dot L^2}^2
 =\sum_{j\ge1}\lambda_j^\beta|f_j|^2
 =\|[f]\|_{\dot H^\beta}^2.
\]
For $[g]\in\dot L^2(\Gamma)$, the series
$\sum_{j\ge1}\lambda_j^{-\beta/2}g_j[\varphi_j]$ belongs to $\dot H^\beta$ and maps to $[g]$.  This proves both surjectivity and the formula for the inverse.  
\end{proof}

We use two Poincar\'e estimates repeatedly.  On the zero-average space,
 $\|f\|_{L^2}^2\le\lambda_1^{-1}\|f'\|_{L^2}^2$,
 for $f\in H^1_\perp(\Gamma)$,
by the spectral gap.  If $f(v_0)=0$, then for any $x\in\Gamma$, integration along a shortest path from $v_0$ to $x$ and Cauchy-Schwarz gives
 $|f(x)|^2\le d_\Gamma(v_0,x)\|f'\|_{L^2(\Gamma)}^2
 \le\operatorname{diam}(\Gamma)\|f'\|_{L^2(\Gamma)}^2$,
so
\begin{equation}\label{anchored_poincare}
 \|f\|_{L^2}^2
 \le |\Gamma|\operatorname{diam}(\Gamma)\|f'\|_{L^2}^2,
 \quad f\in H^1_{v_0}(\Gamma).
\end{equation}
These inequalities show in particular that the energy seminorm becomes a genuine norm, equivalent to the $H^1$ norm, after either zero-mean normalization or pinning.

\begin{lemma}\label{compact_embedding_graph}
The embedding $H^1(\Gamma)\hookrightarrow L^2(\Gamma)$ is compact.  The same is true for the closed subspaces $H^1_\perp(\Gamma)$ and $H^1_{v_0}(\Gamma)$.
\end{lemma}

\begin{proof}
Let $(f_n)$ be bounded in $H^1(\Gamma)$.  On each of the finitely many compact edge intervals, Rellich's theorem gives an $L^2(e)$-convergent subsequence.  Successively extracting over the finitely many edges produces one subsequence converging on every edge, hence in the finite direct sum $L^2(\Gamma)$.  Restricting a compact embedding to a closed subspace remains compact.
\end{proof}

\section{Proofs}\label{appendix proofs}

Several proofs below deliberately parallel arguments in \cite{bolin2023a}.  We include the details needed to verify that the intrinsic case is legitimate, but keep them out of the main text because the only structural change is deletion of the zero eigenmode and, for pointwise assertions, a fixed representative convention.

\begin{proof}[Proof of Lemma~\ref{gaussian_series_lemma}]

For partial sums $S_N$ and $M<N$, independence and orthogonality in $L^2(\Omega)$ give
\[
 \mathbb E\|S_N-S_M\|_H^2=\sum_{j=M+1}^N\|h_j\|_H^2.
\]
This proves the convergence criterion.  Every continuous linear functional applied to the limit is the $L^2(\Omega)$ limit of finite centered Gaussian sums and is therefore Gaussian.
\end{proof}

\begin{proof}[Proof of Theorem~\ref{solution quotient}]
By Lemma~\ref{gaussian_series_lemma}, the series \eqref{spde_solution} converges in $L^2(\Omega;\dot L^2(\Gamma))$ if and only if
 $\sum_{j\ge1}\lambda_j^{-\alpha}<\infty$.
Weyl's estimate $\lambda_j\asymp j^2$ shows that this is equivalent to $\alpha>1/2$.  Let $[\phi]\in\dot H^\alpha$ and write its canonical representative as
$s_\perp([\phi])=\sum_{j\ge1}\phi_j\varphi_j$.  Then, first for finite spectral sums and then by $L^2(\Omega)$ continuity,
\[
 \left\langle [u],\mathcal L^{\alpha/2}[\phi]\right\rangle_{\dot L^2}
 =\sum_{j\ge1}\lambda_j^{-\alpha/2}\xi_j\lambda_j^{\alpha/2}\phi_j
 =\sum_{j\ge1}\xi_j\phi_j
 =\mathcal W_\perp(s_\perp([\phi])),
\]
which is \eqref{spde_weak}.  If $[v]$ is another weak solution in $L^2(\Omega;\dot L^2)$ and $\bar v=s_\perp([v])$, testing with the class $[\varphi_j]$ gives
$\langle \bar v,\varphi_j \rangle_{L^2}=\lambda_j^{-\alpha/2}\xi_j$ in $L^2(\Omega)$ for every $j\ge1$.  Hence $\bar v=\bar u$ in $L^2(\Omega;L^2_\perp)$ and therefore $[v]=[u]$.  Finally, for $f,g\in L^2_\perp$,
\[
 \operatorname{Cov}(\langle \bar u,f \rangle_{L^2},\langle \bar u,g\rangle_{L^2})
 =\sum_{j\ge1}\lambda_j^{-\alpha}\langle f,\varphi_j\rangle_{L^2}\langle g,\varphi_j\rangle_{L^2}
 =\langle \mathcal L^{-\alpha}f,g \rangle_{L^2},
\]
so the covariance operator is $\mathcal L^{-\alpha}$.
\end{proof}

\begin{proof}[Proof of Theorem~\ref{regularity}]
For any $\varepsilon>0$, using \eqref{spde_solution},
\begin{align*}
 \mathbb E\|[u]\|_{\dot H^{\alpha-1/2-\varepsilon}}^2
 &=\sum_{j\ge1}
 \lambda_j^{\alpha-1/2-\varepsilon}\lambda_j^{-\alpha}
 =\sum_{j\ge1}\lambda_j^{-1/2-\varepsilon}<\infty
\end{align*}
by Weyl's law. 
\end{proof}

\begin{proof}[Proof of Theorem~\ref{thm:weak derivatives}]
If $\alpha>3/2$, choose $\varepsilon>0$ so small that
$\alpha-1/2-\varepsilon\ge1$.  Theorem~\ref{regularity}, together with the identification of the positive spectral space of order one with $H^1_\perp(\Gamma)$, gives $\bar u\in H^1(\Gamma)$ almost surely.

Conversely, suppose $1/2<\alpha\le3/2$.  By the spectral characterization
$H^1_\perp(\Gamma)=\mathcal D(\mathcal L^{1/2})\cap L^2_\perp(\Gamma)$,
the canonical realization belongs to $H^1(\Gamma)$ if and only if
 $\sum_{j\ge1}\lambda_j^{1-\alpha}\xi_j^2<\infty$.
For all sufficiently large $j$, $\lambda_j\ge1$ and $1-\alpha\ge-1/2$, so
$\lambda_j^{1-\alpha}\ge\lambda_j^{-1/2}$.  The \emph{upper} Weyl estimate $\lambda_j\le c_2j^2$ therefore gives
\[
 \sum_{j\ge1}\lambda_j^{1-\alpha}\xi_j^2
 \ge c\sum_{j\ge J}\frac{\xi_j^2}{j}
 =c\sum_{j\ge J}\frac1j
 +c\sum_{j\ge J}\frac{\xi_j^2-1}{j}.
\]
The second series converges almost surely because
$\sum_j\operatorname{Var}(\xi_j^2-1)/j^2<\infty$, whereas the first diverges.  Hence the spectral $H^1$ sum diverges almost surely, so $\bar u\notin H^1(\Gamma)$ almost surely. 
\end{proof}

\begin{proof}[Proof of Theorem~\ref{derivatives} and of \eqref{odd_derivative_kirchhoff}]
Choose $\varepsilon>0$ such that $k\le\alpha-1/2-\varepsilon$.  By Theorem~\ref{regularity}, almost every realization belongs to the positive spectral domain of order at least $k$.  The characterization of integer spectral domains for the Kirchhoff-Laplacian in \cite[Proposition~4]{bolin2023a} then gives edgewise $H^k$ regularity and the corresponding vertex conditions.  The zero eigenfunction creates no extra term: it is constant, all of its positive-order derivatives vanish, and it satisfies every Kirchhoff condition.  Thus deleting that mode to pass to the intrinsic quotient leaves the derivative argument unchanged.  In particular, the odd-order conditions are exactly \eqref{odd_derivative_kirchhoff}.
\end{proof}

We use the metric graph Sobolev-H\"older embedding from \cite{bolin2023a}: for $1/2<s\le1$,
$H^s(\Gamma)\hookrightarrow C^{0,s-1/2}(\Gamma)$, while
$H^1(\Gamma)\hookrightarrow C^{0,1/2}(\Gamma)$.  Together with the positive spectral scale, these embeddings make
$\mathcal L^{-\alpha/2}:L^2_\perp\to C^{0,\widetilde\alpha}(\Gamma)$ bounded for the value of $\widetilde\alpha$ used below.

\begin{proof}[Proof of Theorem~\ref{thm:holder continuous}]
Let
 $T_\alpha:=\mathcal L^{-\alpha/2}:L^2_\perp(\Gamma)\longrightarrow L^2_\perp(\Gamma)$.
We first regard $T_\alpha$ as a map into continuous functions.  If
$1/2<\alpha\le1$, the identification of $\dot H^\alpha$ with the
zero-spatial-average part of $H^\alpha(\Gamma)$, together with the
metric graph Sobolev-H\"older embedding used in \cite{bolin2023a}, gives
\[
 \|T_\alpha f\|_{C^{0,\alpha-1/2}(\Gamma)}
 \le C\|f\|_{L^2},
 \quad f\in L^2_\perp(\Gamma).
\]
If $\alpha>1$, the continuous embedding $\dot H^\alpha\hookrightarrow
\dot H^1$, followed by $H^1(\Gamma)\hookrightarrow C^{0,1/2}(\Gamma)$,
gives the same estimate with exponent $1/2$.  Thus, with
$\widetilde\alpha=\min\{\alpha-1/2,1/2\}$,
\begin{equation}\label{intrinsic_T_holder}
 |(T_\alpha f)(x)-(T_\alpha f)(y)|
 \le C d_\Gamma(x,y)^{\widetilde\alpha}\|f\|_{L^2},
 \quad x,y\in\Gamma.
\end{equation}
The same embeddings also give
$\sup_x|(T_\alpha f)(x)|\le C\|f\|_{L^2}$.

For each $x\in\Gamma$, evaluation of $T_\alpha f$ at $x$ is therefore a
bounded linear functional of $f\in L^2_\perp(\Gamma)$.  By Riesz
representation there is a unique $r_x\in L^2_\perp(\Gamma)$ such that
 $\langle r_x,f\rangle_{L^2}=(T_\alpha f)(x)$,
 for  $f\in L^2_\perp(\Gamma)$.
From \eqref{intrinsic_T_holder},
 $\|r_x-r_y\|_{L^2}
 \le C d_\Gamma(x,y)^{\widetilde\alpha}$.
In particular $x\mapsto r_x$ is continuous as an
$L^2_\perp(\Gamma)$-valued map.  Define
\begin{equation}\label{intrinsic_pointwise_construction}
 u_0(x):=\mathcal W_\perp(r_x).
\end{equation}
Then $u_0$ is a centered Gaussian process and $\mathbb E|u_0(x)-u_0(y)|^2
 =\|r_x-r_y\|_{L^2}^2
 \le C d_\Gamma(x,y)^{2\widetilde\alpha}$. For every $p\ge2$, Gaussian moment equivalence yields
 $\mathbb E|u_0(x)-u_0(y)|^p
 \le C_p d_\Gamma(x,y)^{p\widetilde\alpha}$.
Choose $p$ with $p\widetilde\alpha>1$.  Since a compact metric graph has
covering numbers of order $\eta^{-1}$, the metric graph
Kolmogorov-Chentsov theorem gives a modification with every exponent
$\gamma<\widetilde\alpha-1/p$.  Taking $p$ arbitrarily large gives every
$0<\gamma<\widetilde\alpha$.

It remains to identify $u_0$ with the canonical $L^2$-valued solution
\eqref{canonical_rep}. For each positive eigenfunction, $\langle r_x,\varphi_j\rangle_{L^2}
 =(T_\alpha\varphi_j)(x)
 =\lambda_j^{-\alpha/2}\varphi_j(x)$.
Tonelli and Parseval therefore give
 $\int_\Gamma\|r_x\|_{L^2}^2\,dx
 =\sum_{j\ge1}\lambda_j^{-\alpha}<\infty$.
Thus $u_0\in L^2(\Omega;L^2(\Gamma))$.  Moreover, the continuity of
$x\mapsto r_x$ implies strong measurability, so the Bochner integrals below
are well defined.  For each $k\ge1$, self-adjointness of $T_\alpha$ gives
 $\int_\Gamma r_x\varphi_k(x)\,dx=T_\alpha\varphi_k$.
Indeed, pairing the left-hand side with arbitrary
$f\in L^2_\perp(\Gamma)$ gives
$\int_\Gamma\varphi_k(x)(T_\alpha f)(x)\,dx
=\langle T_\alpha\varphi_k,f\rangle_{L^2}$.
Because $\mathcal W_\perp:L^2_\perp(\Gamma)\to L^2(\Omega)$ is bounded
and linear, it commutes with these Bochner integrals.  Hence
\[
 \langle u_0,\varphi_k\rangle_{L^2}
 =\mathcal W_\perp(T_\alpha\varphi_k)
 =\lambda_k^{-\alpha/2}\xi_k
 \quad\text{a.s.}
\]
Also $\int_\Gamma r_x\,dx=0$ in $L^2_\perp(\Gamma)$, because its pairing
with every $f\in L^2_\perp$ equals
$\int_\Gamma(T_\alpha f)(x)\,dx=0$; therefore
$\int_\Gamma u_0(x)\,dx=0$ almost surely.  Taking the countable
intersection of the probability-one events for all Fourier coefficients,
we conclude that $u_0=\bar u$ as $L^2(\Gamma)$-valued random elements.
Consequently the continuous H\"older version constructed above is a
modification of the canonical representative.  As a continuous Gaussian
process on the compact graph, it may in particular be regarded as a
Borel $C(\Gamma)$-valued Gaussian random element.
\end{proof}

\begin{proof}[Proof of Theorem~\ref{generalized holder}]
The proof is the positive-mode specialization of the derivative regularity argument in \cite{bolin2023a}.  On each edge an eigenfunction satisfies
$D^2\varphi_j=-\lambda_j\varphi_j$.  Consequently, whenever the series is defined,
\[
 D^{2r}\bar u
 =(-1)^r\sum_{j\ge1}\lambda_j^{-(\alpha-2r)/2}\xi_j\varphi_j.
\]
Thus each even derivative that is allowed by the spectral-domain conditions is again a positive-mode Gaussian field with the smoothness parameter reduced by $2r$.  Applying Theorem~\ref{thm:holder continuous} to these fields, and using the integer-domain characterization from \cite[Proposition~4]{bolin2023a} to determine which even derivative is globally continuous, gives the three cases stated in Theorem~\ref{generalized holder}.  The endpoint cases agree with the parity split because odd derivatives are direction-dependent at vertices and satisfy Kirchhoff conditions rather than continuity conditions.
\end{proof}

\begin{proof}[Proof of Corollary~\ref{pointwise gaussian}]
In the construction \eqref{intrinsic_pointwise_construction}, each point value is
$u_0(x)=\mathcal W_\perp(r_x)$.  Hence every finite linear combination of
point values is of the form
$\mathcal W_\perp(\sum_i c_i r_{x_i})$ and is centered Gaussian.  The
continuous modification identified there with $\bar u$ therefore has
jointly Gaussian finite-dimensional distributions.
\end{proof}

\begin{proof}[Proof of Theorem~\ref{spectral representation}]
The covariance-operator identity was proved in Theorem~\ref{solution quotient}.  The construction in the proof of Theorem~\ref{thm:holder continuous} gives a continuous version $\bar u$ for which
\[
 \rho(x,y)=\mathbb E[\bar u(x)\bar u(y)]
 =\langle r_x,r_y\rangle_{L^2(\Gamma)},
\]
where $x\mapsto r_x$ is continuous as an $L^2(\Gamma)$-valued map.  Hence $\rho$ is jointly continuous on the compact space $\Gamma\times\Gamma$.  Its integral operator on $L^2(\Gamma)$ is $\mathcal L^{-\alpha}$ on $L^2_\perp(\Gamma)$ and vanishes on constants; in particular it is positive and trace class because
$\sum_{j\ge1}\lambda_j^{-\alpha}<\infty$.

Mercer's theorem applied with the length measure on $\Gamma$ therefore gives
\eqref{covariance_spectral}, with absolute and uniform convergence on
$\Gamma\times\Gamma$.  (The length measure has full support on the compact metric graph.)  In particular the nonnegative diagonal remainders $ \rho(s,s)-\sum_{j=1}^N\lambda_j^{-\alpha}\varphi_j(s)^2
 \longrightarrow0$ converge uniformly to $0$.
For the spectral partial sums $u_N$, the coefficient construction in the proof of Theorem~\ref{thm:holder continuous} gives
\[
 \mathbb E|\bar u(s)-u_N(s)|^2
 =\rho(s,s)-\sum_{j=1}^N\lambda_j^{-\alpha}\varphi_j(s)^2.
\]
Taking the supremum over $s$ proves the stated uniform mean-square convergence of the Karhunen-Lo\`eve expansion.
\end{proof}

\begin{proof}[Proof of Corollary~\ref{add vertices}]
Subdivision of an edge at an interior point does not change the set of continuous $H^1$ functions on the underlying metric space and does not change the energy
$\sum_e\int_e|f'(x)|^2dx$: the integral over the original edge is simply split into two integrals.  The standard Kirchhoff condition at the inserted degree-two vertex is exactly the transmission condition associated with that unchanged form.  Hence the self-adjoint Kirchhoff-Laplacian, viewed on the same metric measure space, has the same positive spectral resolution before and after subdivision.  The quotient intrinsic law, which depends only on that positive spectral resolution, is therefore unchanged.  The underlying length measure and the constants are also unchanged, so the canonical zero-spatial-average section is the same.  The covariance representation \eqref{covariance_spectral} then proves equality in law of the canonical representatives.  This is the same form argument as in \cite{bolin2023a}, now stated with the representative convention made explicit.
\end{proof}

\section{The pinned field and the bridge decomposition}\label{app pinned v0}

This appendix gives the pinned construction at the same level of detail as the intrinsic spectral construction above.  There are three separate points to justify: first, the anchored Dirichlet form defines the correct positive self-adjoint operator; second, the spectral Gaussian series has a continuous version 
and third, the bridge representation follows from an explicit orthogonal decomposition of the reproducing-kernel Hilbert space.

\subsection{The anchored form and its self-adjoint operator}

Fix $v_0\in\mathcal V$ and recall that $ H^1_{v_0}(\Gamma)=\{f\in H^1(\Gamma):f(v_0)=0\},
$ where $\mathfrak a_{v_0}(f,g)=\int_\Gamma f'(x)g'(x)dx$.
Point evaluation is continuous on $H^1(\Gamma)$, hence $H^1_{v_0}$ is closed.

Recall that $H^1_0(\Gamma):=\{f\in H^1(\Gamma):f(v)=0\text{ for every }v\in\mathcal V\}$.
  Every function in $\bigoplus_{e\in\mathcal E}C_c^\infty(e)$ vanishes near the endpoints of each edge, 
   hence it is contained in $H^1_0(\Gamma)\subset H^1_{v_0}(\Gamma)$.
     Since $C_c^\infty(e)$ is dense in $L^2(e)$ for every edge, $H^1_{v_0}(\Gamma)$ is dense in $L^2(\Gamma)$. 

By the Poincar\'e estimate~\eqref{anchored_poincare} 
\begin{equation}\label{pinned_energy_norm_equiv}
 \|f\|_{H^1(\Gamma)}^2
 \le C_{v_0,\Gamma}\,\|f'\|_{L^2(\Gamma)}^2,
 \quad f\in H^1_{v_0}(\Gamma),
\end{equation}
while the reverse bound is immediate.  Thus the energy norm is equivalent to the $H^1$ norm on the pinned space.

\begin{proposition}[Operator associated with the pinned form]\label{pinned_operator_characterization}
The form $(\mathfrak a_{v_0},H^1_{v_0}(\Gamma))$ is densely defined, symmetric, closed, and coercive on $L^2(\Gamma)$. 
 Its associated operator $\mathcal L_{v_0}$ is strictly positive and self-adjoint, with
\begin{equation}\label{pinned_operator_domain}
 \mathcal D(\mathcal L_{v_0})
 =\left\{
 f\in\widetilde H^2(\Gamma)\cap C(\Gamma):
 f(v_0)=0,
 \ \sum_{e\sim v}\partial_ef(v)=0
 \text{ for every }v\ne v_0
 \right\},
\end{equation}
and $(\mathcal L_{v_0}f)|_e=-f_e''$ on every edge.  Moreover,
\begin{equation}\label{pinned_square_root_domain_app}
 \mathcal D(\mathcal L_{v_0}^{1/2})=H^1_{v_0}(\Gamma),
 \quad
 \|\mathcal L_{v_0}^{1/2}f\|_{L^2}^2
 =\mathfrak a_{v_0}(f,f).
\end{equation}
The inverse $\mathcal L_{v_0}^{-1}$ is compact on $L^2(\Gamma)$.
\end{proposition}

\begin{proof}
  
The preceding paragraph shows that $H^1_{v_0}(\Gamma)$ is dense in
$L^2(\Gamma)$, so the form is densely defined.  Symmetry follows directly
from the definition of $\mathfrak a_{v_0}$.  By
\eqref{pinned_energy_norm_equiv}, the energy norm is equivalent to the
$H^1(\Gamma)$ norm on $H^1_{v_0}(\Gamma)$; hence the form is closed and
coercive.  The representation theorem for densely defined, closed,
symmetric forms therefore yields a unique strictly positive self-adjoint
operator $\mathcal L_{v_0}$ associated with $\mathfrak a_{v_0}$.  Its
square-root domain and norm are given by
\eqref{pinned_square_root_domain_app}.
We identify its operator domain.  By definition, $f\in\mathcal D(\mathcal L_{v_0})$ if and only if $f\in H^1_{v_0}$ and there exists $g\in L^2(\Gamma)$ such that
\begin{equation}\label{pinned_weak_operator_relation}
 \int_\Gamma f'(x)h'(x)dx=\int_\Gamma g(x)h(x)dx,
 \quad h\in H^1_{v_0}(\Gamma).
\end{equation}
Taking $h$ compactly supported in the interior of a single edge gives $-f_e''=g_e$ in the distributional sense, hence $f_e\in H^2(e)$.  Integrating by parts edge by edge in \eqref{pinned_weak_operator_relation} gives
\[
 \sum_{e\in\mathcal E}\int_e(-f_e'')(x)h_e(x)dx
 -\sum_{v\in\mathcal V}h(v)
   \sum_{e\sim v}\partial_ef(v)
 =\int_\Gamma g(x)h(x)dx.
\]
The term at $v_0$ vanishes because every test function in $H^1_{v_0}$ satisfies $h(v_0)=0$.  At every other vertex $v$, the common value $h(v)$ can be chosen freely, so the boundary term must vanish and the Kirchhoff condition follows.  Conversely, any function satisfying \eqref{pinned_operator_domain} has the boundary terms above equal to zero for every $h\in H^1_{v_0}$, and therefore belongs to the operator domain with $g=-f''$ edgewise.

Finally, \eqref{pinned_energy_norm_equiv} shows that the form norm controls
the $H^1(\Gamma)$ norm, while
$H^1_{v_0}(\Gamma)\hookrightarrow L^2(\Gamma)$ is compact by
Lemma~\ref{compact_embedding_graph}.  The resolvent
$(\mathcal L_{v_0}+I)^{-1}$ maps $L^2(\Gamma)$ boundedly into the form
domain; composing this map with the compact embedding shows that the
resolvent is compact.  Coercivity gives
$\mathcal L_{v_0}\ge cI$ for some $c>0$, so
$0\notin\sigma(\mathcal L_{v_0})$.  The resolvent identity then implies
that $\mathcal L_{v_0}^{-1}$ is compact.

\end{proof}

\begin{lemma}[Pinned Weyl estimate]\label{pinned_weyl}
Let $0<\mu_1\le\mu_2\le\cdots$ be the eigenvalues of $\mathcal L_{v_0}$, repeated with multiplicity.  There exist constants $c_1,c_2>0$ such that
\begin{equation}\label{pinned_weyl_bounds}
 c_1j^2\le\mu_j\le c_2j^2,
 \quad j\ge1.
\end{equation}
In particular, $\sum_{j\ge1}\mu_j^{-s}<\infty$ if and only if $s>1/2$.
\end{lemma}

\begin{proof}
This is the usual one-dimensional Weyl law for a compact metric graph with
local self-adjoint vertex conditions; see, for example,
\cite[Section~3.7.2]{berkolaiko}.  For the present pinned operator, it also
follows directly from Dirichlet-Neumann bracketing. Let
\[
 \mathcal H_D=\bigoplus_{e\in\mathcal E}H^1_0(e),
 \quad
 \mathcal H_N=\bigoplus_{e\in\mathcal E}H^1(e),
\]
with the same derivative-energy form.  Then
$\mathcal H_D\subset H^1_{v_0}(\Gamma)\subset\mathcal H_N$.
The associated decoupled Dirichlet and Neumann operators are direct sums of interval Laplacians, whose positive eigenvalues have order $j^2$.  The min-max principle brackets the pinned eigenvalues between these two spectra, up to the finite collection of zero Neumann modes.  This yields \eqref{pinned_weyl_bounds}; the summability statement follows by comparison with $\sum_{j\geq 1} j^{-2s}$.
\end{proof}

\subsection{Spectral construction and continuity of the pinned Gaussian free field}

We proceed in three stages: first we construct an $L^2(\Gamma)$-valued spectral solution, then we obtain a continuous pointwise modification and identify it with that solution, and finally we determine its Cameron-Martin space.

Let $\{\psi_j\}_{j\ge1}$ be an orthonormal eigenbasis of $L^2(\Gamma)$ for $\mathcal L_{v_0}$,
$\mathcal L_{v_0}\psi_j=\mu_j\psi_j$.  Let $\mathcal W_{v_0}$ be an isonormal Gaussian process over $L^2(\Gamma)$ and set
$\zeta_j=\mathcal W_{v_0}(\psi_j)$.  Then the $\zeta_j$ are independent standard Gaussian random variables.

\begin{proposition}\label{pinned_spectral_solution_app}
The series
\begin{equation}\label{pinned_series_app}
 U=\sum_{j=1}^\infty\mu_j^{-1/2}\zeta_j\psi_j
\end{equation}
converges in $L^2(\Omega;L^2(\Gamma))$.  It is the unique weak $L^2$ solution of
 $\mathcal L_{v_0}^{1/2}U=\mathcal W_{v_0}$,
in the sense that
\begin{equation}\label{pinned_weak_spde_app}
 \langle U,\mathcal L_{v_0}^{1/2}\phi \rangle_{L^2}
 =\mathcal W_{v_0}(\phi)
 \quad\text{in }L^2(\Omega),
 \quad \phi\in H^1_{v_0}(\Gamma).
\end{equation}
Its covariance operator is $\mathcal L_{v_0}^{-1}$.
\end{proposition}

\begin{proof}
By Lemma~\ref{gaussian_series_lemma} and Lemma~\ref{pinned_weyl}, $\sum_{j\ge1}\|\mu_j^{-1/2}\psi_j\|_{L^2}^2
 =\sum_{j\ge1}\mu_j^{-1}<\infty$, so \eqref{pinned_series_app} converges in $L^2(\Omega;L^2)$.  If
$\phi=\sum_j\phi_j\psi_j\in H^1_{v_0}=\mathcal D(\mathcal L_{v_0}^{1/2})$, where $\phi_j=\langle \phi,\psi_j \rangle_{L^2}$, then
$\sum_j\mu_j|\phi_j|^2<\infty$.  For finite partial sums,
\[
 \left\langle \sum_{j=1}^N\mu_j^{-1/2}\zeta_j\psi_j,
       \mathcal L_{v_0}^{1/2}\phi\right\rangle_{L^2}
 =\sum_{j=1}^N\zeta_j\phi_j.
\]
Both sides converge in $L^2(\Omega)$, giving \eqref{pinned_weak_spde_app}.  Testing the difference of two weak solutions against the eigenfunctions $\psi_j$ shows that every spectral coefficient agrees, hence uniqueness in $L^2(\Omega;L^2)$.  Finally, for $f,g\in L^2(\Gamma)$,
\[
 \operatorname{Cov}(\langle U,f\rangle_{L^2},\langle U,g\rangle_{L^2})
 =\sum_{j\ge1}\mu_j^{-1}\langle f,\psi_j\rangle_{L^2} \langle g,\psi_j\rangle_{L^2}
 =\langle \mathcal L_{v_0}^{-1}f,g\rangle_{L^2}.
\] \end{proof}

The preceding proposition constructs the field as an $L^2(\Gamma)$-valued Gaussian random element.  Pointwise regularity is established separately.

\begin{proposition}[Continuous modification]\label{pinned_continuous_modification_app}
The pinned spectral solution $U$ has a modification $u^\circ$ with $u^\circ(v_0)=0$ almost surely and with $\gamma$-H\"older continuous sample paths for every $0<\gamma<1/2$.
\end{proposition}

\begin{proof}

The spectral series $U$ is initially defined only as an $L^2(\Gamma)$-valued random element, so it does not yet provide jointly defined pointwise values or sample-path regularity.  We first set $T:=\mathcal L_{v_0}^{-1/2}:L^2(\Gamma)\to H^1_{v_0}(\Gamma)$ and prove a deterministic $1/2$-H\"older bound for $Tf$; this makes $f\mapsto(Tf)(x)$ a bounded functional on $L^2(\Gamma)$.  Its Riesz representer $r_x$ then supplies an input to $\mathcal W_{v_0}$ at each $x$, and the resulting increment estimates yield a continuous process $u^\circ$ by the Kolmogorov-Chentsov theorem.  Finally, we compare Fourier coefficients to prove that $u^\circ=U$ as $L^2(\Gamma)$-valued random elements, showing that the continuous process is a modification of the original spectral solution.

By \eqref{pinned_square_root_domain_app}, for every $f\in L^2(\Gamma)$,
\begin{equation}\label{T_energy_isometry}
 \|(Tf)'\|_{L^2}^2
 =\|\mathcal L_{v_0}^{1/2}Tf\|_{L^2}^2
 =\|f\|_{L^2}^2.
\end{equation}
If $x,y\in\Gamma$, choose a shortest path $P$ from $x$ to $y$.  The fundamental theorem for $H^1$ functions on the finitely many edge pieces of $P$, followed by Cauchy-Schwarz, yields
\begin{align}
 |Tf(x)-Tf(y)|
 &\le\int_P |(Tf)'(s)|\,ds
 \le d_\Gamma(x,y)^{1/2}\|(Tf)'\|_{L^2(\Gamma)}
 =d_\Gamma(x,y)^{1/2}\|f\|_{L^2}.\label{T_holder_bound}
\end{align}
In particular, since $Tf(v_0)=0$, we have $|Tf(x)|\le d_\Gamma(v_0,x)^{1/2}\|f\|_{L^2}
 \le\operatorname{diam}(\Gamma)^{1/2}\|f\|_{L^2}$.
Thus $T$ is bounded from $L^2(\Gamma)$ into $C^{0,1/2}(\Gamma)$.  This deterministic mapping property is used below to obtain sample-path exponents strictly smaller than $1/2$.

Because $\mathcal W_{v_0}$ is indexed by functions in $L^2(\Gamma)$, we represent the bounded functional $f\mapsto(Tf)(x)$ by a function $r_x\in L^2(\Gamma)$.  This supplies the $L^2$-function that we can insert into $\mathcal W_{v_0}$ to obtain the value of the field at $x$.

For each $x\in\Gamma$, the functional
 $f\longmapsto (Tf)(x)$
is bounded on $L^2(\Gamma)$.  By Riesz representation there is a unique $r_x\in L^2(\Gamma)$ such that
\begin{equation}\label{rx_definition}
 \langle r_x,f \rangle_{L^2}=(Tf)(x),
 \quad f\in L^2(\Gamma).
\end{equation}
Equation \eqref{T_holder_bound} gives
\begin{equation}\label{rx_increment}
 \|r_x-r_y\|_{L^2}
 =\sup_{\|f\|_{L^2}\le1}|Tf(x)-Tf(y)|
 \le d_\Gamma(x,y)^{1/2},
\end{equation}
and $r_{v_0}=0$.  Define the pointwise Gaussian field
 $u_0(x):=\mathcal W_{v_0}(r_x)$.
It is centered Gaussian and $u_0(v_0)=0$ almost surely.  Moreover, $\mathbb E|u_0(x)-u_0(y)|^2
 =\|r_x-r_y\|_{L^2}^2
 \le d_\Gamma(x,y)$. For every $p\ge2$, Gaussian moment equivalence therefore gives
\begin{equation}\label{pinned_high_moments}
 \mathbb E|u_0(x)-u_0(y)|^p
 \le C_p d_\Gamma(x,y)^{p/2}.
\end{equation}
A compact metric graph has covering numbers $N(\Gamma,\eta)\le C\eta^{-1}$ for small $\eta$.  The metric graph Kolmogorov-Chentsov theorem (the same version used in \cite{bolin2023a}) applied to \eqref{pinned_high_moments} gives a modification with every H\"older exponent
\[
 0<\gamma<\frac{p/2-1}{p}=\frac12-\frac1p.
\]
Since $p$ can be arbitrarily large, every $\gamma<1/2$ is obtained.

To obtain a single version having all these exponents, choose a sequence $\gamma_m\uparrow1/2$.  The corresponding continuous modifications are indistinguishable: they agree almost surely on a countable dense subset of $\Gamma$, and hence everywhere by continuity.  Taking a countable intersection of the resulting probability-one events gives one modification with $\gamma$-H\"older paths for every $\gamma<1/2$; we denote it by $u^\circ$.

Because $C(\Gamma)$ is separable for a compact metric graph $\Gamma$, $u^\circ$ may be regarded as a Borel $C(\Gamma)$-valued centered Gaussian random element.

It remains to identify this continuous process with the $L^2$-valued spectral solution of Proposition~\ref{pinned_spectral_solution_app}.  From \eqref{rx_definition}, $ \langle r_x,\psi_j \rangle_{L^2}
 =(T\psi_j)(x)
 =\mu_j^{-1/2}\psi_j(x).$

Consequently, since $u^\circ$ is a modification of $u_0$, for each fixed $x$,
\[
u^\circ(x)
 =\sum_{j=1}^\infty\mu_j^{-1/2}\zeta_j\psi_j(x)
 \quad\text{in }L^2(\Omega).
\]
 To compare the spatial Fourier coefficients of $u^\circ$ and $U$, we next justify passing the isonormal process through the spatial integral. 
 Furthermore, Tonelli and Parseval give $
 \int_\Gamma\|r_x\|_{L^2}^2\,dx
 =\sum_{j\ge1}\mu_j^{-1}<\infty$.
The map $x\mapsto r_x$ is $L^2(\Gamma)$-continuous by \eqref{rx_increment}; hence it is strongly measurable.  Together with the preceding integrability estimate, this ensures that the relevant $L^2(\Gamma)$-valued Bochner integrals are well defined.  For each $k$, we have $ \int_\Gamma r_x\psi_k(x)\,dx=T\psi_k$. Indeed, for arbitrary $f\in L^2(\Gamma)$, self-adjointness of $T$ and \eqref{rx_definition} give
\[
 \left\langle \int_\Gamma r_x\psi_k(x)\,dx,f\right\rangle_{L^2}
 =\int_\Gamma \psi_k(x)(Tf)(x)\,dx
 =\langle \psi_k,Tf \rangle_{L^2}
 =\langle T\psi_k,f \rangle_{L^2}.
\]

The isonormal property means that $\mathcal W_{v_0}:L^2(\Gamma)\to L^2(\Omega)$ is a linear isometry.  It is therefore bounded and commutes with the Bochner integral.  Moreover, since $u^\circ$ is a modification of $u_0$ and the preceding second-moment integral is finite, Fubini's theorem gives $u^\circ(x)=\mathcal W_{v_0}(r_x)$ for almost every $x$, simultaneously almost surely.

Consequently
\begin{align*}
 \langle u^\circ,\psi_k\rangle_{L^2}
 &=\mathcal W_{v_0}\!\left(\int_\Gamma r_x\psi_k(x)\,dx\right)
 =\mathcal W_{v_0}(T\psi_k)
 =\mu_k^{-1/2}\zeta_k
 \quad\text{a.s.}
\end{align*}
Taking the countable intersection of these probability-one events over $k$, the $L^2$ Fourier coefficients of $u^\circ$ and $U$ agree simultaneously almost surely.  Completeness of the eigenbasis then gives $u^\circ=U$ in $L^2(\Gamma)$ almost surely.  The continuous version constructed above is therefore a modification of the spectral solution.
\end{proof}

It remains to identify the Cameron-Martin space of this continuous realization.

\begin{proposition}\label{pinned_CM_app}
The Cameron-Martin space of $u^\circ$ is $H^1_{v_0}(\Gamma)$ and
\begin{equation}\label{pinned_CM_inner_product_app}
 \langle f,g\rangle_{\mathcal H_{u^\circ}}
 =\int_\Gamma f'(x)g'(x)\,dx.
\end{equation}
\end{proposition}

\begin{proof}
The covariance operator is $C=\mathcal L_{v_0}^{-1}$, hence
$C^{1/2}=\mathcal L_{v_0}^{-1/2}=T$.  Therefore
\[
 \mathcal H_{u^\circ}=\operatorname{Ran}(T)
 =\mathcal D(\mathcal L_{v_0}^{1/2})
 =H^1_{v_0}(\Gamma).
\]
For $h=Tf$,
 $\|h\|_{\mathcal H_{u^\circ}}^2
 =\|f\|_{L^2}^2
 =\|h'\|_{L^2}^2$
by \eqref{T_energy_isometry}. Polarization gives \eqref{pinned_CM_inner_product_app}.
\end{proof}

\subsection{Pinning the intrinsic representative}

We next identify the pinned construction with the intrinsic field after normalization at $v_0$.

\begin{proof}[Proof of Theorem~\ref{v0 as a pinning representative}]
Let $\bar u$ be the canonical continuous representative of the intrinsic $\alpha=1$ field.  If $\widetilde u=\bar u+C\mathbf1$ is any other continuous lift, where $C$ may be random, then pathwise
 $\widetilde u-\widetilde u(v_0)\mathbf1
 =\bar u-\bar u(v_0)\mathbf1$.
Hence the pinned process is representative-independent.

Let $\mathcal H_{\bar u}=H^1_\perp(\Gamma)$ denote the Cameron-Martin space of the canonical field, with energy inner product.  Consider the continuous linear map on $C(\Gamma)$
 $A_{v_0}f=f-f(v_0)\mathbf1$.

Its restriction to $H^1(\Gamma)$ is the pinning map
\[
 T_{v_0}:=A_{v_0}|_{H^1(\Gamma)}:
 H^1(\Gamma)\longrightarrow H^1_{v_0}(\Gamma),
 \qquad T_{v_0}f=f-f(v_0)\mathbf1.
\]
This map is surjective and has kernel $\operatorname{span}\{\mathbf1\}$, so it induces a bijection from $H^1(\Gamma)/\operatorname{span}\{\mathbf1\}$ onto $H^1_{v_0}(\Gamma)$.  Selecting the zero-average representative of each quotient class gives the restriction
\[
 T_{v_0}|_{H^1_\perp}:H^1_\perp(\Gamma)
 \longrightarrow H^1_{v_0}(\Gamma).
\]
It is bijective: for $g\in H^1_{v_0}(\Gamma)$, its unique zero-average preimage is $f_g = \Pi_\perp g$ with $\Pi_\perp$ as in \eqref{dotL2_norm}, which satisfies $T_{v_0}f_g=g$.  For $f,h\in H^1_\perp(\Gamma)$, subtracting constants does not change derivatives, and hence
\[
 \int_\Gamma (T_{v_0}f)'(x)(T_{v_0}h)'(x)\,dx
 =\int_\Gamma f'(x)h'(x)\,dx.
\]

For a continuous linear image of a Gaussian process, the Cameron-Martin space is the image of the original Cameron-Martin space, with norm
\[
 \|g\|_{\mathcal H_{u^{(v_0)}}}^2
 =\inf\bigl\{\|f\|_{\mathcal H_{\bar u}}^2:
 f\in H^1_\perp(\Gamma),\ T_{v_0}f=g\bigr\}.
\]
The restriction $T_{v_0}|_{H^1_\perp}$ is bijective, so the admissible set contains only $f_g$; the preceding energy identity therefore shows that the Cameron-Martin space of $u^{(v_0)}=A_{v_0}\bar u$ is $H^1_{v_0}(\Gamma)$ with the inner product in \eqref{pinned_CM_inner_product_app}.

By Proposition~\ref{pinned_CM_app}, $u^\circ$ has the same Cameron-Martin space and energy inner product.  Let $\mathcal H_{v_0}:=H^1_{v_0}(\Gamma)$ denote this common RKHS.  In both constructions, $\mathcal H_{v_0}$ is embedded into $C(\Gamma)$ by the same pointwise inclusion; consequently, evaluation $h\mapsto h(x)$ is the same continuous functional for both processes.  If $K_x\in\mathcal H_{v_0}$ denotes its Riesz representer, the covariance kernel of either process is therefore
 $K(x,y)=K_y(x)=\langle K_y,K_x\rangle_{\mathcal H_{v_0}}$.
Thus the two centered continuous Gaussian processes have the same covariance kernel and hence the same finite-dimensional distributions.  Since both are continuous processes on the compact graph, this proves
$u^{(v_0)}\overset d=u^\circ$ as random elements of $C(\Gamma)$.
\end{proof}

\subsection{Bridge decomposition}

The proof of Theorem~\ref{bridge_theorem} is based on the orthogonal decomposition of the Cameron-Martin space.  We identify the reproducing kernels of the two orthogonal components and then determine the corresponding Gaussian processes.

Recall that 
 $H^1_0(\Gamma)=\{f\in H^1(\Gamma):f(v)=0\text{ for every }v\in\mathcal V\}$,
and let $V_{\ell,v_0}$ be the continuous edgewise-affine functions that vanish at $v_0$.

\begin{lemma}\label{bridge_projection_lemma}
For every $f\in H^1_{v_0}(\Gamma)$, let $I_\ell f$ be the continuous function agreeing with $f$ at every vertex and affine on each non-loop edge (and therefore constant on a self-loop).  Then
 $I_\ell f\in V_{\ell,v_0}$,
 $f-I_\ell f\in H^1_0(\Gamma)$,
and
\begin{equation}\label{bridge_projection_orthogonality}
 \int_\Gamma (f-I_\ell f)'(x)g'(x)dx=0,
 \quad g\in V_{\ell,v_0}.
\end{equation}
Consequently
 $H^1_{v_0}(\Gamma)
 =H^1_0(\Gamma)\oplus_{\mathfrak a_{v_0}}V_{\ell,v_0}(\Gamma)$,
and $I_\ell$ is the energy-orthogonal projection onto $V_{\ell,v_0}$.
\end{lemma}

\begin{proof}
The first two assertions follow from the definition of the nodal interpolant.  If $h=f-I_\ell f$, then $h$ vanishes at both ends of every edge.  On a non-loop edge $e$, $g'|_e$ is constant, so $
 \int_e h'(x)g'(x)dx
 =g'|_e\,[h(\ell_e)-h(0)]=0$.
On a self-loop $g$ is constant and $g'=0$, so the same identity is immediate. Summing over edges proves \eqref{bridge_projection_orthogonality}.  The intersection of the two spaces is trivial: an edgewise-affine continuous function that vanishes at every vertex vanishes on every non-loop edge, and is zero on every self-loop as well.  Hence the sum is direct and orthogonal.
\end{proof}

Point evaluation is continuous on $H^1_{v_0}$ by the anchored path estimate.  Let $K_x\in H^1_{v_0}$ be its reproducing representer,
\begin{equation}\label{pinned_eval_representer}
 f(x)=\langle f,K_x\rangle_{\mathcal H_{u^\circ}}
 =\int_\Gamma f'(s)K_x'(s)ds,
 \quad f\in H^1_{v_0}.
\end{equation}
Let $P_B$ and $P_\ell$ be the orthogonal projections onto $H^1_0$ and $V_{\ell,v_0}$, respectively, and set
 $K_x^B=P_BK_x$,
 $K_x^\ell=P_\ell K_x$.
Then
\begin{equation}\label{kernel_orthogonal_split}
 K(x,y):=\operatorname{Cov}(u^\circ(x),u^\circ(y))
 =K_B(x,y)+K_\ell(x,y),
\end{equation}
where
\begin{equation}\label{split_kernels}
 K_B(x,y)=\langle K_x^B,K_y^B\rangle_{\mathcal H_{u^\circ}},
 \quad
 K_\ell(x,y)=\langle K_x^\ell,K_y^\ell\rangle_{\mathcal H_{u^\circ}}.
\end{equation}
Both kernels are positive semidefinite.

Let $G$ be an isonormal Gaussian process over the Hilbert space
$\mathcal H_{u^\circ}=H^1_{v_0}(\Gamma)$ and define
 $X(x)=G(K_x)$,
 $B(x)=G(K_x^B)$,
 and 
 $U_\ell(x)=G(K_x^\ell)$.
Then $X=B+U_\ell$ pointwise, $X$ has covariance $K$ and hence $X\overset d=u^\circ$, and
 $\operatorname{Cov}(B(x),U_\ell(y))
 =\langle K_x^B,K_y^\ell\rangle_{\mathcal H_{u^\circ}}=0$.
Because the joint field is Gaussian, $B$ and $U_\ell$ are independent.  It remains to identify the two terms.

\subsubsection{The edge-bridge component}
The space $H^1_0(\Gamma)$ is the Hilbert direct sum
\begin{equation}\label{H10_edge_sum}
 H^1_0(\Gamma)
 =\bigoplus_{e\in\mathcal E}^{\perp}
 H^1_0(0,\ell_e),
\end{equation}
where each interval space is inserted on one edge and extended by zero to all other edges.  Fix an edge $e\cong[0,\ell_e]$ and $s\in(0,\ell_e)$.  Define
$ k_{e,s}(t)
 =\min\{s,t\}-{st}/{\ell_e}, $ for $
  0\le t\le\ell_e$. Then $k_{e,s}\in H^1_0(0,\ell_e)$ and, for every $h\in H^1_0(0,\ell_e)$,
\begin{align*}
 \int_0^{\ell_e}k_{e,s}'(t)h'(t)\,dt
 &=\left(1-\frac{s}{\ell_e}\right)
   \int_0^s h'(t)\,dt
   -\frac{s}{\ell_e}\int_s^{\ell_e}h'(t)\,dt\\
 &=\left(1-\frac{s}{\ell_e}\right)h(s)
   +\frac{s}{\ell_e}h(s)
 =h(s).
\end{align*}
Thus $k_{e,s}$ is precisely the evaluation representer in the edge subspace.  It follows from \eqref{split_kernels} that, if $s,t$ lie on the same edge $e$,
\begin{equation}\label{bridge_cov_explicit}
 \operatorname{Cov}(B_e(s),B_e(t))
 =\min\{s,t\}-\frac{st}{\ell_e},
\end{equation}
whereas if the two points lie in interiors of distinct edges, their $H^1_0$ evaluation representers lie in orthogonal summands of \eqref{H10_edge_sum} and the covariance is zero.  Equation \eqref{bridge_cov_explicit} is the covariance of a standard Brownian bridge on $[0,\ell_e]$.  Since the collection is jointly Gaussian, the restrictions $B|_e$ are independent Brownian bridges.  Their endpoint values are zero, so $B(v)=0$ for every graph vertex.

\subsubsection{The piecewise-linear vertex component}
Enumerate the vertices as $v_0,v_1,\ldots,v_{m-1}$ and write
 $\boldsymbol\varphi(x)
 =(\varphi_1(x),\ldots,\varphi_{m-1}(x))^\top$,
where the pinned basis function $\varphi_0$ is omitted.  The Gram matrix of this basis in the energy inner product is exactly the pinned stiffness matrix $M_0$ defined in \eqref{M0_def}. 

It is positive definite directly from the energy: if $c^\top M_0c=0$, then the corresponding function $g=\sum_{i\ne0}c_i\varphi_i$ has $g'=0$ on every edge.  Connectivity makes $g$ constant on the graph, and $g(v_0)=0$ forces $g\equiv0$, hence $c=0$.  The evaluation representer inside $V_{\ell,v_0}$ is therefore
\begin{equation}\label{Kl_representer}
 K_x^\ell
 =\sum_{i\ne0}
 \bigl[M_0^{-1}\boldsymbol\varphi(x)\bigr]_i\varphi_i,
\end{equation}
because, for $g=\sum_{j\ne0}c_j\varphi_j$,
 $\langle g,K_x^\ell\rangle_{\mathcal H_{u^\circ}}
 =c^\top M_0M_0^{-1}\boldsymbol\varphi(x)
 =g(x)$.
Thus,
 $K_\ell(x,y)
 =\boldsymbol\varphi(x)^\top M_0^{-1}\boldsymbol\varphi(y)$.
Let
 $a^{(0)}=(U_\ell(v_1),\ldots,U_\ell(v_{m-1}))^\top$.
Evaluating the expression for $K_\ell(x,y)$ at vertices gives
\begin{equation}\label{a_cov_bridge_appendix}
 \operatorname{Cov}\left(a^{(0)}\right)=M_0^{-1}.
\end{equation}
Moreover, from \eqref{Kl_representer},
 $\sum_{j\ne0}\varphi_j(x)K_{v_j}^\ell
 =K_x^\ell$.
Applying the isonormal process $G$ gives the pathwise identity $ U_\ell(x)=\sum_{j\ne0}a^{(0)}_j\varphi_j(x )$ .
Thus $U_\ell$ is exactly the continuous piecewise-linear interpolant of its vertex vector.  Since $B(v_j)=0$ for all $j$, the decomposition $X=B+U_\ell$ implies
$a^{(0)}_j=X(v_j)$.  Replacing $X$ by the equal-in-law pinned-field version gives the statement in Theorem~\ref{bridge_theorem}.

Finally, independence gives a conditional formulation. A regular conditional distribution of
$u^\circ$ given $a^{(0)}=z$ is the law of
 $\sum_{i\ne0}z_i\varphi_i+B$,
where the restrictions $B|_e$ are mutually independent standard Brownian bridges and are independent of $a^{(0)}$.  This formulation is the bridge representation used in the finite-dimensional precision and exact-regression arguments.

\subsection{Cameron-Martin spaces and the locality criterion} 

\begin{proof}[Proof of Theorem~\ref{non markov}]
Choose an edge and two nonzero smooth functions $h_1,h_2$ compactly supported in two disjoint subintervals of its interior. After rescaling, assume
\[
 \int_\Gamma h_1(s)ds=\int_\Gamma h_2(s)ds\ne0,
\]
and set $h=h_1-h_2$.  Then $h\in H^1_\perp(\Gamma)$ and its two summands have disjoint supports, but neither $h_1$ nor $-h_2$ has zero spatial integral.  Hence neither summand belongs to $H^1_\perp(\Gamma)$.  The Cameron-Martin space therefore fails the decomposition property required by the locality criterion, and the canonical representative is not germ Markov.
\end{proof}

\begin{proof}[Proof of Theorem~\ref{pinned_markov}]
Let $\mathcal H=H^1_{v_0}(\Gamma)$ with inner product
$\langle f,g\rangle_{\mathcal H}=\int_\Gamma f'g'$.  If
$h_1,h_2\in\mathcal H$ have disjoint supports, then their weak derivatives
also have disjoint supports up to null sets, and therefore
$\int_\Gamma h_1'h_2'=0$.  This proves the first locality condition.

For the second condition, suppose $h\in H^1_{v_0}$ and
$h=h_1+h_2$ with $h_1,h_2\in H^1(\Gamma)$ having disjoint supports.
Since $h(v_0)=0$, neither summand can be nonzero at $v_0$: if, say,
$h_1(v_0)\ne0$, continuity makes $v_0$ belong to $\operatorname{supp}h_1$;
the identity $h_1(v_0)+h_2(v_0)=0$ would then force
$h_2(v_0)\ne0$ and hence $v_0\in\operatorname{supp}h_2$, contradicting
disjointness.  Thus $h_1(v_0)=h_2(v_0)=0$, so both summands belong to
$H^1_{v_0}$.  The Cameron-Martin space is local, which yields the germ Markov property of $u^\circ$.
\end{proof}

\subsection{Pinned and intrinsic precision matrices}\label{app:pinned_precision_details}

We record the finite-dimensional precision argument used in the main text.

\begin{proof}[Proof of Theorem~\ref{pinned_precision}]
Under the coefficient map
 $x=(x_i)_{i\ne0}\mapsto \sum_{i\ne0}x_i\varphi_i\in V_{\ell,v_0}$,
the Cameron-Martin inner product of the finite-dimensional process $U_\ell$ is
\[
 \int_\Gamma
 \left(\sum_{i\ne0}x_i\varphi_i'\right)(s)
 \left(\sum_{j\ne0}y_j\varphi_j'\right)(s) \,
 ds=x^\top M_0y.
\]
By \eqref{a_cov_bridge_appendix}, the vector
\(a^{(0)}=(u^\circ(v_i))_{i\ne0}\) is proper Gaussian.  If its covariance is $\Sigma$, then its Cameron-Martin inner product is $x^\top\Sigma^{-1}y$.  Therefore $\Sigma^{-1}=M_0$ and
 $a^{(0)}\sim N(0,M_0^{-1})$.
It remains only to verify that $M_0$ is positive definite.  If $x^\top M_0x=0$, then the piecewise-linear function
\(g=\sum_{i\ne0}x_i\varphi_i\) has zero derivative on every edge.  Since the graph is connected, $g$ is constant on $\Gamma$; because $g(v_0)=0$, it follows that $g\equiv0$ and hence $x=0$.
\end{proof}

\begin{proof}[Proof of Proposition~\ref{full_intrinsic_precision}]
For $x\in\mathbb R^m$ let $f_x=\sum_i x_i\varphi_i$.  On a non-loop edge $e$ of length $\ell_e$ joining distinct vertices $v_i$ and $v_j$, $f_x$ is affine with derivative $(x_j-x_i)/\ell_e$, up to orientation.  Hence that edge contributes
\[
 \int_e |f_x'(s)|^2ds
 =\frac{(x_i-x_j)^2}{\ell_e}.
\]
On a self-loop the endpoint values agree, so the nodal interpolant is constant and the contribution is zero.  Summing over edges proves \eqref{energy_Q_identity}.  Polarization yields the entry formulas in \eqref{Q_entries}, including additive contributions from parallel edges.  In particular $Q$ is symmetric positive semidefinite and has the graph sparsity pattern.

Since the nodal basis is a partition of unity, $\sum_i\varphi_i=1$, and therefore $Q\mathbf1=0$.  Conversely, if $x^\top Qx=0$, then \eqref{energy_Q_identity} forces $x_i=x_j$ across every non-loop edge joining distinct vertices.  Connectivity propagates this equality to all vertices, so $x=c\mathbf1$.  Thus
 $\ker Q=\operatorname{span}\{\mathbf1\}$, and 
 $\operatorname{rank}(Q)=m-1$.
\end{proof}

\section{Proof of the exact regression representer theorem}\label{app exact regression}

\begin{proof}[Proof of Theorem~\ref{thm:exact_representer}]
Fix an edge $e\cong[0,\ell_e]$ of $\Gamma_{\mathrm{obs}}$ and write
 $g=f-I_\ell f$
on $e$.  By construction $g(0)=g(\ell_e)=0$, while $(I_\ell f)'$ is constant on $e$.  Therefore
\[
 \int_e g'(x)(I_\ell f)'(x)\,dx
 =(I_\ell f)'\,[g(\ell_e)-g(0)]=0.
\]
Consequently
\[
 \int_e|f'(t)|^2\,dt
 =\int_e|g'(t)|^2\,dt+\int_e|(I_\ell f)'(t)|^2\,dt.
\]
Summing over all edges of $\Gamma_{\mathrm{obs}}$ gives
\[
 \|f'\|_{L^2(\Gamma_{\mathrm{obs}})}^2
 =\|(I_\ell f)'\|_{L^2(\Gamma_{\mathrm{obs}})}^2
  +\|(f-I_\ell f)'\|_{L^2(\Gamma_{\mathrm{obs}})}^2.
\]
Every observation location is a vertex of $\Gamma_{\mathrm{obs}}$.  Since $I_\ell f$ agrees with $f$ at every vertex, $(I_\ell f)(s_i)=f(s_i)$ for each $i$, and hence
\[
 \frac1n\sum_{i=1}^n\bigl(y_i-f(s_i)\bigr)^2
 =\frac1n\sum_{i=1}^n\bigl(y_i-(I_\ell f)(s_i)\bigr)^2.
\]
Combining this equality with the energy decomposition above gives \eqref{exact_energy_split}.  If its remainder term vanishes, then $f-I_\ell f$ is constant on each edge.  Because it is zero at every vertex, it must be identically zero.  Thus, for $\lambda>0$, equality $J_\lambda(f)=J_\lambda(I_\ell f)$ holds only when $f=I_\ell f$, and every minimizer belongs to $V_\ell(\Gamma_{\mathrm{obs}})$.

Write $h=\sum_{j=1}^m x_j\varphi_j\in V_\ell(\Gamma_{\mathrm{obs}})$, where $x_j=h(v_j)$.  Then $h(s_i)=(Ax)_i$ for every $i$.  By \eqref{energy_Q_identity} applied to the refined graph,
\[
 J_\lambda(h)=\frac1n\|y-Ax\|^2+\lambda x^\top Qx.
\]

Differentiating this quadratic criterion with respect to $x$ gives the normal equations
\begin{equation}\label{normal_eq_basic}
 (A^\top A+n\lambda Q)\widehat x=A^\top y.
\end{equation}
To see that the system matrix is positive definite, suppose
\(z^\top(A^\top A+n\lambda Q)z=0\).  Both terms are nonnegative, so $Az=0$ and $z^\top Qz=0$.  Since $Q$ is positive semidefinite with $\ker Q=\operatorname{span}\{\mathbf1_m\}$ by Proposition~\ref{full_intrinsic_precision}, applied to $\Gamma_{\mathrm{obs}}$, we have $z=c\mathbf1_m$.  Each row of $A$ sums to one, so $A\mathbf1_m=\mathbf1_n$.  As $Az=0$ and $n\geq1$, it follows that $c=0$.  Thus the system matrix is positive definite.  Solving \eqref{normal_eq_basic} gives the stated formula for $\widehat x$ and proves existence and uniqueness of the minimizer.

\end{proof}

\section{Second-order extension constructions}\label{app second order}

This appendix provides the detailed constructions and proofs concerning Section~\ref{sec:second_order_extension}. It follows a structure analogous to the case $\alpha=1$ as in Appendices~\ref{app pinned v0} and \ref{app exact regression}. As in the main text, $m=|\mathcal V|$ and $r=|\mathcal E|$. For a vertex $v$, $d_v$ is its degree, with the two ends of a self-loop counted separately, so that $\sum_{v\in\mathcal{V}} d_v = 2r$. 

\subsection{The intrinsic precision and the Gaussian field}
We now construct a Gram matrix that, as in Section~\ref{precision},
determines the covariance of the finite-dimensional coordinates of the
pinned field. 

As in the main text, let $\mathcal{P}_3(e)$ denote the polynomials of degree at most three on $e$,
and let
 $V_2(\Gamma)$ be the space of edgewise cubic functions in $\mathcal D ( \mathcal L )$ defined in Section~\ref{sec:second_order_extension}.

To choose a basis of $V_2(\Gamma)$, enumerate
$\mathcal V=\{v_1,\ldots,v_m\}$ and let $r=|\mathcal E|$.
For $f\in V_2(\Gamma)$, collect its vertex values in
$a=(f(v_1),\ldots,f(v_m))^\top$ and write $a_v=f(v)$.
At a vertex $v$ of degree $d_v$, let $\partial_{v,j}f$ denote the outward
derivative at its $j$th incident edge end, counting the two ends of a
self-loop separately.  With
$\eta_v=\left( \eta_{v,1},\ldots,\eta_{v,{d_v-1}}\right)^\top\in\mathbb R^{d_v-1}$,
parameterize these derivatives by
\begin{equation*}
 \partial_{v,j}f=\eta_{v,j}-\eta_{v,j-1},\qquad
 j=1,\ldots,d_v,\qquad \eta_{v,0}=\eta_{v,d_v}=0.
\end{equation*}
Their sum is zero, so the Kirchhoff condition holds.  Conversely,
$\eta_{v,j}=\sum_{k=1}^j\partial_{v,k}f$ recovers the free coordinates.
At a leaf, the derivative is zero and $\eta_v$ has no entries.

The global coordinate vector is
\begin{equation*}
 x=\bigl(a^\top,\eta_{v_1}^\top,\ldots,\eta_{v_m}^\top\bigr)^\top
 \in\mathbb R^{2r},\qquad
 m+\sum_{v\in\mathcal V}(d_v-1)=2r.
\end{equation*}
Each $x$ determines a unique function in $V_2(\Gamma)$, since its endpoint
values and derivatives determine the cubic on each edge.  Define
$\varphi_j^{(2)}$ as the function whose $j$th coordinate is one and whose
remaining coordinates are zero; the superscript $(2)$ indicates the order
of the energy.  These functions form a basis of $V_2(\Gamma)$, and
\begin{equation*}
 V_2(\Gamma)=\operatorname{span}\{\varphi_1^{(2)},\ldots,\varphi_{2r}^{(2)}\},
 \qquad
 f=\sum_{j=1}^{2r}x_j\varphi_j^{(2)},
\end{equation*}
with unique coefficients $x$ for every $f\in V_2(\Gamma)$.

We now examine the construction on an edge $e\cong[0,L]$, with
$L=\ell_e>0$, endpoints $v_e^-$ and $v_e^+$, and coordinate $t\in[0,L]$.
The matrix $R_e\in\mathbb R^{4\times2r}$ maps the global coordinates $x$
to these four traces.  Let $j_-$ and $j_+$ be the positions of the initial
and terminal ends of $e$ in the ordered lists at $v_e^-$ and $v_e^+$,
respectively.  Then $R_e$ is defined by
\begin{equation}\label{second_order_edge_coordinates}
 z_e:=R_ex=
 \begin{pmatrix}
 a_{v_e^-}\\
 \eta_{v_e^-,j_-}-\eta_{v_e^-,j_- -1}\\
 a_{v_e^+}\\
 \eta_{v_e^+,j_+}-\eta_{v_e^+,j_+ -1}
 \end{pmatrix}
 =\begin{pmatrix}
 f_e(0)\\f_e'(0)\\f_e(L)\\-f_e'(L)
 \end{pmatrix}.
\end{equation}

For every $f\in V_2(\Gamma)$, the edge restriction is therefore
$
 f_e(t)=\sum_{j=1}^{2r}\bigl(\varphi_j^{(2)}|_e\bigr)(t)\,x_j
       =\boldsymbol\varphi_e^{(2)}(t)^\top R_ex,
$
where
\begin{equation}\label{second_order_local_basis}
 \boldsymbol\varphi_e^{(2)}(t):=
 \begin{pmatrix}
 (1+2t/L)(1-t/L)^2\\
 t(1-t/L)^2\\
 (3-2t/L)(t/L)^2\\
 (t^2/L)(1-t/L)
 \end{pmatrix},\qquad 0\leq t\leq L.
\end{equation}
All edge derivatives are taken with respect to $t$.

The following lemma expresses the edge energy in terms of $z_e$.

\begin{lemma}\label{lem:second_order_edge_energy}
For every $f\in V_2(\Gamma)$,
\begin{equation*}
 \int_0^L|f_e''(t)|^2\,dt=z_e^\top K_ez_e,\qquad
 K_e=\frac{1}{L^3}
 \begin{pmatrix}
 12&6L&-12&-6L\\
 6L&4L^2&-6L&-2L^2\\
 -12&-6L&12&6L\\
 -6L&-2L^2&6L&4L^2
 \end{pmatrix}.
\end{equation*}
Moreover,
\begin{equation*}
 \ker K_e=\operatorname{range}
 \begin{pmatrix}
 1&0\\0&1\\1&L\\0&-1
 \end{pmatrix},\qquad \operatorname{rank}(K_e)=2.
\end{equation*}
\end{lemma}
\begin{proof}
Since $f_e(t)=\boldsymbol\varphi_e^{(2)}(t)^\top z_e$,
\begin{equation*}
 \int_0^L|f_e''(t)|^2\,dt
 =z_e^\top\left[
 \int_0^L (\boldsymbol\varphi_e^{(2)})''(t)
 \bigl((\boldsymbol\varphi_e^{(2)})''(t)\bigr)^\top\,dt
 \right]z_e.
\end{equation*}
Substituting \eqref{second_order_local_basis} and integrating gives the
displayed matrix $K_e$.  The same basis satisfies
\begin{equation*}
 \boldsymbol\varphi_e^{(2)}(t)^\top
 \begin{pmatrix}
 1&0\\0&1\\1&L\\0&-1
 \end{pmatrix}
 =\begin{pmatrix}1&t\end{pmatrix}.
\end{equation*}
The two columns therefore represent the constant and linear functions.
Since zero energy is equivalent to an affine polynomial and its
representation in the local basis is unique, these columns span
$\ker K_e$.  They are independent, so the kernel has dimension two and
$\operatorname{rank}(K_e)=2$.
\end{proof}

By Lemma~\ref{lem:second_order_edge_energy}, the energy Gram matrix of this basis is the matrix $Q_2=\sum_{e\in\mathcal E}R_e^\top K_eR_e$. We now prove Proposition~\ref{second_order_full_intrinsic_precision}.

\begin{proof}[Proof of Proposition~\ref{second_order_full_intrinsic_precision}]
The dimension is $m+\sum_v(d_v-1)=2r$, since $\sum_vd_v=2r$.
Expanding $f$ in the global basis and using
\eqref{eq:Q2} gives
\eqref{second_order_energy_Q_identity}, symmetry and positive
semidefiniteness.  The energy vanishes precisely for constant functions,
whose coordinate vectors are multiples of $c$; this proves
\eqref{second_order_rank}.
\end{proof}

\subsection{Pinned intrinsic field of second-order}

We now pin a vertex $v_0=v_k$, as in Section~\ref{precision}.
Since the first $m$ coordinates are the vertex values, $f(v_k)=0$ is
equivalent to $x_k=0$, and the pinned cubic functions have the form
\begin{equation*}
 f(s)=\sum_{j\ne k}x_j\varphi_j^{(2)}(s),\qquad s\in\Gamma.
\end{equation*}
Let $x_0=(x_j)_{j\ne k}\in\mathbb R^{2r-1}$ collect the remaining
coordinates, retaining their original indices, and set
$Q_{2,0}:=(Q_2)_{-k,-k}$.  A vector with $x_k=0$ can belong to
$\ker Q_2$ only if it is zero, so $Q_{2,0}$ is positive definite.
The energy of the pinned cubic function is $x_0^\top Q_{2,0}x_0$.
We therefore define the corresponding Gaussian coefficient vector and
cubic field by
\begin{equation}\label{second_order_pinned_expansion}
 X_0=(X_j)_{j\ne k}\sim N(0,Q_{2,0}^{-1}),\qquad
 U_2(s)=\sum_{j\ne k}X_j\varphi_j^{(2)}(s).
\end{equation}
In particular, $U_2(v_k)=0$.  This has the same basis-expansion form as
$U_\ell$ in \eqref{vertex_interpolant_process}, with coefficients for
both vertex values and free derivative coordinates.

We now recover the variation within each edge that is not represented by
the cubic field $U_2$.  Take $\alpha=2$ in \eqref{KL_canonical} and pin
$u^\circ=\bar u-\bar u(v_0)\mathbf 1$ at the chosen vertex $v_0=v_k$.
Its Cameron-Martin space is
\begin{equation*}
 \mathcal H_{v_0}=\{f\in\mathcal D(\mathcal L):f(v_0)=0\},
 \qquad \|f\|_{\mathcal H_{v_0}}^2=\int_\Gamma |f''(t)|^2\,dt.
\end{equation*}
Indeed, subtracting the value at $v_0$ maps the zero-spatial-average
Cameron-Martin space onto $\mathcal H_{v_0}$ and preserves the energy;
subtracting the spatial average gives the inverse map.
The pinned Poincar\'e inequality and Green's identity show that this norm
controls the edgewise $H^2$ norm, so endpoint values and first derivatives
are bounded traces on $\mathcal H_{v_0}$.  Pinning retains the Kirchhoff
condition at $v_0$.

The remaining variation is described by integrated Brownian bridges.
On an edge $e\cong[0,L]$, with $L=\ell_e$, let $W_e$ be standard Brownian
motion and set $Y_e(t)=\int_0^t W_e(q)\,dq$.
We call the process with the conditional law of $Y_e$ given
$Y_e(L)=Y_e'(L)=0$ a standard integrated Brownian bridge $B_e$.
Its paths are continuously differentiable and satisfy
$B_e(0)=B_e'(0)=B_e(L)=B_e'(L)=0$ almost surely.
This centered Gaussian process has covariance
\begin{equation}\label{second_order_bridge_covariance}
 G_L(s,t):=\operatorname{Cov}(B_e(s),B_e(t))
 =\frac{s^2(L-t)^2\{3Lt-(L+2t)s\}}{6L^3},
 \qquad 0\le s\le t\le L,
\end{equation}
extended to $t<s$ by $G_L(s,t)=G_L(t,s)$.

The following corollary combines these bridges with the cubic field
in \eqref{second_order_pinned_expansion}.
\begin{corollary}
\label{second_order_pinned_precision}
The second-order pinned field has a realization $u^\circ(s)=U_2(s)+B(s)$, where $U_2$ is defined in \eqref{second_order_pinned_expansion} and the
restrictions $B_e=B|_e$ are mutually independent integrated Brownian
bridges with covariance \eqref{second_order_bridge_covariance}, independent
of $X_0$.  
\end{corollary}
\begin{proof}
Let $V_{2,v_0}=\{f\in V_2(\Gamma):f(v_0)=0\}$, and let
$H_0^2(e)$ consist of the $H^2(e)$ functions whose value and first derivative
vanish at both endpoints, extended by zero off $e$.
For $f\in\mathcal H_{v_0}$, its endpoint traces determine a unique
element of $V_{2,v_0}$, with a remainder in $\bigoplus_e H_0^2(e)$.
For a cubic $p_e$ and
$q_e\in H_0^2(e)$, integration by parts twice gives
$\int_e p_e''q_e''=0$, since $p_e^{(4)}=0$ and the boundary terms vanish.
Hence, for the inner product $\int_\Gamma f''(t)g''(t)\,dt$, there is
an orthogonal decomposition
\begin{equation*}
 \mathcal H_{v_0}=V_{2,v_0}\oplus
                  \bigoplus_{e\in\mathcal E}H_0^2(e).
\end{equation*}
The first summand has squared norm $x_0^\top Q_{2,0}x_0$ in the chosen
basis and is therefore the Cameron-Martin space of $U_2$.
The Cameron-Martin space of $Y_e$ consists of the functions in $H^2(e)$
with zero value and derivative at $0$, with squared norm
$\int_e|f''|^2$.  This follows from the integration map
$g\mapsto\int_0^t(t-q)g(q)\,dq$ for $g\in L^2(e)$, which identifies
$f''$ with $g$.
Conditioning the two terminal traces to zero restricts this space to
$H_0^2(e)$ with the same norm.
Choosing the bridges independently of one another and of $X_0$ thus makes
$U_2+B$ a centered Gaussian field with the same Cameron-Martin space
and norm as $u^\circ$, hence the same law.
Its paths are continuously differentiable on each edge, and the bridges
have zero endpoint values and derivatives, so the trace coordinates of
$u^\circ$ are those of $U_2$, namely $X_0$.
\end{proof}

\subsection{Exact second-order regression}

Consider the variational problem \eqref{problem second order} and $I_{2}$ as in Section~\ref{sec:second_order_extension} of the main text. Using the local functions in \eqref{second_order_local_basis} and the
endpoint vector $z_e$ in \eqref{second_order_edge_coordinates}, we have,
on an edge $e\cong[0,L]$,

\begin{equation*}
 \begin{aligned}
 (I_2f)_e(t)=\boldsymbol\varphi_e^{(2)}(t)^\top z_e
 &=(1+2t/L)(1-t/L)^2f_e(0)+t(1-t/L)^2f'_e(0)\\
 &\quad +(3-2t/L)(t/L)^2f_e(L)-(t^2/L)(1-t/L)f'_e(L).
 \end{aligned}
\end{equation*}
The four components select the four traces in $z_e$; in particular,
the minus sign in its last entry gives $(I_2f)'_e(L)=f'_e(L)$.

Now set $y=(y_1,\ldots,y_n)^\top$. Recall from Section~\ref{sec:second_order_extension} that $A_2=\left( A \,\ 0_{n\times(2r-m)} \right)$ where $ A_{ij} = \mathbf 1_{ \{s_i = v_j \} } $ is the matrix of Section~\ref{sec:regression}.
We now prove the main result of the section.

\begin{proof}[Proof of Theorem~\ref{thm:second_order_exact_representer}]
The edgewise orthogonality in the proof of
Corollary~\ref{second_order_pinned_precision} gives
\begin{equation}\label{second_order_energy_split}
 \int_{\Gamma_{\mathrm{obs}}}|f''(t)|^2\,dt
 =\int_{\Gamma_{\mathrm{obs}}}|(I_2f)''(t)|^2\,dt
 +\int_{\Gamma_{\mathrm{obs}}}|(f-I_2f)''(t)|^2\,dt.
\end{equation}
Since $I_2f(s_i)=f(s_i)$, the energy decomposition
\eqref{second_order_energy_split} gives
\eqref{second_order_criterion_split}.  Restricting to $V_2$ and applying
\eqref{second_order_energy_Q_identity} yields
\eqref{second_order_finite_variational_problem}.
If $x^\top(A_2^\top A_2 +n\lambda Q_2)x=0$, then $A_2x=0$ and
$x^\top Q_2x=0$.  Proposition~\ref{second_order_full_intrinsic_precision}
gives $x=tc$ for some $t\in\mathbb R$; since $A_2c=\mathbf1_n$ and
$n\geq1$, we obtain $t=0$.  The system matrix is positive definite, so
the finite-dimensional problem has a unique minimizer satisfying
\eqref{second_order_normal_equations}.  Finally, equality of
$J_{\lambda,2}(f)$ and $J_{\lambda,2}(I_2f)$ requires the residual energy
to vanish.  On each edge, $f-I_2f$ is then affine with zero endpoint
values, hence zero.  This proves uniqueness over $\mathcal D(\mathcal L)$.
\end{proof}

\subsection{Comparison of the exact and mixed finite-element solutions}

\begin{proof}[Proof of Proposition~\ref{prop:second_order_value_precision}]
We first show that the minimum second-derivative energy among functions
in $\mathcal D(\mathcal L)$ with vertex values $a$ is
$a^\top QR_0^{-1}Qa$.  Computing this minimum in cubic coordinates
gives the Schur-complement identity \eqref{eq:second_order_value_precision}.
The resulting nodal regression equations then give equality of the
exact and FEM fitted vertex values and uniqueness of the mixed solution.

Work throughout on $\Gamma_{\mathrm{obs}}$.  Fix $a\in\mathbb R^m$, and set
\begin{equation*}
 b=R_0^{-1}Qa,\qquad
 g=\sum_{j=1}^m b_j\varphi_j\in V_\ell(\Gamma_{\mathrm{obs}}),
\end{equation*}
where $Q$ and $R_0$ are defined in \eqref{Q_def} and
\eqref{second_order_fem_mass_matrix}, respectively.  On each edge
$e\cong[0,L]$, with $L=\ell_e$, let $s_{a,e}$ be the unique solution of
\begin{equation*}
 -s_{a,e}''=g_e,\qquad
 s_{a,e}(0)=a_{v_e^-},\qquad s_{a,e}(L)=a_{v_e^+}.
\end{equation*}
Integrating the affine function $g_e$ twice and imposing the endpoint
values gives a unique cubic.  These cubics have common values at each
vertex, so $s_a\in H^1(\Gamma_{\mathrm{obs}})$.  We next verify its
Kirchhoff conditions; they have not been imposed in the edgewise
construction.

By the mass-matrix definition \eqref{second_order_fem_mass_matrix}
and the expansion of $g$,
\begin{equation*}
 (R_0b)_i
 =\sum_{j=1}^m b_j\int_{\Gamma_{\mathrm{obs}}}\varphi_i\varphi_j
 =\int_{\Gamma_{\mathrm{obs}}}\varphi_i g
 =-\sum_{e\in\mathcal E}\int_e s_a''\varphi_i.
\end{equation*}
Thus the $i$th component of $R_0b$ is the integral of the negative
curvature against the $i$th nodal basis function.

The nodal interpolant of $s_a$ is
$I_\ell s_a=\sum_{j=1}^m a_j\varphi_j$.
By the energy-orthogonal decomposition in
Proposition~\ref{orthogonal_decomp_H1}, for every
$f\in H^1(\Gamma_{\mathrm{obs}})$ and
$w\in V_\ell(\Gamma_{\mathrm{obs}})$,
\begin{equation}\label{second_order_interpolation_orthogonality}
 \int_{\Gamma_{\mathrm{obs}}}(f-I_\ell f)'w'=0.
\end{equation}
 Taking $f=s_a$, $w=\varphi_i$ and using
\eqref{Q_def}, we obtain
\begin{equation*}
 \int_{\Gamma_{\mathrm{obs}}}s_a'\varphi_i'
 =\int_{\Gamma_{\mathrm{obs}}}(I_\ell s_a)'\varphi_i'
 =\sum_{j=1}^m a_j
   \int_{\Gamma_{\mathrm{obs}}}\varphi_j'\varphi_i'
 =(Qa)_i.
\end{equation*}
Integration by parts on each edge therefore gives
\begin{align*}
 (R_0b)_i
 &=\sum_{e\in\mathcal E}\int_e s_a'\varphi_i'
   +\sum_{v\in\mathcal V}\varphi_i(v)
       \sum_{k=1}^{d_v}\partial_{v,k}s_a
 =(Qa)_i+\sum_{k=1}^{d_{v_i}}\partial_{v_i,k}s_a.
\end{align*}
For the boundary term, the nodal property
$\varphi_i(v_j)=\delta_{ij}$ selects precisely the outward-derivative
sum at $v_i$.  Since $R_0b=Qa$ by construction, it follows that
\begin{equation*}
 \sum_{k=1}^{d_{v_i}}\partial_{v_i,k}s_a
 =(R_0b-Qa)_i=0,\qquad i=1,\ldots,m.
\end{equation*}
Each component therefore enforces the Kirchhoff condition at one
vertex, so all vertex conditions hold separately.  The sum counts
both ends of a self-loop and reduces to a zero outward derivative
at a leaf.  Consequently $s_a\in\mathcal D(\mathcal L)$, and its
edgewise cubic form gives $s_a\in V_2(\Gamma_{\mathrm{obs}})$.

To prove minimality, take any $f\in\mathcal D(\mathcal L)$ with
$f(v_j)=a_j$ for every $j$, and define $h:=f-s_a$.
Thus $f=s_a+h$.  Since $f$ and $s_a$ both satisfy the continuity
and Kirchhoff conditions, which are linear, their difference belongs
to $\mathcal D(\mathcal L)$.  Their common vertex values also give
$h(v_j)=f(v_j)-s_a(v_j)=0$ for every $j$.
We now show that $s_a$ and $h$ are orthogonal.  Since $h$ vanishes at every vertex, $I_\ell h=0$. Applying
\eqref{second_order_interpolation_orthogonality} with $f=h$ and
$w=g$, gives
$
 \int_{\Gamma_{\mathrm{obs}}}g'h'
 =\int_{\Gamma_{\mathrm{obs}}}g'(I_\ell h)'=0.$
Since $g$ is continuous, integration by parts then yields
\begin{align*}
 \int_{\Gamma_{\mathrm{obs}}}s_a''h''
 =-\sum_{e\in\mathcal E}\int_e gh''=\sum_{e\in\mathcal E}\int_e g'h'
   +\sum_{v\in\mathcal V}g(v)
       \sum_{k=1}^{d_v}\partial_{v,k}h=0.
\end{align*}
And thus
$
 \int_{\Gamma_{\mathrm{obs}}}|f''|^2
 =\int_{\Gamma_{\mathrm{obs}}}|s_a''|^2
  +\int_{\Gamma_{\mathrm{obs}}}|h''|^2.
$
This proves minimality of $s_a$.  Since $-s_a''=g$, its energy is
\begin{equation}\label{second_order_constructive_minimum_energy}
 \min_{\substack{f\in\mathcal D(\mathcal L)\\
                 f(v_j)=a_j,\ 1\leq j\leq m}}
 \int_{\Gamma_{\mathrm{obs}}}|f''|^2
 =\int_{\Gamma_{\mathrm{obs}}}g^2
 =b^\top R_0b=a^\top QR_0^{-1}Qa.
\end{equation}

Since $Q_2$ is positive semidefinite and its kernel in
\eqref{second_order_rank} contains no nonzero vector of the form
$(0,\eta)$, the block $Q_{\eta\eta}$ is positive definite.
Since the minimum is attained by $s_a\in V_2(\Gamma_{\mathrm{obs}})$,
the energy identity \eqref{second_order_energy_Q_identity} gives
\begin{align*}
 a^\top QR_0^{-1}Qa
 &=\min_{\substack{f\in\mathcal D(\mathcal L)\\
                  f(v_j)=a_j,\ 1\leq j\leq m}}
   \int_{\Gamma_{\mathrm{obs}}}|f''|^2 =\min_\eta
   \begin{pmatrix}a\\\eta\end{pmatrix}^{\!\top}
   Q_2\begin{pmatrix}a\\\eta\end{pmatrix}
 =a^\top
   \bigl(Q_{aa}-Q_{a\eta}Q_{\eta\eta}^{-1}Q_{\eta a}\bigr)a,
\end{align*}
where the last equality follows by completing the square.
Equality for every $a$ proves \eqref{eq:second_order_value_precision}.

Finally, all observations are vertices, so
\eqref{second_order_constructive_minimum_energy} reduces the exact
regression problem \eqref{problem second order} to
\begin{equation*}
 \min_{a\in\mathbb R^m}
 \left\{\frac1n\|y-Aa\|^2+\lambda a^\top QR_0^{-1}Qa\right\}.
\end{equation*}
Its normal equations are exactly
\eqref{second_order_fem_value_equations}.  Uniqueness in Theorem~\ref{thm:second_order_exact_representer}
therefore gives $\widehat a_{\mathrm{FEM}}=\widehat a$.
Together with $\widehat b=R_0^{-1}Q\widehat a$, this yields
the unique solution of \eqref{second_order_mixed_system}.
\end{proof}

The exact regression system \eqref{second_order_normal_equations}
is sparse and positive definite with $2r$ unknowns, permitting
Cholesky factorization.  The mixed FEM system
\eqref{second_order_mixed_system} is sparse and nonsingular but
indefinite, with $2m$ unknowns.  Both avoid forming $R_0^{-1}$;
their relative cost depends on graph structure, ordering and fill.

\bibliographystyle{imsart-number}
\bibliography{references}

\begin{thebibliography}{30}
% BibTex style file: imsart-number.bst, 2017-11-03
% Default style options (sort=1,type=number).
% Used options (sort=1,type=number).

\bibitem{anderes}
\begin{barticle}[author]
\bauthor{\bsnm{Anderes},~\bfnm{Ethan}\binits{E.}}, \bauthor{\bsnm{Møller},~\bfnm{Jesper}\binits{J.}} \AND \bauthor{\bsnm{Rasmussen},~\bfnm{Jakob~G.}\binits{J.~G.}}
(\byear{2020}).
\btitle{Isotropic covariance functions on graphs and their edges}.
\bjournal{The Annals of Statistics}
\bvolume{48}
\bpages{2478--2503}.
\bdoi{10.1214/19-AOS1896}
\end{barticle}
\endbibitem

\bibitem{graph_learning}
\begin{binproceedings}[author]
\bauthor{\bsnm{Ando},~\bfnm{Rie~Kubota}\binits{R.~K.}} \AND \bauthor{\bsnm{Zhang},~\bfnm{Tong}\binits{T.}}
(\byear{2006}).
\btitle{Learning on Graph with Laplacian Regularization}.
In \bbooktitle{Advances in Neural Information Processing Systems 19 (NeurIPS 2006)}.
\bpublisher{MIT Press}.
\end{binproceedings}
\endbibitem

\bibitem{azzimonti2014}
\begin{barticle}[author]
\bauthor{\bsnm{Azzimonti},~\bfnm{Laura}\binits{L.}}, \bauthor{\bsnm{Nobile},~\bfnm{Fabio}\binits{F.}}, \bauthor{\bsnm{Sangalli},~\bfnm{Laura~M.}\binits{L.~M.}} \AND \bauthor{\bsnm{Secchi},~\bfnm{Piercesare}\binits{P.}}
(\byear{2014}).
\btitle{Mixed finite elements for spatial regression with PDE penalization}.
\bjournal{SIAM/ASA Journal on Uncertainty Quantification}
\bvolume{2}
\bpages{305--335}.
\bdoi{10.1137/130925426}
\end{barticle}
\endbibitem

\bibitem{BanerjeeGelfandCarlin2025}
\begin{bbook}[author]
\bauthor{\bsnm{Banerjee},~\bfnm{Sudipto}\binits{S.}}, \bauthor{\bsnm{Gelfand},~\bfnm{Alan~E.}\binits{A.~E.}} \AND \bauthor{\bsnm{Carlin},~\bfnm{Bradley~P.}\binits{B.~P.}}
(\byear{2025}).
\btitle{Hierarchical Modeling and Analysis for Spatial Data},
\bedition{3} ed.
\bpublisher{CRC Press}.
\bdoi{10.1201/9781003401728}
\end{bbook}
\endbibitem

\bibitem{berkolaiko}
\begin{bbook}[author]
\bauthor{\bsnm{Berkolaiko},~\bfnm{Gregory}\binits{G.}} \AND \bauthor{\bsnm{Kuchment},~\bfnm{Peter}\binits{P.}}
(\byear{2013}).
\btitle{Introduction to Quantum Graphs}.
\bpublisher{American Mathematical Society}, \baddress{Providence, RI}.
\end{bbook}
\endbibitem

\bibitem{bolin2023a}
\begin{barticle}[author]
\bauthor{\bsnm{Bolin},~\bfnm{David}\binits{D.}}, \bauthor{\bsnm{Simas},~\bfnm{Alexandre~B.}\binits{A.~B.}} \AND \bauthor{\bsnm{Wallin},~\bfnm{Jonas}\binits{J.}}
(\byear{2024}).
\btitle{Gaussian Whittle--Matérn fields on metric graphs}.
\bjournal{Bernoulli}
\bvolume{30}
\bpages{1611--1639}.
\bdoi{10.3150/23-BEJ1647}
\end{barticle}
\endbibitem

\bibitem{bolin2023b}
\begin{barticle}[author]
\bauthor{\bsnm{Bolin},~\bfnm{David}\binits{D.}}, \bauthor{\bsnm{Simas},~\bfnm{Alexandre~B.}\binits{A.~B.}} \AND \bauthor{\bsnm{Wallin},~\bfnm{Jonas}\binits{J.}}
(\byear{2026}).
\btitle{Markov properties of Gaussian random fields on compact metric graphs}.
\bjournal{Bernoulli}
\bvolume{32}
\bpages{153--178}.
\bdoi{10.3150/25-BEJ1853}
\end{barticle}
\endbibitem

\bibitem{bolin2023c}
\begin{barticle}[author]
\bauthor{\bsnm{Bolin},~\bfnm{David}\binits{D.}}, \bauthor{\bsnm{Simas},~\bfnm{Alexandre~B.}\binits{A.~B.}} \AND \bauthor{\bsnm{Wallin},~\bfnm{Jonas}\binits{J.}}
(\byear{2026}).
\btitle{Statistical inference for Gaussian Whittle--Matérn fields on metric graphs}.
\bjournal{Journal of the Royal Statistical Society: Series B}.
\bnote{Advance article qkag074}.
\bdoi{10.1093/jrsssb/qkag074}
\end{barticle}
\endbibitem

\bibitem{bolin2026graphical}
\begin{barticle}[author]
\bauthor{\bsnm{Bolin},~\bfnm{David}\binits{D.}}, \bauthor{\bsnm{Simas},~\bfnm{Alexandre~B.}\binits{A.~B.}} \AND \bauthor{\bsnm{Wallin},~\bfnm{Jonas}\binits{J.}}
(\byear{2026}).
\btitle{An explicit link between graphical models and Gaussian Markov random fields on metric graphs}.
\bjournal{Stochastic Processes and their Applications}
\bvolume{196}
\bpages{104925}.
\bdoi{10.1016/j.spa.2026.104925}
\end{barticle}
\endbibitem

\bibitem{clemente26biometrika}
\begin{barticle}[author]
\bauthor{\bsnm{Clemente},~\bfnm{Aldo}\binits{A.}}, \bauthor{\bsnm{Arnone},~\bfnm{Eleonora}\binits{E.}}, \bauthor{\bsnm{Mateu},~\bfnm{Jorge}\binits{J.}} \AND \bauthor{\bsnm{Sangalli},~\bfnm{Laura~M.}\binits{L.~M.}}
(\byear{2026}).
\btitle{Nonparametric estimators over metric graphs}.
\bjournal{Biometrika}
\bvolume{113}.
\bnote{Article asag029}.
\bdoi{10.1093/biomet/asag029}
\end{barticle}
\endbibitem

\bibitem{coxosullivan1990}
\begin{barticle}[author]
\bauthor{\bsnm{Cox},~\bfnm{Dennis~D.}\binits{D.~D.}} \AND \bauthor{\bsnm{O'Sullivan},~\bfnm{Finbarr}\binits{F.}}
(\byear{1990}).
\btitle{Asymptotic analysis of penalized likelihood and related estimators}.
\bjournal{The Annals of Statistics}
\bvolume{18}
\bpages{1676--1695}.
\end{barticle}
\endbibitem

\bibitem{davis2006direct}
\begin{bbook}[author]
\bauthor{\bsnm{Davis},~\bfnm{Timothy~A.}\binits{T.~A.}}
(\byear{2006}).
\btitle{Direct Methods for Sparse Linear Systems}.
\bpublisher{SIAM}, \baddress{Philadelphia, PA}.
\bdoi{10.1137/1.9780898718881}
\end{bbook}
\endbibitem

\bibitem{golubheathwahba1979}
\begin{barticle}[author]
\bauthor{\bsnm{Golub},~\bfnm{Gene~H.}\binits{G.~H.}}, \bauthor{\bsnm{Heath},~\bfnm{Michael}\binits{M.}} \AND \bauthor{\bsnm{Wahba},~\bfnm{Grace}\binits{G.}}
(\byear{1979}).
\btitle{Generalized Cross-Validation as a Method for Choosing a Good Ridge Parameter}.
\bjournal{Technometrics}
\bvolume{21}
\bpages{215--223}.
\bdoi{10.1080/00401706.1979.10489751}
\end{barticle}
\endbibitem

\bibitem{greensilverman1994}
\begin{bbook}[author]
\bauthor{\bsnm{Green},~\bfnm{Peter~J.}\binits{P.~J.}} \AND \bauthor{\bsnm{Silverman},~\bfnm{Bernard~W.}\binits{B.~W.}}
(\byear{1994}).
\btitle{Nonparametric Regression and Generalized Linear Models: A Roughness Penalty Approach}.
\bpublisher{Chapman and Hall}, \baddress{London}.
\end{bbook}
\endbibitem

\bibitem{hutchinson1989}
\begin{barticle}[author]
\bauthor{\bsnm{Hutchinson},~\bfnm{M.~F.}\binits{M.~F.}}
(\byear{1989}).
\btitle{A Stochastic Estimator of the Trace of the Influence Matrix for Laplacian Smoothing Splines}.
\bjournal{Communications in Statistics--Simulation and Computation}
\bvolume{18}
\bpages{1059--1076}.
\bdoi{10.1080/03610918908812806}
\end{barticle}
\endbibitem

\bibitem{spde10years}
\begin{barticle}[author]
\bauthor{\bsnm{Lindgren},~\bfnm{Finn}\binits{F.}}, \bauthor{\bsnm{Bolin},~\bfnm{David}\binits{D.}} \AND \bauthor{\bsnm{Rue},~\bfnm{Håvard}\binits{H.}}
(\byear{2022}).
\btitle{The SPDE approach for Gaussian and non-Gaussian fields: 10 years and still running}.
\bjournal{Spatial Statistics}
\bvolume{50}
\bpages{100599}.
\bdoi{10.1016/j.spasta.2022.100599}
\end{barticle}
\endbibitem

\bibitem{lindgren2011}
\begin{barticle}[author]
\bauthor{\bsnm{Lindgren},~\bfnm{Finn}\binits{F.}}, \bauthor{\bsnm{Rue},~\bfnm{Håvard}\binits{H.}} \AND \bauthor{\bsnm{Lindström},~\bfnm{Johan}\binits{J.}}
(\byear{2011}).
\btitle{An explicit link between Gaussian fields and Gaussian Markov random fields: the stochastic partial differential equation approach}.
\bjournal{Journal of the Royal Statistical Society: Series B}
\bvolume{73}
\bpages{423--498}.
\end{barticle}
\endbibitem

\bibitem{Lu2014}
\begin{barticle}[author]
\bauthor{\bsnm{Lu},~\bfnm{Binbin}\binits{B.}}, \bauthor{\bsnm{Charlton},~\bfnm{Martin}\binits{M.}}, \bauthor{\bsnm{Harris},~\bfnm{Paul}\binits{P.}} \AND \bauthor{\bsnm{Fotheringham},~\bfnm{A.~Stewart}\binits{A.~S.}}
(\byear{2014}).
\btitle{Geographically weighted regression with a non-Euclidean distance metric: a case study using hedonic house price data}.
\bjournal{International Journal of Geographical Information Science}
\bvolume{28}
\bpages{660--681}.
\end{barticle}
\endbibitem

\bibitem{lupu2016}
\begin{barticle}[author]
\bauthor{\bsnm{Lupu},~\bfnm{Titus}\binits{T.}}
(\byear{2016}).
\btitle{From loop clusters and random interlacements to the free field}.
\bjournal{The Annals of Probability}
\bvolume{44}
\bpages{2117--2146}.
\bdoi{10.1214/15-AOP1019}
\end{barticle}
\endbibitem

\bibitem{lupuwerner2018}
\begin{barticle}[author]
\bauthor{\bsnm{Lupu},~\bfnm{Titus}\binits{T.}} \AND \bauthor{\bsnm{Werner},~\bfnm{Wendelin}\binits{W.}}
(\byear{2018}).
\btitle{The random pseudo-metric on a graph defined via the zero-set of the Gaussian free field on its metric graph}.
\bjournal{Probability Theory and Related Fields}
\bvolume{171}
\bpages{775--818}.
\bdoi{10.1007/s00440-017-0792-y}
\end{barticle}
\endbibitem

\bibitem{matheron1973}
\begin{barticle}[author]
\bauthor{\bsnm{Matheron},~\bfnm{Georges}\binits{G.}}
(\byear{1973}).
\btitle{The intrinsic random functions and their applications}.
\bjournal{Advances in Applied Probability}
\bvolume{5}
\bpages{439--468}.
\bdoi{10.1017/S0001867800039379}
\end{barticle}
\endbibitem

\bibitem{rueheld05}
\begin{bbook}[author]
\bauthor{\bsnm{Rue},~\bfnm{Håvard}\binits{H.}} \AND \bauthor{\bsnm{Held},~\bfnm{Leonhard}\binits{L.}}
(\byear{2005}).
\btitle{Gaussian Markov Random Fields: Theory and Applications}.
\bpublisher{Chapman and Hall/CRC}.
\end{bbook}
\endbibitem

\bibitem{rue2009inla}
\begin{barticle}[author]
\bauthor{\bsnm{Rue},~\bfnm{Håvard}\binits{H.}}, \bauthor{\bsnm{Martino},~\bfnm{Sara}\binits{S.}} \AND \bauthor{\bsnm{Chopin},~\bfnm{Nicolas}\binits{N.}}
(\byear{2009}).
\btitle{Approximate Bayesian inference for latent Gaussian models by using integrated nested Laplace approximations}.
\bjournal{Journal of the Royal Statistical Society: Series B}
\bvolume{71}
\bpages{319--392}.
\end{barticle}
\endbibitem

\bibitem{sangalli2013}
\begin{barticle}[author]
\bauthor{\bsnm{Sangalli},~\bfnm{Laura~M.}\binits{L.~M.}}, \bauthor{\bsnm{Ramsay},~\bfnm{James~O.}\binits{J.~O.}} \AND \bauthor{\bsnm{Ramsay},~\bfnm{Timothy~O.}\binits{T.~O.}}
(\byear{2013}).
\btitle{Spatial spline regression models}.
\bjournal{Journal of the Royal Statistical Society: Series B}
\bvolume{75}
\bpages{681--703}.
\bdoi{10.1111/rssb.12009}
\end{barticle}
\endbibitem

\bibitem{schneblekauermann2022}
\begin{barticle}[author]
\bauthor{\bsnm{Schneble},~\bfnm{Marc}\binits{M.}} \AND \bauthor{\bsnm{Kauermann},~\bfnm{G\"oran}\binits{G.}}
(\byear{2022}).
\btitle{Intensity estimation on geometric networks with penalized splines}.
\bjournal{The Annals of Applied Statistics}
\bvolume{16}
\bpages{843--865}.
\bdoi{10.1214/21-AOAS1522}
\end{barticle}
\endbibitem

\bibitem{gff_lecturenotes}
\begin{barticle}[author]
\bauthor{\bsnm{Sheffield},~\bfnm{Scott}\binits{S.}}
(\byear{2007}).
\btitle{Gaussian free fields for mathematicians}.
\bjournal{Probability Theory and Related Fields}
\bvolume{139}
\bpages{521--541}.
\bdoi{10.1007/s00440-006-0050-1}
\end{barticle}
\endbibitem

\bibitem{SorbyeRue2014}
\begin{barticle}[author]
\bauthor{\bsnm{Sørbye},~\bfnm{Sigrunn~Holbek}\binits{S.~H.}} \AND \bauthor{\bsnm{Rue},~\bfnm{Håvard}\binits{H.}}
(\byear{2014}).
\btitle{Scaling intrinsic Gaussian Markov random field priors in spatial modelling}.
\bjournal{Spatial Statistics}
\bvolume{8}
\bpages{39--51}.
\end{barticle}
\endbibitem

\bibitem{convergence_laplacian_icml10}
\begin{binproceedings}[author]
\bauthor{\bsnm{Ting},~\bfnm{Daniel}\binits{D.}}, \bauthor{\bsnm{Huang},~\bfnm{Ling}\binits{L.}} \AND \bauthor{\bsnm{Jordan},~\bfnm{Michael~I.}\binits{M.~I.}}
(\byear{2010}).
\btitle{An Analysis of the Convergence of Graph Laplacians}.
In \bbooktitle{Proceedings of the 27th International Conference on Machine Learning (ICML 2010)}
\bpages{1079--1086}.
\end{binproceedings}
\endbibitem

\bibitem{wahba1978}
\begin{barticle}[author]
\bauthor{\bsnm{Wahba},~\bfnm{Grace}\binits{G.}}
(\byear{1978}).
\btitle{Improper Priors, Spline Smoothing and the Problem of Guarding Against Model Errors in Regression}.
\bjournal{Journal of the Royal Statistical Society: Series B}
\bvolume{40}
\bpages{364--372}.
\bdoi{10.1111/j.2517-6161.1978.tb01050.x}
\end{barticle}
\endbibitem

\bibitem{wahba1990}
\begin{bbook}[author]
\bauthor{\bsnm{Wahba},~\bfnm{Grace}\binits{G.}}
(\byear{1990}).
\btitle{Spline Models for Observational Data}.
\bseries{CBMS-NSF Regional Conference Series in Applied Mathematics}
\bvolume{59}.
\bpublisher{SIAM}, \baddress{Philadelphia}.
\end{bbook}
\endbibitem

\end{thebibliography}

\end{document}